\documentclass[a4paper, leqno, 10pt]{amsart}
\usepackage{amsmath}
\usepackage{amssymb, mathrsfs, mathabx, a4wide}
\usepackage[utf8]{inputenc}
\usepackage[colorlinks=true,citecolor=blue,linkcolor=blue]{hyperref}

\theoremstyle{definition}
\newtheorem{definition}{Definition}[section]
\newtheorem{question}[definition]{Question}

\theoremstyle{plain}
 \newtheorem{theorem}[definition]{Theorem}
 \newtheorem{lemma}[definition]{Lemma}
 \newtheorem{proposition}[definition]{Proposition}
 \newtheorem{corollary}[definition]{Corollary}

\newtheorem{theoremalph}{Theorem}

 \theoremstyle{remark}
 \newtheorem{example}[definition]{Example}
 \newtheorem{remark}[definition]{Remark}

\newcommand{\op}[1]{\operatorname{#1}}
\newcommand{\cf}{\emph{cf}.}

\newcommand{\acoup}[2]{\ensuremath{\left(#1|#2\right)}}

\newcommand{\Tr}{\ensuremath{\op{Tr}}}
\newcommand{\TR}{\ensuremath{\op{TR}}}

\newcommand{\Res}{\ensuremath{\op{Res}}}

\newcommand{\GL}{\op{GL}}
\newcommand{\Hol}{\op{Hol}}

\newcommand{\C}{\ensuremath{\mathbb{C}}} 
\newcommand{\bH}{\ensuremath{\mathbf{H}}} 
\newcommand{\N}{\ensuremath{\mathbb{N}}} 
\newcommand{\R}{\ensuremath{\mathbb{R}}} 
\newcommand{\bS}{\ensuremath{\mathbb{S}}} 
\newcommand{\T}{\ensuremath{\mathbb{T}}} 
\newcommand{\Z}{\ensuremath{\mathbb{Z}}} 

\newcommand{\Rn}{\ensuremath{\R^{n}}}

\newcommand{\cS}{\ensuremath{\mathscr{S}}}

\newcommand{\scD}{\mathscr{D}}
\newcommand{\sE}{\mathscr{E}}
\newcommand{\sL}{\mathscr{L}}

\newcommand{\psido}{$\Psi$DO} 
\newcommand{\psidos}{$\Psi$DOs} 

\newcommand{\stS}{\mathbb{S}}

\newcommand{\dist}{\op{dist}}

\newcommand{\bt}{\ensuremath{\bullet}}

\newcommand{\Sp}{\op{Sp}}
\newcommand{\FP}{\op{FP}}

\numberwithin{equation}{section}

\begin{document}

\title{Spectral Geometry on Noncommutative Tori, I.\\ 
Canonical Trace, Zeta Functions, and Determinants}

\author{Gihyun Lee}
 \address{Institute for Mathematics, University of Potsdam, Germany}
 \email{gihyun.lee@uni-potsdam.de}

\author{Rapha\"el Ponge}
 \address{Department of Mathematics and Statistics, University of Ottawa, Canada}
 \curraddr{Department of Mathematics and Statistics, University of Wyoming, Laramie, WY, USA}
 \email{ponge.math@icloud.com}

\subjclass[2020]{Primary 58J42; Secondary 58B34, 58J40, 58J50}
\keywords{Noncommutative tori, pseudodifferential operators, canonical trace, noncommutative residue, zeta functions, eta functions, $\zeta$-regularized determinants, odd-class pseudodifferential operators}

\begin{abstract}
We develop spectral-geometric tools for elliptic pseudodifferential operators on noncommutative tori, building on the complex powers and sectorial projections of such operators. We first revisit the noncommutative residue and the canonical trace. The new feature is that the canonical trace is shown to preserve holomorphic families that are uniformly bounded on vertical strips. We then study the zeta functions, eta functions, and $\zeta$-regularized determinants of elliptic operators: we determine their singularities, establish exponential-growth estimates for the zeta functions along vertical strips, and prove asymmetry formulas describing the dependence of the zeta functions and determinants on the spectral cut. As a consequence, the decay condition along vertical lines required in the local index formula of Connes--Moscovici is satisfied on noncommutative tori. For odd-class operators in odd dimension we show that the zeta functions are regular at integer points, and we construct a canonical trace on such operators. In even order this allows us to compute the values at integer points of the zeta and eta functions. In particular, the eta functions are regular at integer points and the values of the zeta functions at these points do not depend on the spectral cut. These results are used in a sequel to establish Weyl laws for pseudodifferential operators on noncommutative tori.
\end{abstract}

\maketitle 

\enlargethispage{3pt}
\tableofcontents 
\section{Introduction}
Noncommutative tori are among the most fundamental and extensively studied examples in noncommutative geometry. The noncommutative $n$-torus $\T^n_\theta$ associated with a real anti-symmetric matrix $\theta=(\theta_{jk})$ is the $C^*$-algebra $C(\T^n_\theta)$ generated by unitaries $U_1,\ldots,U_n$ satisfying $U_kU_j=e^{2i\pi\theta_{jk}}U_jU_k$. Noncommutative 2-tori arise naturally from irrational rotation algebras and have been a central testing ground for Connes's programme of noncommutative geometry~\cite{Co:NCG}. Starting from the foundational work of Connes--Tretkoff~\cite{CT:Baltimore11} and Connes--Moscovici~\cite{CM:JAMS14} on the Gauss--Bonnet theorem and modular curvature, the construction of a full spectral-geometric apparatus on NC tori has been the subject of intensive research~\cite{CF:MJM19,DS:SIGMA15,FK:JNCG12,FK:JNCG15,FGK:JNCG19,LM:GAFA16,LNP:TAMS16}. A key tool in this programme is the pseudodifferential calculus on NC tori, introduced by Connes~\cite{Co:CRAS80} and Baaj~\cite{Ba:CRAS88} and developed in detail in~\cite{HLP:FC1,HLP:FC2}, together with its parametric extension constructed in~\cite{LP:FC1}.

This paper is a sequel to~\cite{LP:FC2}, which constructed complex powers $P_\phi^z$, logarithms $\log_\phi(P)$, and sectorial projections $\Pi_{\phi,\phi'}(P)$ for elliptic \psidos\ on $\T^n_\theta$. Building on those results, we develop here the first of the spectral-geometric applications announced in~\cite{LP:FC2}: the noncommutative residue, the canonical trace, zeta functions, and $\zeta$-regularized determinants of elliptic \psidos\ on NC tori. These results are used in the sequel~\cite{LP:SG2} to establish Weyl laws for \psidos\ on NC tori, including microlocal and local Weyl laws for the Laplace--Beltrami operators of curved NC tori.

\subsection{Novelty of the paper}
Several features distinguish the present approach. First, the whole analysis applies to arbitrary classical elliptic \psidos, and not only to differential operators: it is built on the complex powers, logarithms, and sectorial projections of~\cite{LP:FC2}, and thereby handles non-selfadjoint operators and arbitrary spectral cuts on the same footing.

Second, the canonical trace $\TR$ and the zeta functions $\zeta_\phi(P;z)$ are constructed as $\Hol_\infty$-maps. This yields precise exponential-growth estimates along vertical strips, which are sharper than the pointwise holomorphy considered in~\cite{LNP:TAMS16, Po:SIGMA20}. Together with the decay of the Gamma function, they give the exponential decay of $\Gamma(z)\zeta(P;z)$ along vertical strips, which is the analytic input for the heat trace asymptotics of~\cite{LP:SG3}.

Third, we introduce a functional $\widehat{\TR}$ on integer order \psidos\ which extends the ordinary trace and gives the part of the finite part of the canonical trace that does not depend on the gauging. In odd dimension it provides us with a canonical trace on the algebra of odd-class \psidos, which is the analogue for NC tori of the canonical trace of Kontsevich--Vishik~\cite{KV:GDEO}. For elliptic odd-class \psidos\ of even order this gives the values at integer points of the zeta and eta functions, and not just their regularity at these points. 

Throughout the paper we set $\N_0=\{0,1,2,\ldots\}$ and $\Z_{\geq -n}=\{m\in\Z;\ m\geq -n\}$.

\subsection{Noncommutative residue and canonical trace}
For $P\in\Psi^q(\T^n_\theta)$ with symbol $\rho(\xi)$ and $\Re q<-n$, the \emph{trace density} $t_P=\sum_{k\in\Z^n}\rho(k)\in C^\infty(\T^n_\theta)$ satisfies $\Tr[aP]=\tau[at_P]$ for all $a\in C^\infty(\T^n_\theta)$, where $\tau$ is the standard trace of $\T^n_\theta$. The map $P\rightarrow t_P$ extends uniquely to a $\Hol_\infty$-map $\tilde{t}:\Psi^{\C\setminus\Z_{\geq-n}}(\T^n_\theta)\to C^\infty(\T^n_\theta)$ (Proposition~\ref{prop:NCRes.trace-density-extension}). For $P\in\Psi^m(\T^n_\theta)$ with $m\in\Z_{\geq-n}$, and any holomorphic gauging $P(z)$, this extension has at worst a simple pole:
\begin{equation*}
\Res_{z=0}\,\tilde{t}_{P(z)} = -c_P := -\int_{\bS^{n-1}}\rho_{-n}(\xi)\,d\xi,
\end{equation*}
the \emph{noncommutative residue density}. Applying $\tau$ yields the \emph{canonical trace},
\begin{equation*}
\TR[P] := \tau\bigl[\tilde{t}_P\bigr], \qquad P\in\Psi^{\C\setminus\Z_{\geq-n}}(\T^n_\theta).
\end{equation*}
Its main properties are as follows.

\begin{theoremalph}[see Corollaries~\ref{cor:NCRes.NCRes-residual-functional-of-TR} and~\ref{cor:NCRes.TR-and-Res-are-traces}]\label{thm:Intro.canonical-trace}
The canonical trace $\TR$ is the unique holomorphic extension of the ordinary operator trace to the class $\Psi^{\C\setminus\Z_{\geq-n}}(\T^n_\theta)$ of non-integer order \psidos. It is a $\Hol_\infty$-map and a trace, and its residual functional is the noncommutative residue: for every holomorphic gauging $P(z)$ of $P\in\Psi^m(\T^n_\theta)$ with $m\in\Z_{\geq-n}$,
\begin{equation*}
 \Res_{z=0}\TR[P(z)] = -\Res[P], \qquad \Res[P]:=\tau[c_P]. 
\end{equation*}
\end{theoremalph}

These results recover and extend~\cite{LNP:TAMS16,Po:SIGMA20}; the new feature is that $\TR$ is a $\Hol_\infty$-map, which provides precise exponential-growth estimates along vertical strips. In addition, it is shown in~\cite{Po:SIGMA20} that $\Res$ is the unique trace up to constant multiple on the algebra $\Psi^\Z(\T^n_\theta)$.

The canonical trace is not defined on \psidos\ of integer order~$\geq -n$. As a substitute we introduce a linear functional $\widehat{\TR}$ on $\Psi^\Z(\T^n_\theta)$ which agrees with the ordinary trace on operators of order~$<-n$ (Definition~\ref{def:NCRes.finite-part-trace}). If $P(z)$ is a holomorphic gauging for $P\in \Psi^m(\T^n_\theta)$, $m\in \Z_{\geq -n}$, then $\widehat{\TR}[P]$ is the part of the finite part of $\TR[P(z)]$ at $z=0$ that does not depend on the gauging, and it agrees with this finite part when the gauging is defined by means of the complex powers of the flat Laplacian (Proposition~\ref{prop:NCRes.finite-part}). The functional $\widehat{\TR}$ is not a trace on $\Psi^\Z(\T^n_\theta)$.

\subsection{Zeta functions and determinants}
Let $P\in\Psi^w(\T^n_\theta)$, $w>0$, be elliptic with $\Theta(P)\neq\emptyset$, and let $L_\phi$ be a ray contained in $\check\Theta(P)$. We define the \emph{zeta function}
\begin{equation*}
\zeta_\phi(P;z) := \TR\bigl[P_\phi^{-z}\bigr], \qquad z\in\C\setminus Z_w,
\end{equation*}
where $Z_w=\{(n-j)/w\,;\,j\in\N_0\}$. We also set $Z_w^*=Z_w\setminus\{0\}$. Its analytic structure is described by the following result.

\begin{theoremalph}[see Propositions~\ref{prop:NCRes.holomorphy-and-singularity-of-zeta-function} and~\ref{prop:NCRes.zeta-function-estimate-exp-growth-along-vertical-strips}]\label{thm:Intro.zeta}
Let $P\in\Psi^w(\T^n_\theta)$, $w>0$, be elliptic with $\Theta(P)\neq\emptyset$, and let $L_\phi$ be a ray contained in $\check\Theta(P)$.
\begin{enumerate}
 \item The zeta function $\zeta_\phi(P;z)=\TR[P_\phi^{-z}]$ extends to a holomorphic function on $\C\setminus Z_w^*$ (in particular, it is regular at $z=0$), with at worst simple poles on $Z_w^*$ and residues
\begin{equation*}
\Res_{z=\sigma}\,\zeta_\phi(P;z) = w^{-1}\Res\bigl[P_\phi^{-\sigma}\bigr], \qquad \sigma\in Z_w^*.
\end{equation*}
 \item Assume further that $L_\pi\subseteq\check\Theta(P)$, and let $\alpha_0\in[0,\pi)$ be the infimum of all $\alpha\in(0,\pi)$ such that $\check\Theta(P)\supseteq\{\alpha\leq\arg\lambda\leq 2\pi-\alpha\}$. Then, for every $\alpha\in(\alpha_0,\pi)$ and every closed vertical strip $\Sigma\subseteq\C\setminus Z_w^*$, the zeta function $\zeta(P;z):=\zeta_\pi(P;z)$ satisfies 
\begin{equation*}
 |\zeta(P;z)|\leq C_{\Sigma\alpha}e^{\alpha|\Im z|} \qquad \text{for all $z\in \Sigma$}. 
\end{equation*}
\end{enumerate}
\end{theoremalph}

The bounds in~(2) reflect the fact that $\TR$ is a $\Hol_\infty$-map and $e^{\pm i\alpha z}P^{-z}$ is $\Hol_\infty$ on $\{\pm\Im z>0\}$; combined with the decay of the Gamma function they yield the exponential decay of $\Gamma(z)\zeta(P;z)$ along vertical strips when $\alpha_0<\pi/2$ (Theorem~\ref{thm:NCRes.gamma-times-zeta-estimate-exp-growth-along-vertical-strips}).

The rapid decay of $\Gamma(z)\zeta(P;z)$ along vertical lines is not a mere technicality. Together with its analogue for the functions $\Gamma(z)\zeta(P,A;z)$ (Theorem~\ref{thm:NCRes.gamma-times-generalized-zeta-estimate-exp-growth-along-vertical-strips}), it is the analytic condition that Connes--Moscovici~\cite[Sec.~II.1]{CM:GAFA95} add to the definition of a discrete dimension spectrum in order to establish the local index formula in noncommutative geometry. Our results show that this condition holds for NC tori, with exponential decay. For positive elliptic operators on closed manifolds the rapid decay of $\Gamma(z)\zeta(P,A;z)$ along vertical lines is discussed in~\cite[Sec.~5.1]{Le:Teubner97}, where it is derived from the heat trace asymptotics of Grubb--Seeley~\cite{GS:IM95} (see also~\cite{DG:IM75} for the zeta functions of positive selfadjoint scalar elliptic operators).

Since $\zeta_\phi(P;z)$ is regular at $z=0$, the \emph{$\zeta$-regularized determinant}
\begin{equation*}
{\det}_\phi(P) := \exp\bigl(-\zeta_\phi'(P;0)\bigr)
\end{equation*}
is well defined. Given a second ray $L_{\phi'}\subseteq\check\Theta(P)$ with $\phi<\phi'<\phi+2\pi$, we prove the asymmetry formula (Theorem~\ref{thm:powers.asymmetry} and Proposition~\ref{prop:NCRes.spectral-asymmetry-zeta-function})
\begin{equation*}
\zeta_\phi(P;z) - \zeta_{\phi'}(P;z) = (1-e^{-2i\pi z})\TR\bigl[\Pi_{\phi,\phi'}(P)P_\phi^{-z}\bigr],
\end{equation*}
extending the classical formula of Wodzicki~\cite{Wo:IM82} to NC tori, together with the corresponding determinant ratio formula. At $z=0$ this gives $\zeta_\phi(P;0)-\zeta_{\phi'}(P;0)=2i\pi w^{-1}\,\Res[\Pi_{\phi,\phi'}(P)]$, the NC torus analogue of a formula of Wodzicki~\cite{Wo:IM82,Po:IJM06}.

More generally, given any $A\in \Psi^q(\T^n_\theta)$, $q\in \C$, we consider the \emph{generalized zeta function} $\zeta_\phi(P,A;z):=\TR[AP_\phi^{-z}]$ and establish for it the analogues of the above results (Proposition~\ref{prop:NCRes.holomorphy-and-singularity-of-generalized-zeta-function}, Proposition~\ref{prop:NCRes.generalized-zeta-function-estimate-exp-growth-along-vertical-strips}, and Theorem~\ref{thm:NCRes.gamma-times-generalized-zeta-estimate-exp-growth-along-vertical-strips}). When $P$ is selfadjoint this includes the \emph{eta function} $\eta(P;z):=\TR[F|P|^{-z}]$, where $F=P|P|^{-1}$ is the sign operator of $P$ (Proposition~\ref{prop:NCRes.holomorphy-and-singularity-of-eta-function}). In this case there are only two zeta functions $\zeta_\uparrow(P;z)$ and $\zeta_\downarrow(P;z)$, and their difference can be expressed in terms of the eta function (Proposition~\ref{prop:NCRes.spectral-asymmetry-in-terms-of-eta-function}). 

\subsection{Odd-class \psidos}
We also introduce odd-class \psidos\ on NC tori. These are the \psidos\ of integer order~$m$ whose homogeneous symbols satisfy $\rho_{m-j}(-\xi)=(-1)^{m-j}\rho_{m-j}(\xi)$ for all $j\geq 0$; they include all differential operators. They form a subalgebra $\Psi^\Z_{\op{odd}}(\T^n_\theta)$ of $\Psi^\Z(\T^n_\theta)$. In odd dimension the functional $\widehat{\TR}$ provides us with a canonical trace on odd-class \psidos\ (Proposition~\ref{prop:odd-class.canonical-trace}). Namely, if $n$ is odd, then $\widehat{\TR}$ is a trace on the algebra $\Psi^\Z_{\op{odd}}(\T^n_\theta)$ and, for every $P\in \Psi^\Z_{\op{odd}}(\T^n_\theta)$, we have 
\begin{equation*}
 \widehat{\TR}[P]=\lim_{z\rightarrow 0}\TR\big[PQ_\phi^{-z}\big], 
\end{equation*}
where $Q$ is any invertible elliptic odd-class \psido\ of positive even order with a spectral cut $L_\phi$. This is the analogue for NC tori of the canonical trace of odd-class \psidos\ of Kontsevich--Vishik~\cite{KV:GDEO}. It leads us to the following refined results for the zeta and eta functions of odd-class \psidos. 

\begin{theoremalph}[see Theorems~\ref{thm:odd-class.zeta-function-regularity-odd-dimension-even-order} and~\ref{thm:odd-class.zeta-function-spectral-asymmetry}]\label{thm:Intro.odd-class}
 Assume $n$ is odd, and let $P\in \Psi^m(\T^n_\theta)$, $m\in \N$, be an elliptic odd-class \psido\ with $\Theta(P)\neq \emptyset$. 
\begin{enumerate}
 \item For every ray $L_\phi\subseteq \check\Theta(P)$, the zeta function $\zeta_\phi(P;z)$ is regular at every integer point $k\in \Z$. 

 \item If $m$ is even, then, for every ray $L_\phi\subseteq \check\Theta(P)$, we have 
 \begin{equation*}
 \zeta_\phi(P;k)=\widehat{\TR}\big[P^{-k}\big] \quad \text{for all $k\in \Z\setminus\{0\}$}, \qquad \zeta_\phi(P;0)=-\dim E_0(P), 
\end{equation*}
where $E_0(P)$ is the generalized nullspace of $P$. In particular, the values $\zeta_\phi(P;k)$, $k\in \Z$, do not depend on the ray $L_\phi$. 
\end{enumerate}
\end{theoremalph}

For selfadjoint operators we have the following result for the eta function. 

\begin{theoremalph}[see Theorem~\ref{thm:odd-class.eta-function-regularity}]\label{thm:Intro.odd-class-eta}
 Assume $n$ is odd, and let $P\in \Psi^m(\T^n_\theta)$, $m\in 2\N$, be a selfadjoint elliptic odd-class \psido\ with $\check\Theta(P)=\C\setminus \R$. Then the eta function $\eta(P;z)$ is regular at every integer point $k\in \Z$, and we have 
 \begin{equation*}
 \eta(P;k)=\widehat{\TR}\big[F|P|^{-k}\big] \qquad \text{for all $k\in \Z$}. 
\end{equation*}
In particular, $\eta(P;k)=\zeta_\uparrow(P;k)=\zeta_\downarrow(P;k)$ if $k$ is odd. 
\end{theoremalph}

Here $P^{-k}$ and $|P|^{-k}$ are the partial inverses of $P^k$ and $|P|^k$ when $k\geq 1$. These results extend to NC tori results of~\cite{KV:GDEO, Po:IJM06, LMP:IJM12} for elliptic \psidos\ on closed manifolds.

\subsection{Motivation and further applications}
The present results are part of a broader programme of spectral geometry on NC tori, which is pursued in the companion papers~\cite{LP:SG2,LP:SG3,LP:SG4} and elsewhere. They provide the analytic foundation for:
\begin{enumerate}
 \item[(a)] Weyl laws for elliptic \psidos\ and spectral asymptotics for negative order \psidos, together with microlocal and local Weyl laws for the Laplace--Beltrami operators of curved NC tori~\cite{LP:SG2}.
 \item[(b)] Short-time heat trace asymptotics of the form
 \begin{equation*}
 \Tr\big[Ae^{-tP}\big]\sim \sum_{j\geq 0}a_j(P,A)t^{\frac{j-n-q}{w}} + \sum_{\ell \geq 0} \big(a_\ell'(P,A)+b_\ell(P,A)\log t\big)t^\ell \qquad \text{as $t\to 0^+$}, 
\end{equation*}
where $P$ is an elliptic \psido\ of order $w>0$ satisfying a suitable sectoriality condition (e.g., $P$ is positive) and $A$ is any \psido\ of order $q\in \R$ (see~\cite{LP:SG3}). The logarithmic terms do not occur when $A$ and $P$ are differential operators. In particular, when $P$ is a differential operator and $A$ is an element of $C^\infty(\T^n_\theta)$, the coefficients are given by integrals of the symbols of the resolvent of $P$, which establishes the formulas used as an ansatz by Connes--Tretkoff~\cite{CT:Baltimore11}. 
 \item[(c)] Variation formulas for zeta functions and $\zeta$-regularized determinants, and the extension of the Gauss--Bonnet theorem of Connes--Tretkoff~\cite{CT:Baltimore11} to NC tori of arbitrary dimension with arbitrary Riemannian metrics~\cite{LP:SG4}.
 \item[(d)] Semiclassical Weyl laws, including the semiclassical Weyl law for Schrödinger operators conjectured in~\cite{MP:JMP22,MP:AIM23}.
\end{enumerate}

\subsection{Organization of the paper}
Section~\ref{sec:background} reviews the background from~\cite{LP:FC1,LP:FC2}: notation for NC tori and \psidos, the parametric calculus and resolvent, holomorphic and $\Hol_\infty$-families, complex powers, and sectorial projections. Section~\ref{sec:NCRes} develops the core new results on the noncommutative residue and the canonical trace, including its finite part on integer order \psidos. Section~\ref{sec:zeta} constructs the zeta functions of elliptic \psidos, including their generalized versions and the eta functions of selfadjoint elliptic \psidos, and the associated $\zeta$-regularized determinants. Section~\ref{sec:asymmetry} establishes asymmetry formulas describing the dependence of the zeta functions and $\zeta$-regularized determinants on the spectral cut. Section~\ref{sec:odd-class} deals with odd-class \psidos: it constructs their canonical trace in odd dimension and determines the values at integer points of their zeta and eta functions.

\subsection*{Acknowledgements}
The first-named author acknowledges the support of BK21 PLUS SNU, Mathematical Sciences Division (South Korea). The research of the second-named author was partially supported by NSFC grant No.~11971328 (China). The authors also wish to thank Nigel Higson, Matthias Lesch, Sylvie Paycha, and Elmar Schrohe for discussions related to the subject matter of this paper.

\section{Background from~\cite{LP:FC1,LP:FC2}}\label{sec:background}
We recall the definitions, notation, and results needed from~\cite{LP:FC1,LP:FC2}. All proofs are omitted; we refer to~\cite{HLP:FC1,HLP:FC2} for the \psido\ calculus on NC tori, to~\cite{LP:FC1} for the parametric calculus and resolvent, and to~\cite{LP:FC2} for holomorphic families, complex powers, logarithms, and sectorial projections.

\subsection{Noncommutative tori}\label{subsec:bg.NCtori}
Let $\theta=(\theta_{jk})$ be a real anti-symmetric $n\times n$-matrix ($n\geq 2$). The \emph{noncommutative $n$-torus} $C(\T^n_\theta)$ is the $C^*$-algebra generated by unitaries $U_1,\ldots,U_n$ subject to
\begin{equation*}
U_kU_j = e^{2i\pi\theta_{jk}}U_jU_k, \qquad j,k=1,\ldots,n.
\end{equation*}
For $\theta=0$ this is the $C^*$-algebra $C(\T^n)$ of continuous functions on the ordinary torus. The \emph{smooth noncommutative torus} is the subalgebra,
\begin{equation*}
C^\infty(\T^n_\theta) = \biggl\{\sum_{k\in\Z^n}u_kU^k;\;(u_k)_{k\in\Z^n}\in\cS(\Z^n)\biggr\}, \qquad U^k := U_1^{k_1}\cdots U_n^{k_n}.
\end{equation*}
This is a nuclear Fréchet $*$-algebra, closed under holomorphic functional calculus~\cite{Co:AdvM81}. The derivations $\delta_j$ defined by $\delta_j(U_l)=\delta_{jl}U_j$ play the role of $\frac{1}{i}\partial_{x_j}$ on $C^\infty(\T^n)$ and generate a strongly continuous $*$-action $\alpha_s(U^k)=e^{is\cdot k}U^k$ of $\R^n$ on $C(\T^n_\theta)$.

Let $\tau:C(\T^n_\theta)\rightarrow \C$ be the standard trace defined by $\tau(U^k)=\delta_{k,0}$. The GNS construction for $\tau$ yields the \emph{$L_2$-space} $L_2(\T^n_\theta)$, a Hilbert space with orthonormal basis $(U^k)_{k\in\Z^n}$ and inner product,
\begin{equation*}
\acoup{u}{v}=\tau(uv^*).
\end{equation*}
The norm of $L_2(\T^n_\theta)$ is denoted $\|\cdot\|_0$. Every $u\in L_2(\T^n_\theta)$ has a Fourier series $u=\sum_{k\in\Z^n}u_kU^k$ converging in $L_2(\T^n_\theta)$. The topological dual $\scD'(\T^n_\theta)$ of $C^\infty(\T^n_\theta)$, equipped with the strong topology, provides the space of \emph{distributions} on $\T^n_\theta$.

The \emph{Sobolev spaces} $W_2^s(\T^n_\theta)$, $s\in\R$, are defined by
\begin{equation*}
W_2^s(\T^n_\theta) = \bigl\{u=\textstyle\sum u_kU^k\in\scD'(\T^n_\theta);\;\sum_{k\in\Z^n}(1+|k|^2)^s|u_k|^2<\infty\bigr\},
\end{equation*}
with $\|u\|_s^2=\sum_k(1+|k|^2)^s|u_k|^2$. One has $C^\infty(\T^n_\theta)=\bigcap_{s\in\R}W_2^s(\T^n_\theta)$ and $\scD'(\T^n_\theta)=\bigcup_{s\in\R}W_2^s(\T^n_\theta)$.

\subsection{Pseudodifferential operators on NC tori}\label{subsec:bg.PsiDOs}
A $C^\infty$-map $\rho:\Rn \rightarrow C^\infty(\T^n_\theta)$ is a \emph{standard symbol of order $m\in\R$} if
\begin{equation}
\|\delta^\alpha\partial_\xi^\beta\rho(\xi)\| \leq C_{\alpha\beta}(1+|\xi|)^{m-|\beta|} \qquad \forall\xi\in\R^n, \label{eq:Symbols.standard-estimates}
\end{equation}
for all multi-orders $\alpha$, $\beta$; the space of such symbols is $\stS^m(\T^n_\theta\times\R^n)$. Furthermore, the space $\stS^{-\infty}(\T^n_\theta\times\Rn)$ consists of $C^\infty$-maps $\rho:\Rn \rightarrow C^\infty(\T^n_\theta)$ such that, for all $N\geq 0$ and multi-orders $\alpha, \beta$, there is $C_{N\alpha\beta}>0$ such that
\begin{equation*}
\|\delta^\alpha\partial_\xi^\beta\rho(\xi)\| \leq C_{N\alpha\beta}(1+|\xi|)^{-N} \qquad \forall\xi\in\R^n.
\end{equation*}
Equivalently, we have $\stS^{-\infty}(\T^n_\theta\times\Rn) = \bigcap_{m\in\R}\stS^m(\T^n_\theta\times\Rn)$.

The \emph{\psido} associated with $\rho\in\stS^m(\T^n_\theta\times\Rn)$ is
\begin{equation}
P_\rho u = (2\pi)^{-n}\iint e^{is\cdot\xi}\rho(\xi)\alpha_{-s}(u)\,ds\,d\xi, \qquad u\in C^\infty(\T^n_\theta), \label{eq:Intro.quantization}
\end{equation}
where the integral is an oscillating integral. Equivalently,
\begin{equation}\label{eq:PsiDOs.toroidal-def}
 P_\rho\Bigl(\sum_{k\in\Z^n} u_kU^k\Bigr)=\sum_{k\in\Z^n} u_k\rho(k)U^k, \qquad\text{so that}\quad \rho(k)=P_\rho(U^k)(U^k)^{-1},\ k\in\Z^n.
\end{equation}
The operator $P_\rho$ extends continuously to $P_\rho:W_2^{s+m}(\T^n_\theta)\to W_2^s(\T^n_\theta)$ for all $s\in\R$. If $m\leq 0$ then $P_\rho$ is bounded on $L_2(\T^n_\theta)$; if $m<-n$ then $P_\rho$ is trace-class.

A smooth map $\rho: \Rn\setminus 0 \rightarrow C^\infty(\T^n_\theta)$ is called \emph{homogeneous of degree $q\in\C$} if we have $\rho(t\xi) = t^q\rho(\xi)$ for all $\xi\in\Rn\setminus 0$ and $t>0$: we shall denote the space by $S_q(\T^n_\theta\times\Rn)$. A \emph{classical symbol of order $q\in\C$} is an element $\rho(\xi)\in\stS^{\Re q}(\T^n_\theta\times\R^n)$ admitting an asymptotic expansion,
\begin{equation}
\rho(\xi)\sim\sum_{j\geq 0}\rho_{q-j}(\xi), \qquad \rho_{q-j}\in S_{q-j}(\T^n_\theta\times\Rn), \label{eq:Symbols.classical-estimates}
\end{equation}
in the sense that $\|\delta^\alpha\partial_\xi^\beta(\rho-\sum_{j<N}\rho_{q-j})(\xi)\|\leq C_{N\alpha\beta}|\xi|^{\Re q-N-|\beta|}$ for $|\xi|\geq 1$; the space is $S^q(\T^n_\theta\times\R^n)$. The corresponding class of \psidos\ is $\Psi^q(\T^n_\theta)$. We also denote by $\Psi^{-\infty}(\T^n_\theta)$ the class of \psidos\ $P_\rho$ with $\rho\in\stS^{-\infty}(\T^n_\theta\times\Rn)$.

\begin{proposition}[see {\cite[Prop.~7.6]{HLP:FC2}}] \label{prop:PsiDOs.composition}
For $i=1,2$, let $P_i\in\Psi^{q_i}(\T^n_\theta)$, $q_i\in\C$, have symbol $\rho_i(\xi)\sim\sum_{j\geq 0}\rho_{i,q_i-j}(\xi)$. The composition $P_1P_2$ is an operator in $\Psi^{q_1+q_2}(\T^n_\theta)$ with symbol $\rho_1\sharp\rho_2(\xi)\sim\sum_{j\geq 0}(\rho_1\sharp\rho_2)_{q_1+q_2-j}(\xi)$, where
\begin{equation*}
(\rho_1\sharp\rho_2)_{q_1+q_2-j}(\xi)=\sum_{k+l+|\alpha|=j}\frac{1}{\alpha!}\,\partial_\xi^\alpha\rho_{1,q_1-k}(\xi)\,\delta^\alpha\rho_{2,q_2-l}(\xi), \qquad j\geq 0.
\end{equation*}
\end{proposition}

In what follows, by a formal adjoint of a linear operator $P:C^\infty(\T^n_\theta) \rightarrow C^\infty(\T^n_\theta)$ we mean a linear operator $P^*:C^\infty(\T^n_\theta) 
\rightarrow C^\infty(\T^n_\theta)$ such that
\begin{equation*}
 \acoup{P^*u}{v}=\acoup{u}{Pv} \qquad \text{for all}\ u,v\in C^\infty(\T^n_\theta). 
\end{equation*}

\begin{proposition}[see {\cite[Prop.~8.3]{HLP:FC2}}] \label{prop:PsiDOs.adjoint}
Let $P\in\Psi^q(\T^n_\theta)$, $q\in\C$, have symbol $\rho(\xi)\sim\sum_{j\geq 0}\rho_{q-j}(\xi)$. Then $P$ has a formal adjoint $P^*\in\Psi^{\bar q}(\T^n_\theta)$, whose symbol $\rho^\star(\xi)\sim\sum_{j\geq 0}\rho^\star_{\bar q-j}(\xi)$ is given by
\begin{equation*}
\rho^\star_{\bar q-j}(\xi)=\sum_{k+|\alpha|=j}\frac{1}{\alpha !}\,\delta^\alpha\partial_\xi^\alpha \left[\rho_{q-k}(\xi)^*\right].
\end{equation*}
\end{proposition}

We say that an operator $P\in\Psi^q(\T^n_\theta)$ is \emph{elliptic} when its \emph{principal symbol} $\rho_q(\xi)$ is invertible for all $\xi\neq 0$. By a parametrix of $P$ we mean an inverse modulo smoothing operators. 

\begin{proposition}[see {\cite[Prop.~11.7]{HLP:FC2}}] \label{prop:PsiDOs.parametrix}
An operator $P\in\Psi^q(\T^n_\theta)$ with symbol $\rho(\xi)\sim\sum_{j\geq 0}\rho_{q-j}(\xi)$ is elliptic if and only if it has 
a parametrix $Q\in\Psi^{-q}(\T^n_\theta)$. Moreover, any such parametrix has symbol $\sigma(\xi)\sim\sum_{j\geq 0}\sigma_{-q-j}(\xi)$, where
\begin{gather*}
 \sigma_{-q}(\xi)=\rho_q(\xi)^{-1},\\
\sigma_{-q-j}(\xi)=-\!\!\!\sum_{\substack{k+l+|\alpha|=j \\ l<j}}\!\! \frac{1}{\alpha !}\rho_q(\xi)^{-1}\partial_\xi^\alpha\rho_{q-k}(\xi)\delta^\alpha\sigma_{-q-l}(\xi), \qquad j\geq 1 .
\end{gather*}
\end{proposition}

Furthermore, any elliptic operator  $P\in\Psi^q(\T^n_\theta)$ satisfies \emph{elliptic regularity}, i.e., $Pu\in W_2^s(\T^n_\theta)$ implies $u\in W_2^{s+\Re q}(\T^n_\theta)$. In addition, if $\Re q>0$, then $P$ is a closed densely-defined Fredholm operator on $L_2(\T^n_\theta)$ with domain $W_2^{\Re q}(\T^n_\theta)$.

Although the symbol of a \psido\ is not unique, there is a \emph{symbol map} $P\rightarrow\rho_{{}_{P}}$ which is a right-inverse of the quantization map $\rho\rightarrow P_\rho$ (see~\cite[Prop.~3.24]{Po:SIGMA20} and~\cite[Prop.~3.20]{LP:FC2}). It is given by
\begin{equation}
\rho_{{}_{P}}(\xi) = \sum_{k\in\Z^n}\chi_0(\xi-k)P(U^k)(U^k)^{-1}, \qquad \xi\in\R^n, \label{eq:PsiDOs.symbol-map-definition}
\end{equation}
where $\chi_0$ is a suitable function in $\cS(\R^n)$ such that $\chi_0(0)=1$, $\chi_0(k)=0$ for $k\in\Z^n\setminus\{0\}$, and $\int\chi_0(\xi)d\xi=1$ (see~\cite[Lem.~13.14 and Rem.~13.17]{HLP:FC2} for the full properties of $\chi_0$; see also~\cite[Lem.~4.5.1]{RT:Birkhauser10}). We then have $P=P_{\rho_{{}_{P}}}$. Moreover, $\rho_{{}_{P}}-\rho\in\stS^{-\infty}(\T^n_\theta\times\R^n)$ for any symbol $\rho$ of $P$. 

\subsection{Holomorphic families of symbols and \psidos}\label{subsec:bg.HolFamilies}
Let $\Omega\subseteq\C$ be open. A family $\rho(z)$, $z\in\Omega$, in $S^\bullet(\T^n_\theta\times\R^n)$ is \emph{holomorphic} when: (i) its order $w(z)$ is holomorphic on $\Omega$; (ii) $\rho(z)$ is holomorphic in $C^\infty(\T^n_\theta\times\R^n)$; and (iii) $\rho(z)\sim\sum_{j\geq 0}\rho_j(z)$ with $\rho_j(z)\in S_{w(z)-j}(\T^n_\theta\times\R^n)$, in the sense that for every compact $K\subseteq\Omega$ and $N\geq 0$,
\begin{equation}
\Bigl\|\delta^\alpha\partial_\xi^\beta\Bigl(\rho(z)-\textstyle\sum_{j<N}\rho_j(z)\Bigr)(\xi)\Bigr\| \leq C_{NK\alpha\beta}|\xi|^{\Re w(z)-N-|\beta|} \quad\forall(z,\xi)\in K\times\{|\xi|\geq 1\}. \label{eq:Hol.hol-family-classical-symbol-estimate}
\end{equation}
A family $P(z)\in\Psi^\bullet(\T^n_\theta)$ is holomorphic when it arises via~(\ref{eq:Intro.quantization}) from a holomorphic family of symbols.

The following lemma shows that the symbol map~(\ref{eq:PsiDOs.symbol-map-definition}) assigns holomorphic families to holomorphic families.

\begin{lemma}[{see~\cite[Lem.~6.26]{LP:FC2}}] \label{lem:hol.local-global}
 Let $P(z)$, ${z\in \Omega}$,  be a family in $\Psi^\bt(\T^n_\theta)$ such that $P(z)$ has order $w(z)$, where $w(z)$ is a holomorphic function on $\Omega$.  Then the following are equivalent:
\begin{enumerate}
\item[(i)] $\rho_{\!{}_{P(z)}}$, ${z\in \Omega}$,  is a holomorphic family in $S^\bt(\T^n_\theta\times \R^n)$ of order $w(z)$. 

 \item[(ii)] $P(z)$, $z\in \Omega$, is a holomorphic family in $\Psi^\bt(\T^n_\theta)$ of order $w(z)$. 
 
 \item[(iii)] $P(z)$ is a holomorphic family in $\Psi^\bt(\T^n_\theta)$ of order $w(z)$ near any point $z_0\in \Omega$. 
\end{enumerate}
\end{lemma}

\begin{proposition}[{see \cite[Cor.~6.34]{LP:FC2}}] \label{prop:Hol.composition-of-psidos}
Let $P(z)$, ${z\in \Omega}$,  and $Q(z)$, ${z\in \Omega}$, be holomorphic families in $\Psi^\bt(\T^n_\theta)$ of respective orders $w(z)$ and $u(z)$. Then $P(z)Q(z)$, ${z\in \Omega}$,  is a holomorphic family in $\Psi^\bt(\T^n_\theta)$ of order $w(z)+u(z)$. 
\end{proposition}

If $\rho(\xi)\in S^q(\T^n_\theta\times\R^{n})$, $q\in \C$, then a \emph{holomorphic gauging} of $\rho(\xi)$ is any family $\rho(z)(\xi)\in \Hol(\C;S^\bt(\T^n_\theta\times\R^{n}))$ of order $z+q$ such that $\rho(0)(\xi)=\rho(\xi)$.

\begin{lemma}[{see~\cite[Lem.~6.36]{LP:FC2}}] \label{lem:Hol.gauging-symbols}
Any symbol $\rho(\xi)\in S^q(\T^n_\theta\times\R^{n})$, $q\in \C$, admits a holomorphic gauging. 
\end{lemma}

A \emph{holomorphic gauging} of $P\in\Psi^q(\T^n_\theta)$ is a holomorphic family $P(z)$, $z\in\C$, of order $q+z$ with $P(0)=P$; every \psido\ admits one~\cite[Prop.~6.39]{LP:FC2}. This device permits analytic continuation arguments throughout.

\subsection{$\Hol_\infty$-families}\label{subsec:bg.HolInfFamilies}
An open set $\Omega\subseteq\C$ is \emph{admissible} when every $z_0\in\Omega$ is in the interior of some closed vertical half-strip $\{a\leq\Re z\leq b\}\cap\{\pm\Im z\geq c\}\subseteq\Omega$ (examples: $\C$, half-planes, quadrants, $\C\setminus A$ for $A\subseteq\R$ closed). Let $\sE$ be a locally convex TVS or a quasi-Banach space. A holomorphic family $f:\Omega\to\sE$ is a \emph{$\Hol_\infty(\Omega)$-family} if it is uniformly bounded on every such half-strip. In what follows we set $\bH_\pm=\{z\in\C;\ \pm\Im z>0\}$.

The following terminology, which was not used in~\cite{LP:FC2}, will be used throughout this paper.

\begin{definition}
Let $\sE$, $\sE_1$ be topological vector spaces, spaces of classical symbols, or spaces of \psidos. We say that a map $\Phi:\sE\rightarrow\sE_1$ is a \emph{$\Hol_\infty$-map} if the following two conditions hold:
\begin{enumerate}
\item[(i)] For any open set $\Omega\subseteq\C$, it gives rise to a map $\Hol(\Omega;\sE) \rightarrow \Hol(\Omega;\sE_1)$.
\item[(ii)] For any admissible set $\Omega\subseteq\C$, it gives rise to a map $\Hol_\infty(\Omega;\sE) \rightarrow \Hol_\infty(\Omega;\sE_1)$.
\end{enumerate}
\end{definition}

A $\Hol_\infty$-family of symbols (resp.\ \psidos) is defined analogously to the holomorphic case, replacing holomorphicity by $\Hol_\infty$-ness (see~\cite[Def.~6.47]{LP:FC2}). More precisely, if $\Omega$ is an admissible open set, then a holomorphic family $\rho(z)$, $z\in \Omega$, in $S^\bt(\T^n_\theta\times \R^n)$ of order $w(z)$ is a $\Hol_\infty(\Omega)$-family when the following conditions are satisfied: (i) for every closed vertical half-strip $\Sigma\subseteq \Omega$, the set $\{\Re w(z); \ z\in \Sigma\}$ is compact; (ii) $\rho(z)$ is a $\Hol_\infty(\Omega)$-family in $C^\infty(\T^n_\theta\times\R^n)$; and (iii) the asymptotic expansion estimates~(\ref{eq:Hol.hol-family-classical-symbol-estimate}) hold uniformly on closed half-strips, i.e., for all multi-orders $\alpha, \beta$, $N\geq 0$ and closed vertical half-strips $\Sigma\subseteq \Omega$, we have
\begin{equation*}
\Bigl\|\delta^\alpha\partial_\xi^\beta\Bigl(\rho(z)-\textstyle\sum_{j<N}\rho_j(z)\Bigr)(\xi)\Bigr\| \leq C_{N\Sigma\alpha\beta}|\xi|^{\Re w(z)-N-|\beta|} \quad\forall(z,\xi)\in\Sigma\times\{|\xi|\geq 1\}.
\end{equation*}

\begin{remark}[{\cf\ \cite[Rem.~6.51]{LP:FC2}}] \label{rmk:unif.continuous-on-standard-symbol-induces-holinfty-map}
Let $\rho(z)$, ${z\in \Omega}$,  be a $\Hol_\infty(\Omega)$-family in $S^\bt(\T^n_\theta \times \R^n)$ of order $w(z)$. If $\Re w(z)\leq m$ on $\Omega$, then $\rho(z)$, ${z\in \Omega}$,  is a   $\Hol_\infty(\Omega)$-family in $\bS^m(\T^n_\theta \times \R^n)$.
\end{remark}

All algebraic properties of holomorphic families (composition, adjoint, symbol map) hold \emph{verbatim} for $\Hol_\infty$-families. In particular, if $P(z)$, $z\in \Omega$, is a $\Hol_\infty(\Omega)$-family in $\Psi^\bt(\T^n_\theta)$ of order $w(z)$, then $\rho_{\!{}_{P(z)}}$, ${z\in \Omega}$,  is a $\Hol_\infty(\Omega)$-family in $S^\bt(\T^n_\theta\times \R^n)$ of order $w(z)$ (see~\cite[Rem.~6.48]{LP:FC2}).

In what follows, we use the following notation introduced in~\cite{Po:SIGMA20}. Given any subset $X\subseteq\C$, we set
\begin{equation*}
\Psi^X(\T^n_\theta) := \bigcup_{q\in X} \Psi^q(\T^n_\theta) , \qquad S^X(\T^n_\theta\times\Rn) := \bigcup_{q\in X} S^q(\T^n_\theta\times\Rn) .
\end{equation*}
By a holomorphic family in $\Psi^X(\T^n_\theta)$ (resp., $S^X(\T^n_\theta\times\Rn)$) we shall mean a holomorphic family in $\Psi^\bt(\T^n_\theta)$ (resp., $S^\bt(\T^n_\theta\times\Rn)$) whose order $w(z)$ takes values in $X$. For $\Hol_\infty(\Omega)$-families we further require that, for every closed vertical half-strip $\Sigma\subseteq \Omega$, the set $w(\Sigma)$ is at positive distance from $\C\setminus X$. In view of the compactness of $\{\Re w(z); \ z\in \Sigma\}$ this is automatic if $X$ is a half-plane of the form $\{\Re q<m\}$. This is also automatic if $\C\setminus X$ is a closed discrete subset of $\R$ and $w(z)$ is of the form $w(z)=az+b$ with $a\in \R$ and $b\in \C$, since in this case $w(\Sigma)$ is either a point or a closed vertical half-strip. All the families of this type that are considered in this paper are of that form. 

As a direct consequence of the fact that the symbol map preserves holomorphic families and $\Hol_\infty$-families we obtain the following lemma.

\begin{lemma} \label{lem:unif.composition-with-quantization-holinfty-map}
Let $\sE$ be a locally convex TVS or a quasi-Banach space, and let $X\subseteq\C$. Then any linear map $\Phi: \Psi^X(\T^n_\theta) \rightarrow \sE$ for which $\rho \rightarrow \Phi(P_\rho)$ is a $\Hol_\infty$-map on $S^X(\T^n_\theta\times\Rn)$ is itself a $\Hol_\infty$-map on $\Psi^X(\T^n_\theta)$.
\end{lemma}

The key mapping property (see~\cite[Props.~6.56--6.57 and Lem.~6.58]{LP:FC2}): if $P(z)$ is holomorphic of order $w(z)$ and $e^{\pm i\alpha z}P(z)$ is $\Hol_\infty$ on $\{\pm\Im z>0\}$ for some $\alpha\geq 0$, then on any vertical strip $\Sigma$ with $\Re w(z)\leq m$:
\begin{itemize}
\item $P(z)\in e^{\alpha|\Im z|}L^\infty(\Sigma;\sL(W_2^{s+m}(\T^n_\theta),W_2^s(\T^n_\theta)))$ for all $s\in\R$;
\item $P(z)\in e^{\alpha|\Im z|}L^\infty(\Sigma;\sL_{n|m|^{-1},\infty})$ if $m<0$;
\item $P(z)\in e^{\alpha|\Im z|}L^\infty(\Sigma;\sL_1)$ if $m<-n$.
\end{itemize}
Here $\sL_p$ (resp. $\sL_{p,\infty}$), $p>0$, is the ideal of Schatten class (resp. weak Schatten class) operators. We refer the reader to~\cite[Appendix A]{LP:FC2}, and the references therein, for the precise definitions.

\subsection{Resolvent and spectral theory}\label{subsec:bg.Resolvent}
A \emph{pseudo-cone} $\Lambda\subseteq\C$ is a connected set that agrees, off some disk about the origin, with a cone $\Theta\subseteq\C^*$ with vertex $0$. We call $\Theta$ the \emph{conical part} of $\Lambda$. Throughout this subsection we fix a real number $w>0$. Given $c>0$, set
\begin{equation*}
\Omega_c(\Theta) = \bigl\{(\xi,\lambda)\in(\R^n\setminus 0)\times\C;\ 
\lambda\in\Theta \ \text{or}\ |\lambda|<c|\xi|^w\bigr\}.
\end{equation*}
Let $N\geq 1$ and let $\Omega\subseteq\R^N\times\C$ be open. The space $C^{\infty,\omega}(\T^n_\theta\times\Omega)$ consists of maps $\Omega\ni(\eta,\lambda)\rightarrow f(\eta,\lambda)\in C^\infty(\T^n_\theta)$ that are smooth in $\eta$ and holomorphic in $\lambda$. Let $m,d\in\R$. The space of \emph{parametric homogeneous symbols} $S^d_m(\T^n_\theta\times\Omega_c(\Theta))$ consists of maps $\rho(\xi;\lambda)\in C^{\infty,\omega}(\T_\theta^n\times\Omega_c(\Theta))$ such that
\begin{enumerate}
\item[(i)] $\rho(t\xi;t^w\lambda) = t^m\rho(\xi;\lambda)$ for all $(\xi,\lambda)\in\Omega_c(\Theta)$ and $t>0$.
\item[(ii)] Given any cone $\Theta'$ such that $\overline{\Theta'}\setminus \{0\} \subseteq \Theta$, for all compacts $K\subseteq \R^n\setminus 0$ and multi-orders $\alpha$, $\beta$, there is $C_{\Theta'K\alpha\beta}>0$ such that $\|\delta^\alpha \partial_\xi^\beta \rho(\xi;\lambda)\| \leq C_{\Theta'K\alpha\beta} (1+|\lambda|)^d$ for all $(\xi,\lambda)\in K\times \Theta'$.
\end{enumerate}
Note that if $c>0$ and $R>0$ is such that $\Lambda \subseteq \Theta \cup D(0,R)$, then $\Omega_c(\Theta) \supseteq ( \R^n \setminus B(r) ) \times \Lambda$ for all $r> (c^{-1}R)^{\frac1{w}}$. The space of \emph{parametric classical symbols} $S^{m,d}(\T^n_\theta\times\Rn\times\Lambda)$ consists of maps $\rho(\xi;\lambda)\in C^{\infty,\omega}(\T_\theta^n\times\Rn\times\Lambda)$ for which there are $c>0$ and $\rho_{m-j}(\xi;\lambda)\in S_{m-j}^d(\T^n_\theta\times\Omega_c(\Theta))$, $j\geq 0$, such that
\begin{equation*}
\rho(\xi;\lambda)\sim\sum_{j\geq 0}\rho_{m-j}(\xi;\lambda),
\end{equation*}
in the sense that, for all $N\geq 0$ and multi-orders $\alpha,\beta$, given any pseudo-cone $\Lambda'\subseteq\subseteq\Lambda$ (i.e., $\overline{\Lambda'}\subseteq \op{Int}(\Lambda)$) and $r>0$ such that $ \Omega_c(\Theta) \supseteq \big( \R^n \setminus B(r) \big) \times \Lambda'$, as soon as $J$ is large enough there is $C_{\Lambda'NJr\alpha \beta}>0$ such that, for all $(\xi,\lambda)\in (\R^n\setminus B(r)) \times\Lambda'$, we have 
\begin{equation*}
 \big\| \delta^\alpha \partial_\xi^\beta \big(\rho-\sum_{j<J}\rho_{m-j}\big)(\xi;\lambda)\big\| \leq C_{\Lambda'NJr\alpha \beta}|\xi|^{-N}(1+|\lambda|)^{d} . 
\end{equation*}
For $m,d\in\R$, the space of \emph{parametric \psidos} $\Psi^{m,d}(\T^n_\theta;\Lambda)$ consists of families of operators $P_\rho(\lambda): C^\infty(\T^n_\theta) \rightarrow C^\infty(\T^n_\theta)$ with $\rho(\xi;\lambda)\in S^{m,d}(\T^n_\theta\times\Rn\times\Lambda)$.

Let $P\in\Psi^w(\T^n_\theta)$, $w>0$, be elliptic. The \emph{elliptic parameter set},
\begin{equation*}
\Theta(P) = \C^*\setminus\biggl[\bigcup_{\xi\in\R^n\setminus 0}\Sp(\rho_w(\xi))\biggr],
\end{equation*}
is an open cone. When $\Theta(P)\neq\emptyset$ the spectrum of $P$ is discrete; removing from $\Theta(P)$ all rays through eigenvalues gives a cone $\check\Theta(P)$. This is an open cone, since any closed cone $\Theta'$ such that $\Theta'\setminus\{0\}\subseteq\Theta(P)$ contains at most finitely many eigenvalues of $P$ (see~\cite[Thm.~6.10]{LP:FC1}). Every ray in $\check\Theta(P)$ is a \emph{ray of minimal growth}: $\|(P-\lambda)^{-1}\|=O(|\lambda|^{-1})$ as $\lambda\to\infty$ along it. Let us denote $r_0=\dist(0,\Sp(P)\cap\C^*)$. The pseudo-cone,
\begin{equation*}
\Lambda(P) = \begin{cases}\check\Theta(P)\cup D(0,r_0) & 0\notin\Sp(P),\\ \check\Theta(P)\cup[D(0,r_0)\setminus\{0\}] & 0\in\Sp(P),\end{cases}
\end{equation*}
is the natural domain of the resolvent.

\begin{theorem}[{\cite[Thm.~6.19]{LP:FC1}}]\label{thm:bg.resolvent}
The resolvent $(P-\lambda)^{-1}$ belongs to $\Psi^{-w,-1}(\T^n_\theta;\Lambda(P))$ with symbol $\sigma(\xi;\lambda)\sim\sum_{j\geq 0}\sigma_{-w-j}(\xi;\lambda)$, where
\begin{gather}
\sigma_{-w}(\xi;\lambda) = (\rho_w(\xi)-\lambda)^{-1}, \label{eq:Resolvent.symbol-resolvent1}\\
\sigma_{-w-j}(\xi;\lambda) = -\!\!\sum_{\substack{k+l+|\alpha|=j\\l<j}}\frac{1}{\alpha!}(\rho_w(\xi)-\lambda)^{-1}\partial_\xi^\alpha\rho_{w-k}(\xi)\,\delta^\alpha\sigma_{-w-l}(\xi;\lambda), \quad j\geq 1.\label{eq:Resolvent.symbol-resolvent2}
\end{gather}
\end{theorem}

The spectrum of $P$ is either all of $\C$ or an unbounded discrete set consisting of isolated eigenvalues with finite multiplicity (see~\cite{HLP:FC2}).
 
Recall that the generalized eigenspace $E_\lambda(P)=\bigcup_{\ell\geq 1}\ker(P-\lambda)^\ell$ is finite-dimensional and lies in $C^\infty(\T^n_\theta)$ for each $\lambda\in\Sp(P)$. The Riesz projection $\Pi_\lambda(P)=\frac{1}{2\pi i}\int_{|\zeta-\lambda|=r}(\zeta-P)^{-1}d\zeta$ is a smoothing operator and the projection onto $E_\lambda(P)$ along $E_{\bar\lambda}(P^*)^\perp$. The \emph{partial inverse} $P^{-1}$, which inverts $P$ on $E_0(P^*)^\perp$ and annihilates $E_0(P)$, lies in $\Psi^{-w}(\T^n_\theta)$.

\subsection{Complex powers}\label{subsec:bg.Powers}
Fix a ray $L_\phi=\{\arg\lambda=\phi\}\subseteq\check\Theta(P)$ and let $\lambda_\phi^z=|\lambda|^ze^{iz\arg_\phi\lambda}$ be the associated determination of $\lambda^z$, where $\arg_\phi:\C^*\setminus L_\phi\to(\phi-2\pi,\phi)$. For the keyhole contour $\Gamma=\Gamma(\phi,\phi-2\pi,r)$ (running from $\infty$ along $L_\phi$ to a small circle of radius $r$ about $0$, then back to $\infty$ along $L_{\phi-2\pi}$) with $r<r_0$, define
\begin{equation}
P_\phi^z := \frac{i}{2\pi}\int_\Gamma\lambda_\phi^z(P-\lambda)^{-1}d\lambda, \qquad \Re z<0. \label{eq:powers.int-definition}
\end{equation}
This extends to all $z\in\C$ by
\begin{equation}
P_\phi^z:=P^kP_\phi^{z-k}, \label{eq:powers.int-definition2}
\end{equation}
for any integer $k>\Re z$. The extension is consistent by the semigroup property. In what follows, for $k\in \N$ we denote by $P^{-k}$ the partial inverse of $P^k$, i.e., $P^{-k}=(P^{-1})^k$. For the extension to non-negative integers, $P_\phi^\ell=(1-\Pi_0(P))P^\ell$ for $\ell\in\N_0$, so $P_\phi^0=1-\Pi_0(P)$.

\begin{theorem}[{\cite[Thm.~7.17]{LP:FC2}}]\label{thm:powers.complex-powers}
The following hold.
\begin{enumerate}
\item $P_\phi^{z_1+z_2}=P_\phi^{z_1}P_\phi^{z_2}$ for all $z_1,z_2\in\C$; $P_\phi^{-k}=P^{-k}$ for $k\in\N$.
\item $P_\phi^z$, $z\in\C$, is a holomorphic family in $\Psi^\bullet(\T^n_\theta)$ of order $wz$.
\item The homogeneous symbol of degree $wz-j$ of $P_\phi^z$ is
\begin{equation}
\rho_j(z)(\xi) = \frac{i}{2\pi}\int_{\gamma_\xi}\lambda_\phi^z\,\sigma_{-w-j}(\xi;\lambda)\,d\lambda, \qquad \xi\neq 0, \label{eq:Powers.homogeneous-symbols}
\end{equation}
where $\sigma_{-w-j}(\xi;\lambda)$ is given by~\eqref{eq:Resolvent.symbol-resolvent1}--\eqref{eq:Resolvent.symbol-resolvent2} and $\gamma_\xi$ is any positively oriented Jordan curve in $\C^*\setminus L_\phi$ enclosing $\Sp(\rho_w(\xi))$. In particular, the principal symbol of $P_\phi^z$ is $\rho_w(\xi)_\phi^z$.
\end{enumerate}
\end{theorem}

Suppose now that the ray $L_\pi=\{\arg\lambda=\pi\}$ is contained in $\check\Theta(P)$. As $\check\Theta(P)$ is an open cone, it then contains the closed angular sector $\{\alpha\leq\arg\lambda\leq 2\pi-\alpha\}$ for some $\alpha\in(0,\pi)$. We set
\begin{equation}
\alpha_0 = \inf\bigl\{\alpha\in(0,\pi);\;\check\Theta(P)\supseteq\{\alpha\leq\arg\lambda\leq 2\pi-\alpha\}\bigr\}. \label{eq:Powers.alpha0-definition}
\end{equation}
Thus, $\alpha_0\in[0,\pi)$ and $\check\Theta(P)\supseteq\{\alpha\leq\arg\lambda\leq 2\pi-\alpha\}$ for all $\alpha\in(\alpha_0,\pi)$. We set $P^z:=P_\pi^z$ for the choice $\phi=\pi$.

\begin{theorem}[{\cite[Thm.~7.30 and Prop.~7.33]{LP:FC2}}]\label{thm:unif.complex-powers}
Let $A\in\Psi^q(\T^n_\theta)$, $q\in\C$. Then $AP^z$, $z\in\C$, is a holomorphic family in $\Psi^\bt(\T^n_\theta)$ of order $q+wz$ such that
\begin{equation*}
e^{\pm i\alpha z}AP^z\in\Hol_\infty(\bH_\pm;\Psi^\bullet(\T^n_\theta)) \qquad \forall\alpha\in(\alpha_0,\pi).
\end{equation*}
\end{theorem}

By combining Theorem~\ref{thm:unif.complex-powers} and the mapping properties of $\Hol_\infty$-families, for any $\alpha\in(\alpha_0,\pi)$ and closed vertical strip $\Sigma=\{a\leq\Re z\leq mw^{-1}\}$: $P^z\in e^{\alpha|\Im z|}L^\infty(\Sigma;\sL(W_2^{s+m},W_2^s))$ for all $s$; $P^z\in e^{\alpha|\Im z|}L^\infty(\Sigma;\sL_{n|m|^{-1},\infty})$ for $m<0$; and, when $\alpha_0<\pi/2$, for every $\epsilon\in(0,\pi/2-\alpha_0)$ we have
\begin{equation*}
|\Gamma(z)\Tr[P^{-z}]|\leq C_{\Sigma,\epsilon}\,e^{-\epsilon|\Im z|} \qquad\forall z\in\Sigma\subseteq\{\Re z>nw^{-1}\},
\end{equation*}
i.e., $\Gamma(z)\Tr[P^{-z}]$ decays exponentially on vertical strips in the half-plane $\Re z>nw^{-1}$ (see~\cite[Thm.~7.35]{LP:FC2}).

For any elliptic $P\in\Psi^w(\T^n_\theta)$, its absolute value $|P|=(P^*P)^{1/2}$ is a positive selfadjoint elliptic \psido\ of order $w$ with principal symbol $|\rho_w(\xi)|$~\cite[Thm.~7.5]{LP:FC1}, and $\check\Theta(|P|)=\C\setminus[0,\infty)$:

\begin{corollary}[{\cite[Prop.~7.25]{LP:FC2}}]\label{cor:powers.absolute-value}
$|P|^z$, $z\in\C$, is a holomorphic family in $\Psi^\bullet(\T^n_\theta)$ of order $wz$ with principal symbol $|\rho_w(\xi)|^z$, and $e^{\pm i\alpha z}|P|^z\in\Hol_\infty(\bH_\pm;\Psi^\bullet(\T^n_\theta))$ for all $\alpha\in(0,\pi)$.
\end{corollary}

\subsection{Sectorial projections}\label{subsec:bg.LogSect}

Given a second ray $L_{\phi'}\subseteq\check\Theta(P)$ with $\phi<\phi'\leq\phi+2\pi$, the \emph{sectorial projection} on the sector $S_{\phi,\phi'}=\{\phi<\arg\lambda<\phi'\}$ is
\begin{equation}
\Pi_{\phi,\phi'}(P) := \frac{i}{2\pi}\int_{\Gamma(\phi',\phi,r)}\lambda^{-1}P(P-\lambda)^{-1}d\lambda \;\in\Psi^0(\T^n_\theta), \label{eq:sectorial.sectorial-projection-def}
\end{equation}
where $\Gamma(\phi',\phi,r)$ is the keyhole contour from $L_{\phi'}$ to $L_\phi$ encircling the origin. This is a bounded idempotent on $L_2(\T^n_\theta)$ whose range (resp.\ nullspace) is the closed span of generalized eigenspaces of eigenvalues in $S_{\phi,\phi'}$ (resp.\ outside $\overline{S_{\phi,\phi'}}$). When $\phi'=\phi+2\pi$ we have $\Pi_{\phi,\phi'}(P)=1-\Pi_0(P)$ (see~\cite[Rem.~9.7]{LP:FC2}). Its symbol is given explicitly by~\cite[Prop.~9.1]{LP:FC2}:
\begin{equation}
\pi_{-j}(\xi) = \frac{i}{2\pi}\int_{\gamma_{\xi,\phi,\phi'}}\sigma_{-w-j}(\xi;\lambda)\,d\lambda, \qquad \xi\neq 0, \label{eq:Powers.homogeneous-symbols-sectorial}
\end{equation}
where $\gamma_{\xi,\phi,\phi'}$ encloses $\Sp(\rho_w(\xi))\cap S_{\phi,\phi'}$; the principal symbol of $\Pi_{\phi,\phi'}(P)$ is the sectorial projection $\Pi_{\phi,\phi'}(\rho_w(\xi))$. The sectorial projection $\Pi_{\phi,\phi'}(P)$ is smoothing if and only if $S_{\phi,\phi'}\subseteq\Theta(P)$.

The following \emph{asymmetry formula} relates powers to sectorial projections.

\begin{theorem}[{see~\cite[Thm.~9.13]{LP:FC2}}] \label{thm:powers.asymmetry}
We have 
\begin{equation*}
 P_\phi^z-P_{\phi'}^z = \left(1-e^{2i\pi z}\right) \Pi_{\phi,\phi'}(P)P_\phi^z \qquad \forall z\in \C. 
\end{equation*}
\end{theorem}

\section{Noncommutative Residue and Canonical Trace} \label{sec:NCRes}
This section constructs the two fundamental spectral functionals attached to pseudodifferential operators on $\T^n_\theta$: the noncommutative residue and the canonical trace. We begin with the trace density $t_P$ of an operator of order~$<-n$ and record its continuity and its $\Hol_\infty$-dependence on $P$. We then analytically continue the map $P\rightarrow t_P$ to non-integer order \psidos\ by means of holomorphic families of \psidos; this produces the canonical trace $\TR$, and its residues at integer order \psidos\ give the noncommutative residue $\Res$. We establish their basic properties, including the trace properties of $\TR$ and $\Res$. We also recall that $\Res$ is the unique trace up to constant multiple on the algebra of integer order \psidos. Finally, we introduce a functional $\widehat{\TR}$ on integer order \psidos, which extends the ordinary trace and gives the part of the finite part of the canonical trace that does not depend on the gauging.

\subsection{Trace densities of \psidos} If $P=P_\rho$ with $\rho(\xi)\in \bS^{m}(\T^n_\theta\times \R^n)$, $m<-n$, we set 
\begin{equation} \label{eq:NCRes.trace-density-definition}
 t_P=\sum_{k\in \Z^n} \rho(k)\in C^\infty(\T^n_\theta). 
\end{equation}
As by~(\ref{eq:PsiDOs.toroidal-def}) we have $\rho(k)=P(U^k)(U^k)^{-1}$, $k\in \Z^n$, we see that $t_P$ depends only on $P$, not on the choice of the symbol $\rho(\xi)$. Moreover, as $m<-n$ the estimates~(\ref{eq:Symbols.standard-estimates}) ensure that the above series converges in $C^\infty(\T^n_\theta)$. In fact, we have the following continuity result. 

\begin{lemma} \label{lem:NCRes.trace-continuous-on-standard-symbols}
 For any $m<-n$, the map $\rho \rightarrow t_{P_\rho}$ is a continuous linear map from $\bS^m(\T^n_\theta\times \R^n)$ to $C^\infty(\T^n_\theta)$.
\end{lemma}

In what follows we denote by $\Psi^{<-n}(\T^n_\theta)$ (resp., $S^{<-n}(\T^n_\theta\times\Rn)$) the class of classical \psidos\ (resp., symbols) associated with $X = \{\Re q < -n\}$. Combining Lemma~\ref{lem:NCRes.trace-continuous-on-standard-symbols} with Remark~\ref{rmk:unif.continuous-on-standard-symbol-induces-holinfty-map} and Lemma~\ref{lem:unif.composition-with-quantization-holinfty-map} immediately gives the following result.

\begin{lemma} \label{lem:NCRes.trace-density-holinfty-family}
 The map $P \rightarrow t_P$ is a $\Hol_\infty$-map from $\Psi^{<-n}(\T^n_\theta)$ to $C^\infty(\T^n_\theta)$. 
\end{lemma}

 As $\acoup{P(U^k)}{U^k}=\tau\big[P(U^k)(U^k)^*\big]=\tau[\rho(k)]$, we get
\begin{equation*}
\Tr[P] = \sum_{k\in\Z^n} \acoup{P(U^k)} {U^k} = \sum_{k\in\Z^n} \tau[\rho(k)] = \tau \left( \sum_{k\in\Z^n} \rho(k) \right) =\tau\big[t_P\big]. 
\end{equation*}
More generally, if $a\in C^\infty(\T^n_\theta)$, then $aP=P_{a\rho}$, and so $ t_{aP}= \sum a\rho(k)=at_P$. Thus, 
\begin{equation*}
 \Tr\big[aP\big]=\tau\big[t_{aP}\big]=\tau\big[a t_P\big]\qquad \text{for all}\ a\in C^\infty(\T^n_\theta). 
\end{equation*}
Because of this we shall call $t_P$ the \emph{trace density} of $P$.

\subsection{Analytic extension of $P\rightarrow t_P$} 
We shall now get a holomorphic extension of the trace-density map to non-integer order \psidos\ (see Proposition~\ref{prop:NCRes.trace-density-extension}). In order to achieve this it is convenient to get an integral formula for $t_P$. 

For $m<-n$ we define
\begin{equation*}
L(\rho) = \int_{\Rn}\rho(\xi)d\xi , \qquad \rho\in\bS^m(\T_\theta^n\times\Rn) .
\end{equation*}
The estimates~(\ref{eq:Symbols.standard-estimates}) ensure that the above integral converges in $C^\infty(\T_\theta^n)$ and we get a continuous linear map $L:\bS^m(\T_\theta^n\times\Rn)\rightarrow C^\infty(\T_\theta^n)$ for any $m<-n$. It then follows from Remark~\ref{rmk:unif.continuous-on-standard-symbol-induces-holinfty-map} that it induces a $\Hol_\infty$-map $L:S^{<-n}(\T^n_\theta\times \R^n)\rightarrow C^\infty(\T^n_\theta)$. 

Given $\rho(\xi)\in\stS^m(\T^n_\theta\times\Rn)$, we define the symbol $\tilde{\rho}\in\stS^m(\T^n_\theta\times\Rn)$ which agrees with $\rho$ on $\Z^n$ (\cf\ \cite[Lem.~13.18]{HLP:FC2}) by
\begin{equation*}
\tilde{\rho}(\xi) = \sum_{k\in\Z^n} \chi_0(\xi-k)\rho(k) , \qquad \xi\in\Rn,
\end{equation*}
where $\chi_0\in\cS(\Rn)$ is the function in~(\ref{eq:PsiDOs.symbol-map-definition}). If $m<-n$, then the series converges in $L^1(\Rn;C(\T_\theta^n))$, and so by using the equality $\int_{\Rn}\chi_0(\xi)d\xi = 1$ we obtain
\begin{equation*}
L(\tilde{\rho}) = \sum_{k\in\Z^n}\int_{\Rn}\chi_0(\xi-k)\rho(k) d\xi = \sum_{k\in\Z^n} \left( \int_{\Rn}\chi_0(\xi)d\xi \right) \rho(k) = \sum_{k\in\Z^n}\rho(k).  
\end{equation*}
If $P = P_\rho$, then $\rho_{\!{}_{P}}=\tilde{\rho}$, and so by the very definition~(\ref{eq:NCRes.trace-density-definition}) of $t_P$ we get
\begin{equation} \label{eq:NCRes.trace-density-L-operator-expression}
 t_P=\sum_{k\in \Z^n} \rho(k)=L(\tilde{\rho})=L(\rho_{\!{}_{P}}). 
\end{equation}
This yields an alternative formula for the trace density $t_P$. It follows from this formula and Lemma~\ref{lem:NCRes.trace-density-holinfty-family} that in order to get a holomorphic extension to $\Psi^{\C\setminus \Z_{\geq -n}}(\T^n_\theta)$ of the trace density $P\rightarrow t_P$ we only need to construct an analytic extension of the map $L$ to $S^{\C\setminus \Z_{\geq -n}}(\T^n_\theta\times \R^n)$. 

In what follows, if $\rho(\xi)\sim\sum_{j\geq 0}\rho_{q-j}(\xi)$ is a symbol in $S^q(\T_\theta^n\times\Rn)$, we set
\begin{equation} \label{eq:NCRes.gammaj-definition}
\gamma_j(\rho) = \int_{\bS^{n-1}}\rho_{q-j}(\xi)d\xi , \qquad j=0,1,\ldots .
\end{equation}
The fact that $\rho_{q-j}(\xi)\in C^\infty(\T_\theta^n\times(\Rn\setminus 0))$ ensures that $\gamma_j(\rho)\in C^\infty(\T_\theta^n)$.

\begin{lemma}[compare~\cite{LNP:TAMS16, Po:SIGMA20}] \label{lem:heat.L-map-meromorphic-extension1}
The map $L:S^{<-n}(\T_\theta^n\times\Rn)\rightarrow C^\infty(\T_\theta^n)$ uniquely extends to a $\Hol_\infty$-map $\tilde{L}:S^{\C\setminus\Z_{\geq-n}}(\T_\theta^n\times\Rn)\rightarrow C^\infty(\T_\theta^n)$, which is given by Eqs.~(\ref{eq:heat.LN-map-def})--(\ref{eq:heat.Ltilde-map-definition}) (see below). 
\end{lemma}
\begin{proof}
The uniqueness follows from the fact that any symbol $\rho(\xi)\in S^{q}(\T_\theta^n\times\Rn)$, $q\in \C\setminus\Z_{\geq-n}$, admits a holomorphic gauging (\cf\ Lemma~\ref{lem:Hol.gauging-symbols}). More precisely,  a holomorphic gauging for $\rho$ is a holomorphic family 
$\rho(z)$, $z\in\C$, in $S^\bt(\T_\theta^n\times\Rn)$ of order $q+z$ such that $\rho(0) = \rho$. Thus, if $\tilde{L}_1$ and $\tilde{L}_2$ are two holomorphic extensions of $L$ to $S^{\C\setminus\Z_{\geq-n}}(\T_\theta^n\times\Rn)$, then $\tilde{L}_1(\rho(z)) = \tilde{L}_2(\rho(z)) = L(\rho(z))$ for $\Re(q+z)<-n$, and so $\tilde{L}_1(\rho(z)) = \tilde{L}_2(\rho(z))$ for all $z\in\C$ such that $q+z\notin\Z_{\geq-n}$. In particular, for $z=0$ we have $\tilde{L}_1(\rho) = \tilde{L}_2(\rho)$, and hence $\tilde{L}_1$ and $\tilde{L}_2$ agree. 

Let us now establish existence. If $\rho(\xi)\in\bS^m(\T_\theta^n\times\Rn)$, $m\in\R$, we set
\begin{equation*}
L''(\rho) = \int_{|\xi|\leq 1}\rho(\xi)d\xi .
\end{equation*}
The fact that $\rho(\xi)\in C^\infty(\T_\theta^n\times\Rn)$ ensures that $L''(\rho)\in C^\infty(\T_\theta^n)$. In fact, this defines a continuous linear map $L'':\bS^m(\T_\theta^n\times\Rn)\rightarrow C^\infty(\T_\theta^n)$ for every $m\in\R$, and so by Remark~\ref{rmk:unif.continuous-on-standard-symbol-induces-holinfty-map} it induces a $\Hol_\infty$-map from $S^\bt(\T_\theta^n\times\Rn)$ to $C^\infty(\T_\theta^n)$. 

Let $N\geq 0$, and set $A_N = \{\Re{z}<-n+N\}\setminus\{-n,\ldots,-n+N-1\}$ (with the convention that $A_0 = \{\Re{z}<-n\}$). If $\rho(\xi)\sim\sum_{j\geq 0}\rho_{q-j}(\xi)$ is a symbol in $S^q(\T_\theta^n\times\Rn)$ with $\Re{q}<-n+N$, we define
\begin{equation*}
L_N'(\rho) = \int_{|\xi|\geq 1} \Big( \rho(\xi) - \sum_{j<N}\rho_{q-j}(\xi) \Big) d\xi .
\end{equation*}
The fact that $\rho(\xi)\in C^\infty(\T_\theta^n\times\Rn)$ and $\rho_{q-j}(\xi)\in C^\infty(\T_\theta^n\times(\Rn\setminus 0))$, $j\geq 0$, and the estimates~(\ref{eq:Symbols.classical-estimates}) ensure that $L_N'(\rho)\in C^\infty(\T_\theta^n)$. If $q\in A_N$ we further define
\begin{equation} \label{eq:heat.LN-map-def}
L_N(\rho) = L_N'(\rho) + L''(\rho) - \sum_{j<N}\frac{1}{q+n-j}\gamma_j(\rho) .
\end{equation}

Bearing this in mind, let $\rho(\xi)\sim\sum_{j\geq 0}\rho_{q-j}(\xi)$ be a symbol in $S^q(\T_\theta^n\times\Rn)$, $\Re{q}<-n$. Given any $N\geq 0$, we have
\begin{equation*}
L(\rho) = \int_{|\xi|\geq 1} \Big( \rho(\xi) - \sum_{j<N}\rho_{q-j}(\xi) \Big) d\xi + \int_{|\xi|\leq 1}\rho(\xi) d\xi + \sum_{j<N}\int_{|\xi|\geq 1}\rho_{q-j}(\xi) d\xi .
\end{equation*}
Note that
\begin{align*}
\int_{|\xi|\geq 1}\rho_{q-j}(\xi) d\xi &= \int_1^\infty\int_{\bS^{n-1}}\rho_{q-j}(t\xi)t^n \frac{dt}{t}d\xi \\
&= \left( \int_1^\infty t^{q+n-j}\frac{dt}{t} \right) \left( \int_{\bS^{n-1}}\rho_{q-j}(\xi)d\xi \right) \\
&= -\frac{1}{q+n-j}\gamma_j(\rho) .
\end{align*}
Combining this with the definitions of $L_N'$ and $L''$ above we see that
\begin{equation} \label{eq:NCRes.Ltilde-map-extends-L}
L(\rho) = L_N'(\rho) + L''(\rho) - \sum_{j<N}\frac{1}{q+n-j}\gamma_j(\rho) = L_N(\rho) .
\end{equation}
Similarly, if $\rho(\xi)\sim\sum_{j\geq 0}\rho_{q-j}(\xi)$ is a symbol in $S^q(\T_\theta^n\times\Rn)$ with $\Re{q}<-n+N$, then
\begin{equation*}
L_{N+1}(\rho)-L_N(\rho) = -\int_{|\xi|\geq 1}\rho_{q-N}(\xi)d\xi - \frac{1}{q+n-N}\gamma_N(\rho) = 0 .
\end{equation*}
An immediate induction then gives
\begin{equation} \label{eq:NCRes.Ltilde-map-well-definedness}
L_{N+\ell}(\rho) = L_N(\rho) \qquad\forall \ell \geq 0 .
\end{equation}

It follows from all this that we may define a map $\tilde{L}: S^{\C\setminus\Z_{\geq-n}}(\T_\theta^n\times\Rn)\rightarrow C^\infty(\T_\theta^n)$ by letting
\begin{equation} \label{eq:heat.Ltilde-map-definition}
\tilde{L}(\rho) = L_N(\rho) \qquad \text{if $\rho(\xi)\in S^q(\T_\theta^n\times\Rn)$, $q\in\C\setminus\Z_{\geq-n}$} ,
\end{equation}
where $N$ is any integer $\geq 0$ such that $\Re{q}<-n+N$. By~(\ref{eq:NCRes.Ltilde-map-well-definedness}) this map is well defined and by~(\ref{eq:NCRes.Ltilde-map-extends-L}) it extends the map $L$ to $S^{\C\setminus\Z_{\geq-n}}(\T_\theta^n\times\Rn)$.

It remains to show that $\tilde{L}$ is a $\Hol_\infty$-map. If $\rho(z)$, $z\in\Omega$, is a holomorphic family in $S^\bt(\T_\theta^n\times\Rn)$ of order $w(z)$ such that $w(z)\in A_N$ for all $z\in \Omega$, then
\begin{equation} \label{eq:heat.Ltilde-def-holomorphic-family}
\tilde{L}(\rho(z)) = L_N'(\rho(z)) + L''(\rho(z)) - \sum_{j<N}\frac{1}{w(z)+n-j}\gamma_j(\rho(z)) .
\end{equation}
As $L''$ is a $\Hol_\infty$-map on $S^\bt(\T^n_\theta\times \R^n)$ we see that $L''(\rho(z))$ is a $\Hol(\Omega)$-family in $C^\infty(\T_\theta^n)$. This is even a $\Hol_\infty$-family if $\rho(z)$, $z\in\Omega$, is a $\Hol_\infty(\Omega)$-family. 

Expand $\rho(z)\sim\sum_{j\geq 0}\rho_j(z)$, where  $\rho_j(z)\in S_{w(z)-j}(\T_\theta^n\times\Rn)$ and $\sim$ is meant in the sense of~(\ref{eq:Hol.hol-family-classical-symbol-estimate}). We have 
\begin{equation*}
\gamma_j(\rho(z)) = \int_{\bS^{n-1}}\rho_j(z)(\xi)d\xi, \qquad z\in \Omega.
\end{equation*}
The fact that  $\rho_j(z)(\xi)\in\Hol(\Omega;C^\infty(\T_\theta^n\times(\Rn\setminus 0)))$ (\cf\ \cite[Lem.~6.18]{LP:FC2}) ensures that $\gamma_j(\rho(z))$, $z\in \Omega$, is a holomorphic family in $C^\infty(\T_\theta^n)$. If $\rho(z)$, $z\in\Omega$, is a $\Hol_\infty(\Omega)$-family, then  $\gamma_j(\rho(z))$, $z\in \Omega$, is a $\Hol_\infty(\Omega)$-family in $C^\infty(\T_\theta^n)$.

Moreover, we have
\begin{equation*}
L_N'(\rho(z)) = \int_{|\xi|\geq 1} \Big( \rho(z)(\xi) - \sum_{j<N}\rho_j(z)(\xi) \Big) d\xi .
\end{equation*}
The fact that $\rho(z)(\xi)\in\Hol(\Omega;C^\infty(\T_\theta^n\times\Rn))$ and $\rho_j(z)(\xi)\in\Hol(\Omega;C^\infty(\T_\theta^n\times(\Rn\setminus 0)))$, $j\geq 0$, together with the estimates~(\ref{eq:Hol.hol-family-classical-symbol-estimate}) ensure that the above integral converges in $\Hol(\Omega;C^\infty(\T_\theta^n))$, and so $L_N'(\rho(z))$ is a $\Hol(\Omega)$-family in $C^\infty(\T_\theta^n)$. We even obtain a $\Hol_\infty(\Omega)$-family if $\rho(z)$, $z\in\Omega$, is a $\Hol_\infty(\Omega)$-family of symbols.

All this shows that the summands in~(\ref{eq:heat.Ltilde-def-holomorphic-family}) are $\Hol(\Omega)$-families in $C^\infty(\T_\theta^n)$, and so $\tilde{L}(\rho(z))$ is a $\Hol(\Omega)$-family in $C^\infty(\T_\theta^n)$. If $\rho(z)$, $z\in\Omega$,  is a $\Hol_\infty(\Omega)$-family, then all these summands are $\Hol_\infty(\Omega)$-families. Moreover, in this case, for any closed vertical half-strip $\Sigma\subseteq \Omega$, the set $w(\Sigma)$ is at positive distance from $\C\setminus A_N$, and hence is at positive distance from $\{-n,\ldots,-n+N-1\}$. Thus, the functions $(w(z)+n-j)^{-1}$, $j<N$, are bounded on $\Sigma$. It follows that $\tilde{L}(\rho(z))$ is a $\Hol_\infty(\Omega)$-family in $C^\infty(\T_\theta^n)$. This shows that $\tilde{L}$ is a $\Hol_\infty$-map from $S^{A_N}(\T_\theta^n\times\Rn)$ to $C^\infty(\T_\theta^n)$ for all $N\geq 0$. More generally, if $\rho(z)$, $z\in\Omega$, is a holomorphic family (resp., $\Hol_\infty(\Omega)$-family) in $S^{\C\setminus\Z_{\geq-n}}(\T_\theta^n\times\Rn)$ of order $w(z)$, then $\Re w(z)$ is bounded from above near any point of $\Omega$ (resp., on any closed vertical half-strip $\Sigma\subseteq \Omega$). Therefore, the above arguments show that $\tilde{L}(\rho(z))$ is holomorphic near any point of $\Omega$ (resp., bounded on $\Sigma$). It follows that $\tilde{L}$ is a $\Hol_\infty$-map on $S^{\C\setminus\Z_{\geq-n}}(\T_\theta^n\times\Rn)$. The proof is complete. 
\end{proof}

\begin{remark}
 The proof of uniqueness actually shows that $\tilde{L}$ is the unique holomorphic extension of $L$, not just the unique $\Hol_\infty$-extension. 
\end{remark}

\begin{remark}
 The approach of the proof of Lemma~\ref{lem:heat.L-map-meromorphic-extension1} is similar to the approaches in~\cite{CM:GAFA95} and~\cite{KV:GDEO} for scalar symbols on $\R^n$. There are alternative ways to prove the holomorphic extension of the map $L$ (see, e.g., \cite{Gu:AIM93, Le:AGAG99, PS:GAFA07}). The novelty here is that we get a $\Hol_\infty$-extension, not just a holomorphic extension. Moreover, the approach can be easily generalized to smooth families (see~\cite{LP:SG4}). 
 \end{remark}

Suppose  that $\sE$ is a locally convex topological vector space and $\Omega$ is an open subset of $\C$.  Given $z_0\in\Omega$, we say that a holomorphic map $u:\Omega\setminus\{z_0\}\rightarrow\sE$ has a  \emph{meromorphic singularity} in $\sE$ at $z=z_0$ if there are $u_{-1},\ldots,u_{-\nu}$ in $\sE$ such that 
\begin{equation*}
u(z) = \frac{u_{-1}}{z-z_0} + \cdots + \frac{u_{-\nu}}{(z-z_0)^\nu} + v(z) \qquad \text{near $z_0$} ,
\end{equation*}
where $v(z)$ is a holomorphic $\sE$-valued map near $z=z_0$. We call $u_{-1}$ the \emph{residue} of $u(z)$ at $z_0$ and denote it by $\Res_{z=z_0}u(z)$. We also define the \emph{finite part} of $u(z)$ at $z_0$ by
\begin{equation*}
 \FP_{z=z_0}u(z) := v(z_0)= \lim_{z\rightarrow z_0} \Big( u(z) - \sum_{1\leq j\leq \nu} \frac{u_{-j}}{(z-z_0)^j} \Big). 
\end{equation*}

In what follows, given any $\rho(\xi)\in S^m(\T^n_\theta\times \R^n)$, $m\in \Z$, with $\rho(\xi)\sim \sum \rho_{m-j}(\xi)$, we set 
\begin{equation} \label{eq:heat.Lhat-def}
\hat{L}(\rho) = \int_{|\xi|\geq 1} \Big( \rho-\sum_{j\leq m+n}\rho_{m-j} \Big)(\xi) d\xi + \int_{|\xi|\leq 1} \Big( \rho-\sum_{j<m+n}\rho_{m-j} \Big)(\xi) d\xi .
\end{equation}
Note that the r.h.s.\ above does not depend on $m$. Therefore, we have a well-defined linear map $\hat{L}:S^{\Z}(\T^n_\theta\times \R^n)\rightarrow C^\infty(\T^n_\theta)$. It agrees with the map $L$ on $S^{\Z_{<-n}}(\T^n_\theta\times \R^n)$.

\begin{lemma}[compare~\cite{LNP:TAMS16, Po:SIGMA20}] \label{lem:heat.L-map-meromorphic-extension2}
Let $\rho(\xi)\in S^m(\T_\theta^n\times\Rn)$, $m\in\Z_{\geq-n}$. Given any holomorphic gauging $\rho(z)$, $z\in\C$, for $\rho(\xi)$, the map $\tilde{L}(\rho(z))$ has at worst a simple pole singularity near $z=0$ in $C^\infty(\T^n_\theta)$ in such a way that
\begin{gather*}
\Res_{z=0}\tilde{L}(\rho(z)) = -\gamma_{m+n}(\rho) , \\
\FP_{z=0}\tilde{L}(\rho(z)) = \hat{L}(\rho)-\partial_z\gamma_{m+n}(\rho(z))\big|_{z=0} .
\end{gather*}
\end{lemma}

\begin{proof}
Let $\rho(\xi)\sim\sum_{j\geq 0}\rho_{m-j}(\xi)$ be a symbol in $S^m(\T_\theta^n\times\Rn)$ with $m\in\Z_{\geq-n}$, and let $\rho(z)(\xi)$, $z\in\C$, be a holomorphic gauging for $\rho(\xi)$, i.e., a holomorphic family in $S^\bt(\T_\theta^n\times\Rn)$ of order $z+m$ such that $\rho(0)(\xi) = \rho(\xi)$. Expand $\rho(z)\sim\sum_{j\geq 0}\rho_j(z)$, where $\sim$ is meant in the sense of~(\ref{eq:Hol.hol-family-classical-symbol-estimate}) and $\rho_j(z)\in S_{z+m-j}(\T_\theta^n\times\Rn)$. Note that $\rho_j(0)(\xi) = \rho_{m-j}(\xi)$ for $j=0,1,\ldots$. If $\Re{z}<1$, then in the formula~(\ref{eq:heat.LN-map-def}) for $\tilde{L}(\rho(z))$ we may take $N=m+n+1$. In this case with $w(z) = z+m$ the formula~(\ref{eq:heat.Ltilde-def-holomorphic-family}) gives
\begin{align*}
\tilde{L}(\rho(z)) &= L_{m+n+1}'(\rho(z)) + L''(\rho(z)) - \sum_{j<m+n+1}\frac{1}{z+m+n-j}\gamma_j(\rho(z)) \\
&= L_{m+n+1}'(\rho(z)) + L''(\rho(z)) - \sum_{j<m+n}\frac{1}{z+m+n-j}\gamma_j(\rho(z)) - \frac{1}{z}\gamma_{m+n}(\rho(z)) .
\end{align*}
Here $L_{m+n+1}'(\rho(z))$, $L''(\rho(z))$ and $\gamma_j(\rho(z))$ are holomorphic maps from $\{\Re{z}<1\}$ to $C^\infty(\T_\theta^n)$. It follows that $\tilde{L}(\rho(z))$ has at worst a simple pole singularity at $z=0$ with
\begin{equation*}
\Res_{z=0}\tilde{L}(\rho(z)) = -\gamma_{m+n}(\rho(0)) = - \gamma_{m+n}(\rho) .
\end{equation*}
We also have
\begin{equation} \label{eq:heat.Ltilde-finite-part-computation}
\FP_{z=0}\tilde{L}(\rho(z)) = L_{m+n+1}'(\rho) + L''(\rho) - \sum_{j<m+n}\frac{1}{m+n-j}\gamma_j(\rho) - \partial_z\gamma_{m+n}(\rho(z))\big|_{z=0} .
\end{equation}

Note that, if $j<m+n$, then
\begin{align*}
\frac{1}{m+n-j}\gamma_j(\rho) &= \left( \int_0^1t^{m+n-j-1}dt \right) \left( \int_{\bS^{n-1}}\rho_{m-j}(\xi) d\xi \right) \\
&= \int_0^1\int_{\bS^{n-1}}\rho_{m-j}(t\xi) t^{n-1} dtd\xi \\
&= \int_{|\xi|\leq 1}\rho_{m-j}(\xi) d\xi .
\end{align*}
Thus,
\begin{equation*}
L''(\rho) - \sum_{j<m+n}\frac{1}{m+n-j}\gamma_j(\rho) = \int_{|\xi|\leq 1} \Big( \rho(\xi) - \sum_{j<m+n}\rho_{m-j}(\xi) \Big) d\xi .
\end{equation*}
Combining this with~(\ref{eq:heat.Ltilde-finite-part-computation}) shows that
\begin{equation*}
\FP_{z=0}\tilde{L}(\rho(z)) = \hat{L}(\rho) - \partial_z\gamma_{m+n}(\rho(z))\big|_{z=0} ,
\end{equation*}
where $\hat{L}(\rho)$ is given by~(\ref{eq:heat.Lhat-def}). The proof is complete.
\end{proof}

In what follows, for $P\in \Psi^{\C\setminus \Z_{\geq -n}}(\T_\theta^n)$, we define
\begin{equation*}
 \tilde{t}_P:= \tilde{L}(\rho_{\!{}_{P}}) \in C^\infty(\T^n_\theta). 
\end{equation*}
If $P\in \Psi^{< -n}(\T_\theta^n)$, then $\rho_{\!{}_{P}}(\xi)\in S^{< -n}(\T^n_\theta\times \R^n)$, and so by using~(\ref{eq:NCRes.trace-density-L-operator-expression}) we get
\begin{equation*}
  \tilde{t}_P= \tilde{L}(\rho_{\!{}_{P}})= {L}(\rho_{\!{}_{P}})=t_P. 
\end{equation*}
Thus, the map $P\rightarrow  \tilde{t}_P$ extends to $\Psi^{\C\setminus \Z_{\geq -n}}(\T^n_\theta)$ the trace-density map $P\rightarrow t_P$.

In addition, if $P\in\Psi^m(\T_\theta^n)$, $m\in\Z$, $m\geq-n$, has symbol $\rho(\xi)\sim\sum_{j\geq 0}\rho_{m-j}(\xi)$, we set
\begin{equation} \label{eq:NCRes-NCRes-density-cP}
c_P = \int_{\bS^{n-1}} \rho_{-n}(\xi) d\xi\in C^\infty(\T_\theta^n) .
\end{equation}
If $P$ has non-integer order or has integer order $<-n$, we set $c_P = 0$. Note that $c_P=0$ if $P$ is a differential operator, since in this case its symbol does not have homogeneous components of negative degree. 

We are now in a position to prove the following result.

\begin{proposition} \label{prop:NCRes.trace-density-extension}
 The following hold. 
\begin{enumerate}
 \item The map $ P\rightarrow \tilde{t}_P$ is a 
 $\Hol_\infty$-map from  $\Psi^{\C\setminus \Z_{\geq -n}}(\T^n_\theta)$ to $C^\infty(\T^n_\theta)$. This is  the unique holomorphic extension to  
 $\Psi^{\C\setminus \Z_{\geq -n}}(\T^n_\theta)$ of the trace-density map $P\rightarrow t_P$. 
 
 \item If $P\in \Psi^{m}(\T^n_\theta)$, $m\in \Z_{\geq -n}$, and  $P(z)$, $z\in \C$,  is a holomorphic gauging for $P$, then $\tilde{t}_{P(z)}$ has near $z=0$ at worst a simple pole singularity in $C^\infty(\T^n_\theta)$ in such a way that
 \begin{gather}
\Res_{z=0}\tilde{t}_{P(z)} =-\gamma_{m+n}(\rho_{\!{}_{P}})=-c_P , \label{eq:NCRes.trace-density-residue} \\
\FP_{z=0}\tilde{t}_{P(z)} = \hat{L}(\rho_{\!{}_{P}})-\partial_z\gamma_{m+n}(\rho_{\!{}_{P(z)}})\big|_{z=0} , \nonumber
\end{gather}
where $\hat{L}(\rho_{\!{}_{P}})$ is given by~(\ref{eq:heat.Lhat-def}). 
\end{enumerate}
\end{proposition}
\begin{proof}
Let $P(z)$, ${z\in \Omega}$, be a holomorphic family (resp., $\Hol_\infty$-family) 
in $\Psi^\bt(\T^n_\theta)$ of order $w(z) \in 
\C\setminus \Z_{\geq -n}$. Lemma~\ref{lem:hol.local-global} (resp.,~\cite[Rem.~6.48]{LP:FC2}) ensures that $\rho_{\!{}_{P(z)}}$, ${z\in \Omega}$, is a holomorphic family  (resp., $\Hol_\infty$-family) in $S^\bt(\T^n_\theta \times \R^n)$ of order $w(z)$. As Lemma~\ref{lem:heat.L-map-meromorphic-extension1} asserts that $\tilde{L}$ is a $\Hol_\infty$-map from  $S^{\C\setminus \Z_{\geq -n}}(\T^n_\theta \times \R^n)$ to $C^\infty(\T^n_\theta)$, it follows that $\tilde{t}_{P(z)}=\tilde{L}(\rho_{\!{}_{P(z)}})$, $z\in \Omega$, is a holomorphic family  (resp., $\Hol_\infty$-family) 
in $C^\infty(\T^n_\theta)$. This shows that $P\rightarrow \tilde{t}_P$ is a $\Hol_\infty$-map from $\Psi^{\C\setminus \Z_{\geq -n}}(\T^n_\theta)$ to $C^\infty(\T^n_\theta)$.  In the same way as in the proof of Lemma~\ref{lem:heat.L-map-meromorphic-extension1} it can be shown that this is the unique holomorphic extension of the trace-density map $P\rightarrow t_P$.  
 
 Let $P\in \Psi^{m}(\T^n_\theta)$, $m\in \Z_{\geq -n}$, and let  $P(z)$, $z\in \C$,  be a holomorphic gauging for $P$, i.e., a holomorphic family of order $z+m$ such that $P(0)=P$. It follows from Lemma~\ref{lem:hol.local-global} that $\rho_{\!{}_{P(z)}}$, ${z\in \C}$, is then a holomorphic gauging for $\rho_{\!{}_{P}}$. Therefore, by Lemma~\ref{lem:heat.L-map-meromorphic-extension2} the map  $\tilde{t}_{P(z)}=\tilde{L}(\rho_{\!{}_{P(z)}})$  has near $z=0$ a meromorphic singularity in $C^\infty(\T^n_\theta)$ with at worst a simple pole such that 
 \begin{equation} \label{eq:NCRes.trace-density-residue-and-finite-part}
 \Res_{z=0}\tilde{t}_{P(z)} = -\gamma_{m+n}(\rho_{\!{}_{P}})\quad \text{and} \quad \FP_{z=0}\tilde{t}_{P(z)} = \hat{L}(\rho_{\!{}_{P}})-\partial_z\gamma_{m+n}(\rho_{\!{}_{P(z)}})\big|_{z=0}. 
\end{equation}
Moreover, by~(\ref{eq:NCRes.gammaj-definition}) we have 
\begin{equation*}
 \gamma_{m+n}(\rho_{\!{}_{P}})= \int_{\bS^{n-1}}\rho_{-n}(\xi)d\xi, 
\end{equation*}
where $\rho_{-n}(\xi)$ is the homogeneous symbol of degree $m-(m+n)=-n$ of $\rho_{\!{}_{P}}(\xi)$. As this is the symbol of degree~$-n$ of $P$ we see that $ \gamma_{m+n}(\rho_{\!{}_{P}})=c_P$. Combining this with the first equality in~(\ref{eq:NCRes.trace-density-residue-and-finite-part}) gives~(\ref{eq:NCRes.trace-density-residue}). The proof is complete. 
\end{proof}

\subsection{Canonical trace and noncommutative residue}
In what follows we set 
\begin{equation*}
 \Psi^\Z(\T^n_\theta):= \bigcup_{q\in \Z}\Psi^q(\T^n_\theta). 
\end{equation*}
Note that $ \Psi^\Z(\T^n_\theta)$ is a filtered algebra under the composition of operators on $C^\infty(\T^n_\theta)$ (\emph{cf}.\ Proposition~\ref{prop:PsiDOs.composition}). 

Following~\cite{LNP:TAMS16, Po:SIGMA20} the \emph{noncommutative residue} functional $\Res: \Psi^\Z(\T^n_\theta)\rightarrow \C$ is defined by
\begin{equation*}
\Res[P] = \tau[c_P], \qquad P\in \Psi^\Z(\T^n_\theta). 
\end{equation*}
For $\theta = 0$ we recover the noncommutative residue trace of Guillemin~\cite{Gu:AM85} and Wodzicki~\cite{Wo:IM84, Wo:LNM87} on the ordinary torus $\T_0^n$. As for ordinary closed manifolds, it can be shown that the noncommutative residue trace is the unique trace up to constant multiple on the algebra $\Psi^\Z(\T_\theta^n)$ (see~\cite{Po:SIGMA20}). 

It can also be shown that the noncommutative residue appears as the residual functional on $\Psi^\Z(\T_\theta^n)$ induced by the analytic continuation of the ordinary trace to non-integer order \psidos\ (see~\cite{LNP:TAMS16, Po:SIGMA20}). Proposition~\ref{prop:NCRes.trace-density-extension} provides us with a local version of this result. Actually, it allows us to recover and extend the results of~\cite{LNP:TAMS16, Po:SIGMA20} as follows. 

The \emph{canonical trace} $\TR:\Psi^{\C\setminus \Z_{\geq -n}}(\T^n_\theta)\rightarrow \C$ is defined by
\begin{equation*}
 \TR[P]:=\tau\big[\tilde{t}_P\big], \qquad P\in \Psi^{\C\setminus \Z_{\geq -n}}(\T^n_\theta). 
\end{equation*}
We recover the definition of the canonical trace in~\cite{LNP:TAMS16, Po:SIGMA20}, since under the natural inclusion of $S^{\C\setminus \Z_{\geq -n}}(\R^n)$ into $S^{\C\setminus \Z_{\geq -n}}(\T^n_\theta\times\R^n)$ we have
\begin{equation*}
 \TR[P]=\tau\big[\tilde{L}(\rho_{\!{}_{P}})\big]= \tilde{L}\big[\tau\circ \rho_{\!{}_{P}}\big]. 
\end{equation*}
Here $\tau\circ \rho_{\!{}_{P}}$ is regarded as an element of $S^{\C\setminus \Z_{\geq -n}}(\R^n)$ and $\tilde{L}\big[\tau\circ \rho_{\!{}_{P}}\big]$ is the canonical trace of $P$ as defined in~\cite{LNP:TAMS16, Po:SIGMA20}. Note also that if $P\in \Psi^{< -n}(\T^n_\theta)$, then we have
\begin{equation*}
 \TR[P]= \tau\big[t_P\big]=\Tr[P]. 
\end{equation*}
 Thus, the canonical trace extends the ordinary trace to all operators in $\Psi^{\C\setminus \Z_{\geq -n}}(\T^n_\theta)$. 
 
 As $\tau$ induces a continuous linear form on $C^\infty(\T^n_\theta)$, as an immediate consequence of Proposition~\ref{prop:NCRes.trace-density-extension} we get the following refinement of~\cite[Prop.~4.23]{Po:SIGMA20}. 

\begin{corollary} \label{cor:NCRes.NCRes-residual-functional-of-TR}
The following hold. 
\begin{enumerate}
 \item The canonical trace $\TR:\Psi^{\C\setminus \Z_{\geq -n}}(\T^n_\theta)\rightarrow \C$  is a $\Hol_\infty$-map. 
 This is the unique holomorphic extension of the ordinary trace to $\Psi^{\C\setminus \Z_{\geq -n}}(\T^n_\theta)$. 
 
 \item  If $P\in \Psi^{m}(\T^n_\theta)$, $m\in \Z$, and $P(z)$, $z\in \C$, is a holomorphic gauging for $P$, then $\TR[P(z)]$ has near $z=0$ at worst a simple pole singularity in such a way that
 \begin{equation*}
\Res_{z=0}\TR\big[P(z)\big] =-\Res[P] .
\end{equation*}
\end{enumerate}
\end{corollary}

\begin{remark}
In~\cite{Po:SIGMA20} the canonical trace is defined by $\TR[P]=\tilde{L}[\tau\circ \rho_{\!{}_{P}}]$, where $\tilde{L}$ is the analytic extension of the map $L$ to scalar-valued symbols of non-integer order. The above construction differs in two respects. First, the map $L$ is extended at the level of symbols with values in $C^\infty(\T^n_\theta)$. This produces the density $\tilde{t}_P$, and so Proposition~\ref{prop:NCRes.trace-density-extension} is a local version of~\cite[Prop.~4.23]{Po:SIGMA20}. Second, and most importantly, $\TR$ is shown to be a $\Hol_\infty$-map, and not just an analytic functional. This will allow us to get precise estimates on the exponential growth along vertical strips of zeta functions of elliptic \psidos\ (see Proposition~\ref{prop:NCRes.zeta-function-estimate-exp-growth-along-vertical-strips}). This will ultimately lead to the heat trace asymptotics for elliptic \psidos\ of~\cite{LP:SG3}.   
\end{remark}

\begin{remark}
In~\cite{FGK:MPAG17} the authors attempted to define a canonical trace on NC 2-tori (see~\cite[Def.~2]{FGK:MPAG17}). This definition depends on the choice of symbol, which is not unique. Moreover, on operators of order~$<-2$ it need not agree with the ordinary trace, and so it does not give a holomorphic extension of the ordinary trace.
\end{remark}

For the sake of completeness we mention the following result.

\begin{corollary}[\cite{Po:SIGMA20}] \label{cor:NCRes.TR-and-Res-are-traces}
 The following hold. 
\begin{enumerate}
 \item The canonical trace $\TR:\Psi^{\C\setminus \Z_{\geq -n}}(\T^n_\theta)\rightarrow \C$  is a trace in the sense that
\begin{equation*}
 \TR\big[ P_1P_2\big] =\TR\big[P_2P_1\big], \qquad P_j\in \Psi^{q_j}(\T^n_\theta), \ q_1+q_2\not\in \Z_{\geq -n}. 
\end{equation*}
 
 \item If $P_1\in \Psi^{q_1}(\T^n_\theta)$ and $P_2\in \Psi^{q_2}(\T^n_\theta)$ with $q_1+q_2\in \Z$, then 
 \begin{equation*}
 \Res\big[ P_1P_2\big] =\Res\big[P_2P_1\big]. 
\end{equation*}
 In particular, $\Res:\Psi^{\Z}(\T^n_\theta)\rightarrow \C$ is a trace on the algebra $\Psi^{\Z}(\T^n_\theta)$. 
\end{enumerate}
\end{corollary}
\begin{proof}
The proof is the same as that of~\cite[Props.~4.6 and~4.26]{Po:SIGMA20}. It uses the fact that the composition of holomorphic families of \psidos\ is a holomorphic family (Proposition~\ref{prop:Hol.composition-of-psidos}), and the analytic continuation argument goes through verbatim when $q_1+q_2\not\in \Z_{\geq -n}$.
\end{proof}

\begin{remark}
The first part of Corollary~\ref{cor:NCRes.TR-and-Res-are-traces} is mentioned in~\cite{LNP:TAMS16}. However, the proof is not complete. It is also shown in~\cite{Po:SIGMA20} that the canonical trace is the unique trace up to constant multiple on $\Psi^{\C\setminus \Z}(\T^n_\theta)$, and that the noncommutative residue is the unique trace up to constant multiple on $\Psi^{\Z}(\T^n_\theta)$. Weaker versions of the latter result can be found in~\cite{FK:JNCG15, FW:JPDOA11, LNP:TAMS16}.
\end{remark}

The canonical trace is not defined on \psidos\ of integer order~$\geq -n$. However, Lemma~\ref{lem:heat.L-map-meromorphic-extension2} and Proposition~\ref{prop:NCRes.trace-density-extension} provide us with a natural substitute. 

\begin{definition}\label{def:NCRes.finite-part-trace}
For $P\in \Psi^\Z(\T^n_\theta)$, we set
\begin{equation*}
 \hat{t}_P:=\hat{L}(\rho_{\!{}_{P}})\in C^\infty(\T^n_\theta), \qquad \widehat{\TR}[P]:=\tau\big[\hat{t}_P\big], 
\end{equation*}
where $\hat{L}$ is given by~(\ref{eq:heat.Lhat-def}). 
\end{definition}

In what follows we let $\Delta=\delta_1^2+\cdots +\delta_n^2$ be the flat Laplacian of $\T^n_\theta$. Its complex powers are given by $\Delta^{z}(U^k)=|k|^{2z}U^k$ for $k\neq 0$ and $\Delta^z(1)=0$. 

\begin{proposition}\label{prop:NCRes.finite-part}
Let $P\in \Psi^m(\T^n_\theta)$, $m\in \Z_{\geq -n}$. 
\begin{enumerate}
\item[(1)] If $P(z)$, $z\in \C$, is a holomorphic gauging for $P$, then 
\begin{equation*}
 \FP_{z=0}\TR\big[P(z)\big]= \widehat{\TR}[P] - \partial_z \tau\big[\gamma_{m+n}(\rho_{\!{}_{P(z)}})\big]\big|_{z=0}, 
\end{equation*}
where $\gamma_{m+n}(\rho_{\!{}_{P(z)}})$ is defined as in~(\ref{eq:NCRes.gammaj-definition}). 

\item[(2)] We have
\begin{equation*}
 \hat{t}_P= \FP_{z=0}\tilde{t}_{P\Delta^{-z}} + P(1), \qquad \widehat{\TR}[P]=\FP_{z=0}\TR\big[P\Delta^{-z}\big] +\tau\big[P(1)\big]. 
\end{equation*}
Here $P(1)\in C^\infty(\T^n_\theta)$ is the image of the unit $1$ by $P$. 
\end{enumerate}
\end{proposition}
\begin{proof}
The first part is an immediate consequence of Proposition~\ref{prop:NCRes.trace-density-extension}. To prove the second part let $\rho(\xi)\sim \sum_{j\geq 0}\rho_{m-j}(\xi)$ be a symbol of $P$, and let $\chi(\xi)\in C^\infty_c(\R^n)$ be such that $\chi(\xi)=1$ near $\xi=0$ and $\chi(\xi)=0$ for $|\xi|\geq 1$. For $z\in \C$ set
\begin{equation*}
 \rho(z)(\xi)= (1-\chi(\xi))|\xi|^z\rho(\xi)+\chi(\xi)\rho(\xi), \qquad \xi\in \R^n. 
\end{equation*}
This defines a holomorphic gauging for $\rho(\xi)$ whose homogeneous symbols are $|\xi|^z\rho_{m-j}(\xi)$, $j\geq 0$. Moreover, as $\rho(z)(k)=|k|^z\rho(k)$ for $k\neq 0$ and $\rho(z)(0)=\rho(0)$, it follows from~(\ref{eq:PsiDOs.toroidal-def}) that $P_{\rho(z)}=P\Delta^{\frac{z}2}+P\Pi_0(\Delta)$, where $\Pi_0(\Delta)u=\tau[u]$ is the orthogonal projection onto $\ker \Delta=\C$. Therefore, the family $P(z):=P\Delta^{\frac{z}2}+P\Pi_0(\Delta)$, $z\in \C$, is a holomorphic gauging for $P$, and we have 
\begin{equation*}
 \gamma_{m+n}(\rho_{\!{}_{P(z)}})=\int_{\bS^{n-1}}|\xi|^z\rho_{-n}(\xi)d\xi =c_P \qquad \text{for all $z\in \C$}. 
\end{equation*}
Combining this with Proposition~\ref{prop:NCRes.trace-density-extension} shows that $\FP_{z=0}\tilde{t}_{P(z)}=\hat{L}(\rho_{\!{}_{P}})=\hat{t}_P$. In addition, $P\Pi_0(\Delta)$ is a smoothing operator whose trace density is $P(1)$, and so $\tilde{t}_{P(z)}=\tilde{t}_{P\Delta^{z/2}}+P(1)$ for $z\not\in \Z$. It then follows that $\hat{t}_P= \FP_{z=0}\tilde{t}_{P\Delta^{-z}} + P(1)$. Applying $\tau$ gives the formula for $\widehat{\TR}[P]$. The proof is complete. 
\end{proof}

\begin{remark}\label{rmk:NCRes.finite-part}
The right-hand side of~(\ref{eq:heat.Lhat-def}) is obtained from the formula~(\ref{eq:heat.LN-map-def}) for $\tilde{L}$ by removing the singular term. In particular, $\widehat{\TR}$ is a linear functional on $\Psi^\Z(\T^n_\theta)$ that agrees with the ordinary trace on operators of order~$<-n$. Moreover, if $P=P_\rho$ has order $m\geq -n$, then $P(1)=\rho(0)$ and $\TR[P\Delta^{-z}]=\sum_{k\neq 0}|k|^{-2z}\tau[\rho(k)]$ for $\Re z>\frac12(m+n)$. Thus, the second part of Proposition~\ref{prop:NCRes.finite-part} shows that $\widehat{\TR}[P]$ is the zeta-regularized value of the series $\sum_{k\in \Z^n}\tau[\rho(k)]$. 
\end{remark}

\begin{remark}\label{rmk:NCRes.finite-part-not-trace}
The functional $\widehat{\TR}$ is not a trace on $\Psi^\Z(\T^n_\theta)$. Indeed, by~\cite[Thm.~7.3]{Po:SIGMA20} every trace on $\Psi^\Z(\T^n_\theta)$ is a constant multiple of the noncommutative residue, and hence vanishes on smoothing operators, whereas $\widehat{\TR}$ agrees with the ordinary trace on smoothing operators. 
\end{remark}

\section{Zeta Functions, Eta Functions, and Determinants}\label{sec:zeta}
Building on the canonical trace, this section develops the zeta functions and $\zeta$-regularized determinants of an elliptic operator $P\in\Psi^w(\T^n_\theta)$, $w>0$. Fixing a spectral cut $L_\phi\subseteq\check{\Theta}(P)$, we define the zeta function $\zeta_\phi(P;z)=\TR[P_\phi^{-z}]$ and determine its analytic structure: holomorphy off an explicit discrete set, regularity at the origin, and the location and residues of its poles. We also establish exponential-growth estimates for the zeta function along vertical strips, and we show that $\Gamma(z)\zeta(P;z)$ has exponential decay along vertical strips. We extend these results to the generalized zeta functions $\zeta_\phi(P,A;z)=\TR[AP_\phi^{-z}]$, where $A$ is any \psido. When $P$ is selfadjoint this includes the eta function $\eta(P;z)=\TR[F|P|^{-z}]$, where $F$ is the sign operator of $P$. Finally, we use the derivative $\zeta_\phi'(P;0)$ to define the $\zeta$-regularized determinant of $P$. The dependence of the zeta functions and determinants on the spectral cut is studied in Section~\ref{sec:asymmetry}.

\subsection{Zeta functions} 
From now on, we let $P\in \Psi^w(\T^n_\theta)$, $w>0$, be an elliptic \psido\ with symbol $\rho(\xi)\sim \sum_{j\geq 0} \rho_{w-j}(\xi)$. We assume that 
$\Theta(P)\neq   \emptyset$ and let $L_\phi=\{\arg \lambda =\phi\}$ be a ray contained in $\check{\Theta}(P)$. We define the complex powers $P_\phi^z$, $z\in \C$, as in~(\ref{eq:powers.int-definition}) and (\ref{eq:powers.int-definition2}).  By Theorem~\ref{thm:powers.complex-powers} we get a holomorphic family in $\Psi^\bt(\T^n_\theta)$ of order $wz$ with symbol $\rho(z)(\xi)\sim \sum \rho_j(z)(\xi)$, 
where $\rho_j(z)(\xi)\in S_{wz-j}(\T^n_\theta\times \R^n)$ is given by~(\ref{eq:Powers.homogeneous-symbols}). 

Define 
\begin{equation*}
 Z_w=\left\{ \frac{n-j}{w}; \ j \in \N_0\right\}, \qquad Z_w^*=Z_w\setminus \{0\}. 
\end{equation*}
Note that $\sigma \in Z_w$ iff $-w\sigma \in \Z_{\geq -n}$. Therefore, we may define the function $\zeta_\phi(P;z)$ by 
\begin{equation*}
 \zeta_\phi(P;z):=\TR\big[ P_\phi^{-z}\big], \qquad z\in \C\setminus Z_w. 
\end{equation*}

\begin{proposition} \label{prop:NCRes.holomorphy-and-singularity-of-zeta-function}
 The following hold. 
\begin{enumerate}
 \item The function $\zeta_\phi(P;z)$ is holomorphic on $\C\setminus Z_w^*$. In particular, it is regular at $z=0$. 
 
 \item If $\sigma\in Z_w^*$, then $\zeta_\phi(P;z)$ has at worst a simple pole singularity at $z=\sigma$ in such a way that
 \begin{equation} \label{eq:NCRes.zeta-function-expression-in-terms-of-NCRes}
 \Res_{z=\sigma} \zeta_\phi(P;z)= w^{-1}\Res\big[P_\phi^{-\sigma}\big]. 
\end{equation}
\end{enumerate}
\end{proposition}
\begin{proof}
The family $P_\phi^{-z}$, $z\in \C$, is a holomorphic family in $\Psi^\bt(\T^n_\theta)$ of order $-wz$, and so its order takes values in $\C\setminus \Z_{\geq -n}$ for $z\in \C\setminus Z_w$. As the canonical trace $\TR:\Psi^{\C\setminus \Z_{\geq -n}}(\T_\theta^n)\rightarrow \C$ is a holomorphic map by Corollary~\ref{cor:NCRes.NCRes-residual-functional-of-TR}, it follows that $ \zeta_\phi(P;z)=\TR[ P_\phi^{-z}]$ is a holomorphic function on $\C\setminus Z_w$. 

Let $\sigma \in Z_w$. Note that $P_\phi^{-\sigma+z/w}$, $z\in \C$, is a holomorphic gauging for $P_\phi^{-\sigma}$. Therefore, by using Corollary~\ref{cor:NCRes.NCRes-residual-functional-of-TR} we see that $\zeta_\phi(P;z)=\TR[ P_\phi^{-z}]$ has at worst a simple pole singularity near $z=\sigma$ in such a way that
\begin{equation*}
 \Res_{z=\sigma} \zeta_\phi(P;z)= -w^{-1}\Res_{z=0}\TR\left[P_\phi^{-\sigma+z/w}\right]=w^{-1}\Res\big[P_\phi^{-\sigma}\big]. 
\end{equation*}
 
 For $\sigma=0$ we have $P_\phi^{0}=1-\Pi_0(P)$. Here $1$ is a differential operator and $\Pi_0(P)$ is a smoothing operator. Thus, they both have vanishing 
 noncommutative residues, and hence $\Res[P_\phi^{0}]=0$. Therefore, the function $\zeta_\phi(P;z)$ has no pole at $z=0$, and so it is holomorphic on $\C\setminus Z_w^*$. The proof is complete. 
\end{proof}

\begin{remark}\label{rem:NCRes.first-residue-zeta-function}
 The first residue of  $\zeta_\phi(P;z)$ occurs at $z=nw^{-1}$. In this case $P_\phi^{-n/w}$ is a \psido\ of order $-n$. By Theorem~\ref{thm:powers.complex-powers} its principal symbol is $\rho_w(\xi)^{-n/w}_\phi$. This is also its homogeneous symbol of degree $-n$, and so we have
 \begin{equation*}
 c_{P_\phi^{-\frac{n}{w}}}= \int_{\bS^{n-1}} \rho_w(\xi)_\phi^{-\frac{n}{w}}d\xi. 
\end{equation*}
As $\Res[P_\phi^{-n/w}]=\tau[c_{P_\phi^{-n/w}}]$, we get
\begin{equation*}
 \Res_{z=nw^{-1}} \zeta_\phi(P;z)= w^{-1}\Res\big[P_\phi^{-\frac{n}{w}}\big]= w^{-1} \int_{\bS^{n-1}}\tau\big[ \rho_w(\xi)_\phi^{-\frac{n}{w}}\big]d\xi.
\end{equation*}
\end{remark}

The residues of $\zeta_\phi(P;z)$ can be expressed in terms of the symbol $\sigma(\xi;\lambda)\sim \sum_{j\geq 0} \sigma_{-w-j}(\xi;\lambda)$ of the resolvent $(P-\lambda)^{-1}$, where $\sigma_{-w-j}(\xi;\lambda)$ is given by~(\ref{eq:Resolvent.symbol-resolvent1})--(\ref{eq:Resolvent.symbol-resolvent2}). Recall that $\sigma_{-w-j}(\xi;\lambda) \in S_{-w-j}^{-1}(\T^n_\theta\times \Omega_c(P))$, where we have set $\Omega_c(P):=\Omega_c(\Theta(P))$ with $c$ as in~(\ref{eq:Powers.principal-symbol-spectral-annulus-c-and-c'}) below (see~\cite[Sec.~4]{LP:FC2}). In fact, as mentioned in~\cite[Sec.~7]{LP:FC2}, if $\xi \in \R^n\setminus 0$, then $\lambda \rightarrow \sigma_{-w-j}(\xi;\lambda)$ is a holomorphic map from $\C\setminus \Sp(\rho_w(\xi))$ to $C^\infty(\T^n_\theta)$.

For $0<c_1<c_2$ and $0<\delta<\pi$ we denote by $S_\phi(c_1,c_2,\delta)$ the circular sector, 
\begin{equation*}
 S_\phi(c_1,c_2,\delta):=\left\{ c_1\leq |\lambda|\leq c_2\ \text{and}\ \phi-2\pi+\delta\leq \arg \lambda \leq \phi -\delta\right\}. 
\end{equation*}
In this notation we have 
\begin{equation*}
 \bigcup_{\xi \in \bS^{n-1}}\Sp\big(\rho_w(\xi)\big) \subseteq S_\phi(c,c',\delta),
\end{equation*}
where $c$ and $c'$ are defined by
\begin{equation}
 c=\inf_{|\xi|=1} \left\|\rho_w(\xi)^{-1}\right\|^{-1} \quad \text{and} \quad c'=\sup_{|\xi|=1} \left\|\rho_w(\xi)\right\|, \label{eq:Powers.principal-symbol-spectral-annulus-c-and-c'}
\end{equation}
and $\delta\in (0,\pi)$ is such that $\Theta(P)\supseteq \{|\arg \lambda-\phi|<\delta\}$. Therefore, we can always find a rectifiable closed contour $\gamma$ in $\C^*\setminus L_\phi$ whose interior contains $\Sp(\rho_w(\xi))$ for all $\xi\in \bS^{n-1}$ (\cf\ \cite[Sec.~7]{LP:FC2}). As mentioned in~\cite[Sec.~7]{LP:FC2}, we may take $\gamma$ to be the boundary of any circular sector $S_\phi(c_1,c_2,\delta)$ with $0<c_1<c\leq c'<c_2$ and $\delta$ as above. 

In this case in~(\ref{eq:Powers.homogeneous-symbols}) we may take $\gamma_\xi = |\xi|^w\gamma$, and so for $j=0,1,\ldots$ we have 
\begin{equation*}
 \rho_j(z)(\xi) = \frac{i}{2\pi} \int_{|\xi|^w\gamma} \lambda_\phi^z\sigma_{-w-j}(\xi;\lambda)d\lambda. 
\end{equation*}
Here $\rho_j(z)(\xi)$ is the symbol of degree $wz-j$ of $P_\phi^z$. Thus, if $\sigma \in Z_w$, then its symbol of degree~$-n$ is  $\rho_j(-\sigma)(\xi)$ with $-w\sigma -j=-n$, i.e., $j=n-w\sigma$, or equivalently, $\sigma=(n-j)w^{-1}$. Using~(\ref{eq:NCRes-NCRes-density-cP}) we then get
\begin{equation*}
 c_{P_\phi^{-\sigma}}= \int_{\bS^{n-1}}\rho_{n-w\sigma}(-\sigma)(\xi)d\xi =  \frac{i}{2\pi}\int_{\bS^{n-1}}\int_\gamma  \lambda_\phi^{-\sigma}\sigma_{-w-j}(\xi;\lambda)d\lambda d\xi. 
\end{equation*}
As by definition $\Res[P_\phi^{-\sigma}]=\tau[c_{P_\phi^{-\sigma}}]$, by combining this with~(\ref{eq:NCRes.zeta-function-expression-in-terms-of-NCRes}) we then arrive at the following statement. 

\begin{proposition}
 If $\sigma=(n-j)w^{-1}\in Z_w^*$, with $j\in \N_0$, $j\neq n$, then 
\begin{equation*}
 \Res_{z=\sigma} \zeta_\phi(P;z)= w^{-1} \frac{i}{2\pi}\int_{\bS^{n-1}}\int_\gamma  \lambda_\phi^{-\sigma} \tau\big[\sigma_{-w-j}(\xi;\lambda)\big]d\lambda d\xi.
\end{equation*}
\end{proposition}

\begin{remark}
 The above formula is the analogue for NC tori of well-known formulas of Seeley~\cite{Se:PSPM67} for the residues of zeta functions of elliptic \psidos\ on closed manifolds. 
\end{remark}

Suppose now that $L_\pi\subseteq\check{\Theta}(P)$, and let $\alpha_0\in[0,\pi)$ be defined as in~(\ref{eq:Powers.alpha0-definition}). As above we denote by $P^z$ and $\zeta(P;z)$ the complex powers and the zeta function corresponding to $\phi=\pi$. 

Let $\alpha\in(\alpha_0,\pi)$. Theorem~\ref{thm:unif.complex-powers} ensures that $e^{\pm i\alpha z}P^z\in \Hol_\infty(\bH_\pm;\Psi^\bt(\T^n_\theta))$. Substituting $-z$ for $z$ shows that $e^{\pm i\alpha z}P^{-z}\in \Hol_\infty(\bH_\pm;\Psi^\bt(\T^n_\theta))$ as well. Here $P^{-z}$ has order~$-wz$, which is not real for $z\in \bH_\pm$. As the canonical trace $\TR$ is a $\Hol_\infty$-map by Corollary~\ref{cor:NCRes.NCRes-residual-functional-of-TR}, it follows that $e^{\pm i\alpha z}\zeta(P;z)$ is a $\Hol_\infty(\bH_\pm)$-function. In particular, the function $e^{-\alpha |\Im z|}\zeta(P;z)$ is bounded on any closed vertical half-strip contained in $\bH_\pm$. 

Let $\Sigma$ be a closed vertical strip or half-strip contained in $\C\setminus Z_w^*$. Then $\Sigma\cap \{\pm \Im z\geq 1\}$ is either empty or a closed vertical half-strip contained in $\bH_\pm$. Moreover, $\Sigma\cap \{|\Im z|\leq 1\}$ is a compact subset of $\C\setminus Z_w^*$, and so the continuous function $\zeta(P;z)$ is bounded on it. Therefore, we arrive at the following statement. 

\begin{proposition} \label{prop:NCRes.zeta-function-estimate-exp-growth-along-vertical-strips}
 Given any $\alpha \in (\alpha_0,\pi)$, for every closed vertical strip or half-strip $\Sigma \subseteq \C\setminus Z_w^*$, there is $C_{\Sigma \alpha}>0$ such that
 \begin{equation*}
 \big| \zeta(P;z)\big|\leq C_{\Sigma \alpha}e^{\alpha|\Im z|} \qquad \forall z \in \Sigma. 
\end{equation*}
\end{proposition}

It is well known that the Gamma function $\Gamma(z)$ has exponential decay along vertical strips or half-strips (see, e.g., \cite{LP:FC2}). More precisely, if we denote by $\Z_-$ the set of all non-positive integers, given any $\alpha \in [0,\pi/2)$, for every closed vertical strip or half-strip $\Sigma\subseteq\C\setminus\Z_-$, there exists $C_{\Sigma \alpha}>0$ such that
\begin{equation} \label{eq:NCRes.gamma-function-estimates}
|\Gamma(z)| \leq C_{\Sigma \alpha} e^{-\alpha|\Im z|} \qquad \forall z\in\Sigma. 
\end{equation}
We then have the following result.

\begin{theorem} \label{thm:NCRes.gamma-times-zeta-estimate-exp-growth-along-vertical-strips}
Suppose that $\alpha_0<\pi/2$. Given any $\epsilon\in(0,\pi/2-\alpha_0)$, for any closed vertical strip or half-strip $\Sigma\subseteq\C\setminus(Z_w\cup\Z_-)$, there is $C_{\Sigma\epsilon}>0$ such that
\begin{equation} \label{eq:NCRes.gamma-times-zeta-estimate}
\big| \Gamma(z)\zeta(P;z) \big| \leq C_{\Sigma\epsilon} e^{-\epsilon|\Im z|} \qquad \forall z\in\Sigma.
\end{equation}
\end{theorem}
\begin{proof}
 Let  $\alpha\in(\alpha_0,\pi/2-\epsilon)$, and set $\alpha' = \alpha + \epsilon$. Note that $\alpha'\in (0,\pi/2)$. Let $\Sigma$ be any closed vertical strip or half-strip contained in $\C\setminus(Z_w\cup\Z_-)$. As $Z_w^*\cup\Z_- = Z_w\cup\Z_-$, we see that $\Sigma$ is contained in both $ \C\setminus Z_w^*$ and $\C\setminus\Z_-$. 
 Thus, by Proposition~\ref{prop:NCRes.zeta-function-estimate-exp-growth-along-vertical-strips} there is $C_{\Sigma\alpha}>0$ such that 
\begin{equation*}
 \big| \zeta(P;z)\big|\leq C_{\Sigma \alpha}e^{\alpha|\Im z|} \qquad \forall z \in \Sigma. 
\end{equation*}
Moreover, as $\alpha'<\pi/2$, by~(\ref{eq:NCRes.gamma-function-estimates}) there is $C_{\Sigma\alpha'}>0$ such that 
\begin{equation*}
|\Gamma(z)| \leq C_{\Sigma\alpha'} e^{-\alpha'|\Im z|} \qquad \forall z\in\Sigma. 
\end{equation*}
Here $\alpha -\alpha'=-\epsilon$. Therefore, combining these two estimates gives the estimate~(\ref{eq:NCRes.gamma-times-zeta-estimate}), proving the result. 
\end{proof}

If $P\in \Psi^w(\T^n_\theta)$, $w>0$, is elliptic, then the absolute value $|P|=\sqrt{P^*P}$ is a positive selfadjoint elliptic \psido\ of order $w$ whose principal symbol is~$|\rho_w(\xi)|$ (\emph{cf}.~\cite[Thm.~7.5]{LP:FC1} and Corollary~\ref{cor:powers.absolute-value}). This implies that  $\Theta(|P|)=\check{\Theta}(|P|)=\C\setminus[0,\infty)$, and so in this case $\alpha_0=0$. Therefore, by applying Theorem~\ref{thm:NCRes.gamma-times-zeta-estimate-exp-growth-along-vertical-strips} we arrive at the following result. 

\begin{corollary}\label{cor:NCRes.absolute-value-zeta-function-estimate-exp-growth-along-vertical-strips}
 Let $P\in \Psi^w(\T^n_\theta)$, $w>0$, be elliptic. Then, for every $\epsilon\in (0,\pi/2)$ and  closed vertical strip or half-strip $\Sigma \subseteq \C\setminus (Z_w\cup\Z_-)$, there is $C_{\Sigma \epsilon}>0$ such that
 \begin{equation*}
 \big|  \Gamma(z)\zeta\left(|P|;z\right)\big|\leq C_{\Sigma \epsilon}e^{-\epsilon|\Im z|} \qquad \forall z \in \Sigma. 
\end{equation*}
\end{corollary}

\subsection{Generalized zeta functions} \label{subsec:generalized-zeta-function}
Let $A\in\Psi^q(\T^n_\theta)$, $q\in\C$. As above we let $P\in\Psi^w(\T^n_\theta)$, $w>0$, be an elliptic \psido\ satisfying the standing assumptions of the previous subsection. We know by Theorem~\ref{thm:powers.complex-powers} and Proposition~\ref{prop:Hol.composition-of-psidos} that $AP_\phi^{-z}$, $z\in\C$, is a holomorphic family in $\Psi^\bt(\T^n_\theta)$ of order $q-wz$. We define
\begin{equation*}
 Z_{q,w}:=\left\{ \frac{q+n-j}{w}; \ j \in \N_0\right\} , \qquad Z_{q,w}^* := Z_{q,w}\setminus \{0\} .
\end{equation*}
Note that $\sigma\in Z_{q,w}$ iff $q-w\sigma \in \Z_{\geq -n}$. This enables us to define the function $\zeta_\phi(P,A;z)$ by 
\begin{equation*}
 \zeta_\phi(P,A;z):=\TR\big[ AP_\phi^{-z}\big], \qquad z\in \C\setminus Z_{q,w}. 
\end{equation*}

\begin{proposition}\label{prop:NCRes.holomorphy-and-singularity-of-generalized-zeta-function}
 The following hold. 
\begin{enumerate}
 \item The function $\zeta_\phi(P,A;z)$ is holomorphic on $\C\setminus Z_{q,w}$. 
 
 \item If $\sigma\in Z_{q,w}$, then $\zeta_\phi(P,A;z)$ has at worst a simple pole singularity at $z=\sigma$ such that
 \begin{equation}\label{eq:NCRes.generalized-zeta-function-expression-in-terms-of-NCRes}
 \Res_{z=\sigma} \zeta_\phi(P,A;z)= w^{-1}\Res\big[AP_\phi^{-\sigma}\big]. 
\end{equation}
\end{enumerate}
\end{proposition}

\begin{proof}
Observe that the holomorphic family $AP_\phi^{-z}$, $z\in\C$, has order $q-wz$, which takes values in  $\C\setminus\Z_{\geq -n}$ for $z\in\C\setminus Z_{q,w}$. Therefore, as in the proof of Proposition~\ref{prop:NCRes.holomorphy-and-singularity-of-zeta-function}, Corollary~\ref{cor:NCRes.NCRes-residual-functional-of-TR} shows that $\zeta_\phi(P,A;z)=\TR\big[ AP_\phi^{-z}\big]$ is a holomorphic function on $\C\setminus Z_{q,w}$. 

Moreover, if  $\sigma\in Z_{q,w}$, then $AP_\phi^{-\sigma+z/w}$, $z\in\C$, is a holomorphic gauging for $AP_\phi^{-\sigma}$. Thus, along the same lines as in the proof of Proposition~\ref{prop:NCRes.holomorphy-and-singularity-of-zeta-function}, we see that $\zeta_\phi(P,A;z)$ has at worst a simple pole singularity at $z=\sigma$ with a residue given by~(\ref{eq:NCRes.generalized-zeta-function-expression-in-terms-of-NCRes}). The proof is complete.
\end{proof}

\begin{remark} \label{rem:NCRes.one-less-singularity-of-generalized-zeta-function}
Suppose that $A\in\Psi^q(\T^n_\theta)$, $q\in\Z_{\geq -n}$, and $\Res[A] = 0$ (e.g., $A$ is a differential operator). As $AP_\phi^0 = A - A\Pi_0(P)$ and $A\Pi_0(P)$ is a smoothing operator, we have $\Res[AP_\phi^0] = \Res[A] = 0$. Thus, by Proposition~\ref{prop:NCRes.holomorphy-and-singularity-of-generalized-zeta-function} the function $\zeta_\phi(P,A;z)$ is regular at $z=0$, and hence is holomorphic on $\C\setminus Z_{q,w}^*$.
\end{remark}

\begin{remark} \label{rem:NCRes.one-less-singularity-of-generalized-zeta-function-A-is-differential-operator}
If both $A$ and $P$ are differential operators, then $q\in \N_0$, $w\in \N$, and $Z_{q,w}\supseteq \Z_-$. Moreover, $AP^\ell$ is a differential operator for every $\ell\in\N_0$, which implies that $c_{AP^{\ell}}=0$ and $\Res [AP^\ell] = 0$. Thus, in this case the function $\zeta_\phi(P,A;z)$ is regular at all points in $\Z_-$. In particular, for $A=1$ we see that the zeta function $\zeta_\phi(P;z)$ of a differential operator is regular at all points in $\Z_-$.
\end{remark}

Assume now that $L_\pi\subseteq\check{\Theta}(P)$, and let $\alpha_0\in[0,\pi)$ be defined as in~(\ref{eq:Powers.alpha0-definition}). As above we denote by $\zeta(P,A;z)$ the zeta function corresponding to $\phi=\pi$. 

\begin{proposition} \label{prop:NCRes.generalized-zeta-function-estimate-exp-growth-along-vertical-strips}
Given any $\alpha\in(\alpha_0,\pi)$,  for every closed vertical strip or half-strip $\Sigma\subseteq\C\setminus Z_{q,w}$, there is $C_{A\Sigma\alpha}>0$ such that
\begin{equation} \label{eq:NCRes.generalized-zeta-function-estimate}
\big|\zeta(P,A;z)\big| \leq C_{A\Sigma\alpha}e^{\alpha|\Im z|} \qquad \forall z\in\Sigma .
\end{equation}
\end{proposition}
\begin{proof}
Let $\alpha\in(\alpha_0,\pi)$. We know by Theorem~\ref{thm:unif.complex-powers} that $e^{\pm i\alpha z}AP^z$ lies in $\Hol_\infty(\bH_\pm;\Psi^\bt(\T^n_\theta))$, and hence so does $e^{\pm i\alpha z}AP^{-z}$. Here $AP^{-z}$ has order $q-wz$, whose imaginary part is $\Im q-w\Im z$. Thus, if we set $c_q=w^{-1}|\Im q|$, then this order is not real for $\pm \Im z>c_q$. It then follows from Corollary~\ref{cor:NCRes.NCRes-residual-functional-of-TR} that $e^{\pm i\alpha z}\zeta(P,A;z)$ is a $\Hol_\infty$-function on the half-plane $\{\pm \Im z>c_q\}$. In particular, the function $e^{-\alpha |\Im z|}\zeta(P,A;z)$ is bounded on any closed vertical half-strip contained in $\{\pm \Im z>c_q\}$. 

Let $\Sigma$ be a closed vertical strip or half-strip contained in $\C\setminus Z_{q,w}$. Then $\Sigma\cap \{\pm \Im z\geq c_q+1\}$ is either empty or a closed vertical half-strip contained in $\{\pm \Im z>c_q\}$. Moreover, $\Sigma\cap \{|\Im z|\leq c_q+1\}$ is a compact subset of $\C\setminus Z_{q,w}$, and so the continuous function $\zeta(P,A;z)$ is bounded on it. This gives the estimate~(\ref{eq:NCRes.generalized-zeta-function-estimate}). The proof is complete. 
\end{proof}

By using Proposition~\ref{prop:NCRes.generalized-zeta-function-estimate-exp-growth-along-vertical-strips} and arguing along the same lines as in the proof of Theorem~\ref{thm:NCRes.gamma-times-zeta-estimate-exp-growth-along-vertical-strips} we arrive at the following extension of Theorem~\ref{thm:NCRes.gamma-times-zeta-estimate-exp-growth-along-vertical-strips}. 

\begin{theorem} \label{thm:NCRes.gamma-times-generalized-zeta-estimate-exp-growth-along-vertical-strips}
Assume further that $\alpha_0<\pi/2$. Given any $\epsilon\in(0,\pi/2-\alpha_0)$, for every closed vertical strip or half-strip $\Sigma\subseteq\C\setminus (Z_{q,w}\cup \Z_-)$, there is $C_{A\Sigma\epsilon}>0$ such that
\begin{equation} \label{eq:NCRes.gamma-times-generalized-zeta-estimate}
\big|\Gamma(z)\zeta(P,A;z)\big| \leq C_{A\Sigma\epsilon}e^{-\epsilon |\Im z|} \qquad \forall z\in\Sigma .
\end{equation}
\end{theorem}

\begin{remark}
 If $A$ has order $q\in\Z_{\geq -n}$ and $\Res[A] = 0$, then by Remark~\ref{rem:NCRes.one-less-singularity-of-generalized-zeta-function} the function $\zeta(P,A;z)$ is regular at $z=0$, and so the estimate~(\ref{eq:NCRes.generalized-zeta-function-estimate}) holds for any closed vertical strip or half-strip $\Sigma\subseteq\C\setminus Z_{q,w}^*$. Furthermore, if both $A$ and $P$ are differential operators, then by Remark~\ref{rem:NCRes.one-less-singularity-of-generalized-zeta-function-A-is-differential-operator} this estimate holds for any closed vertical strip or half-strip $\Sigma\subseteq(\C\setminus Z_{q,w})\cup\Z_-$. These extensions do not apply to the estimate~(\ref{eq:NCRes.gamma-times-generalized-zeta-estimate}), since the Gamma function has poles at the points of $\Z_-$. 
\end{remark}

\begin{remark}
For a positive selfadjoint scalar elliptic \psido\ $P$ on a closed manifold, Duistermaat--Guillemin~\cite[Cor.~2.2]{DG:IM75} showed that $\zeta(P;z)$ has at most polynomial growth on half-planes $\Re z>c$ away from neighbourhoods of its poles, and hence that $\Gamma(z)\zeta(P;z)$ decays exponentially on vertical strips. For general $A$ and $P\geq 0$ it is observed in~\cite[Sec.~5.1]{Le:Teubner97} that the heat trace asymptotics of~\cite{GS:IM95} imply that $\Gamma(z)\zeta(P,A;z)$ decays faster than any power of $|z|$ on vertical strips, and that it is not known whether $\zeta(P,A;z)$ has polynomial growth in general.
\end{remark}

\subsection{Eta functions}\label{subsec:eta}
Suppose now that $P$ is selfadjoint with $\check{\Theta}(P) = \C\setminus\R$. As mentioned above its absolute value $|P|$ is a positive selfadjoint elliptic \psido\ of order $w$ such that  $\Theta(|P|)=\check{\Theta}(|P|)=\C\setminus[0,\infty)$. In particular, in this case $\alpha_0=0$. In addition, the sign operator $F:=P|P|^{-1}$ is a \psido\ of order $0$, and so  by Proposition~\ref{prop:Hol.composition-of-psidos} the operators $F|P|^{-z} = P|P|^{-z-1}$, $z\in\C$, form a holomorphic family in $\Psi^\bt(\T^n_\theta)$ of order $-wz$. This enables us to define the \emph{eta function}, 
\begin{equation*}
\eta(P;z) := \TR\big[F|P|^{-z}\big], \qquad z\in\C\setminus Z_w .
\end{equation*}

Equivalently, $\eta(P;z)$ is the generalized zeta function $\zeta(|P|, F;z)$. Therefore, by specializing Proposition~\ref{prop:NCRes.holomorphy-and-singularity-of-generalized-zeta-function} and Theorem~\ref{thm:NCRes.gamma-times-generalized-zeta-estimate-exp-growth-along-vertical-strips} to the pair $(|P|,F)$ we obtain the following result.

\begin{proposition} \label{prop:NCRes.holomorphy-and-singularity-of-eta-function}
 The following hold. 
\begin{enumerate}
 \item The function $\eta(P;z)$ is holomorphic on $\C\setminus Z_w$. 
 
 \item If $\sigma\in Z_w$, then $\eta(P;z)$ has at worst a simple pole singularity at $z=\sigma$ such that
 \begin{equation*}
 \Res_{z=\sigma} \eta(P;z)= w^{-1}\Res\big[F|P|^{-\sigma}\big] = w^{-1}\Res\big[P|P|^{-\sigma-1}\big].
\end{equation*}

\item Given any $\epsilon\in(0,\pi/2)$, for every closed vertical strip or half-strip $\Sigma\subseteq\C\setminus(Z_w\cup\Z_-)$, there is $C_{\Sigma\epsilon}>0$ such that
\begin{equation*}
\big|\Gamma(z)\eta(P;z)\big| \leq C_{\Sigma\epsilon} e^{-\epsilon|\Im z|} \qquad \forall z\in\Sigma.
\end{equation*}
\end{enumerate}
\end{proposition}

\begin{remark}
For Dirac-type operators on closed manifolds the eta function was introduced by Atiyah--Patodi--Singer~\cite{APS:MPCPS75}. Its value at $z=0$ is the eta invariant, which appears as the boundary term in their index formula for manifolds with boundary. For general selfadjoint elliptic \psidos\ on closed manifolds the regularity at $z=0$ of the eta function is a deep result of Atiyah--Patodi--Singer~\cite{APS:MPCPS76} and Gilkey~\cite{Gi:AIM81}. For Dirac operators in odd dimension it was further shown by Bismut--Freed~\cite[Thm.~2.6]{BF:CMP86} that the eta function is actually regular for $\Re z>-2$ (see also~\cite{Po:JGP06}). 
\end{remark}

\subsection{$\zeta$-Regularized determinants} 
If $A\in \GL_n(\C)$ is positive definite with eigenvalues $0<\lambda_1(A)\leq \cdots \leq \lambda_n(A)$, then its zeta function is $\zeta(A;z)=\sum \lambda_j(A)^{-z}$, $z\in \C$, and so we have
\begin{equation*}
 \zeta'(A;0)= \sum_{1\leq j \leq n} \frac{d}{dz}\bigg|_{z=0} \lambda_j(A)^{-z}= -\sum_{1\leq j \leq n}\log \lambda_j(A)=-\log \det(A). 
\end{equation*}
Thus, 
\begin{equation*}
 \det(A)=\exp\big(- \zeta'(A;0)\big). 
\end{equation*}
This formula is the main impetus for defining determinants of elliptic operators on closed manifolds in terms of their zeta functions (see, e.g., \cite{MS:JDG67}). 

By Proposition~\ref{prop:NCRes.holomorphy-and-singularity-of-zeta-function} the zeta function $\zeta_\phi(P;z)$ is regular at $z=0$, and so the derivative $\zeta_\phi'(P;0)$ is well defined. This leads to the following definition. 

\begin{definition}
 The \emph{$\zeta$-regularized determinant} ${\det}_\phi(P)$ is defined by
 \begin{equation*}
 {\det}_\phi(P):= \exp\big(- \zeta_\phi'(P;0)\big).
\end{equation*}
\end{definition}

\section{Asymmetry Formulas for Zeta Functions}\label{sec:asymmetry}
In this section, we study the dependence on the spectral cut of the zeta functions and $\zeta$-regularized determinants of Section~\ref{sec:zeta}. We first deal with the selfadjoint case, where the spectral asymmetry is further expressed in terms of the eta function, and then with the general case. We then obtain an asymmetry formula for $\zeta$-regularized determinants. We conclude with a question on the noncommutative residues of projections in $\Psi^0(\T^n_\theta)$. 

Throughout this section we let $P\in \Psi^w(\T^n_\theta)$, $w>0$, be an elliptic \psido\ with $\Theta(P)\neq \emptyset$, and we let $L_\phi=\{\arg \lambda =\phi\}$ be a ray contained in $\check{\Theta}(P)$. 

\subsection{Selfadjoint case} \label{subsec:zeta-asymmetry}
Suppose that $P$ is selfadjoint with $\check{\Theta}(P) = \C\setminus\R$, i.e., $P$ has both positive and negative eigenvalues. As explained in~\cite[Rem.~7.20]{LP:FC2}, in this case we only have two families of complex powers $P_\uparrow^z$, $z\in \C$, and $P_\downarrow^z$, $z\in \C$, according to whether the ray $L_\phi$ is contained in the upper half-plane $\{\Im \lambda>0\}$ (i.e., $\phi\in (0,\pi)$) or in the lower half-plane $\{\Im \lambda<0\}$ (i.e., $\phi\in (\pi,2\pi)$). We denote by $\zeta_\uparrow(P;z)$ and $\zeta_\downarrow(P;z)$ the corresponding zeta functions. 

Let $\Pi_+(P)$ (resp., $\Pi_-(P)$) be the orthogonal projection onto the positive (resp., negative) eigenspace of $P$. If $F=P|P|^{-1}$ is the sign operator of $P$, then $\Pi_\pm(P)=\frac12(1-\Pi_0(P)\pm F)$, and so $\Pi_+(P)$ and $\Pi_-(P)$ are operators in $\Psi^0(\T^n_\theta)$ (see~\cite[Sec.~9]{LP:FC2}). Moreover, by~\cite[Eq.~(7.30)]{LP:FC2} we have 
\begin{equation}\label{eq:NCRes.up-down-zeta-functions-spectral-representations}
P_\uparrow^z = \Pi_+(P)|P|^z + e^{-i\pi z}\Pi_-(P)|P|^z , \quad P_\downarrow^z = \Pi_+(P)|P|^z + e^{i\pi z}\Pi_-(P)|P|^z , \qquad z\in\C .
\end{equation}
Thus (\cf\ \cite[Eq.~(9.1)]{LP:FC2}), 
\begin{equation}\label{eq:NCRes.spectral-asymmetry-in-terms-of-absolute-value}
P_\uparrow^z - P_\downarrow^z = \big(e^{-i\pi z} - e^{i\pi z}\big)\Pi_-(P)|P|^z =\big(1-e^{2i\pi z}\big)\Pi_-(P)P_\uparrow^z , \qquad z\in\C .
\end{equation}
In other words, the asymmetry between the two families of complex powers is encoded by the projection $\Pi_-(P)$. 

As $\Pi_-(P)\in \Psi^0(\T^n_\theta)$, the family $\Pi_-(P)P_\uparrow^{-z}$, $z\in \C$, is a holomorphic family in $\Psi^\bt(\T^n_\theta)$ of order~$-wz$ (\cf~Proposition~\ref{prop:Hol.composition-of-psidos}). Therefore, substituting $-z$ for $z$ in~(\ref{eq:NCRes.spectral-asymmetry-in-terms-of-absolute-value}) and applying the canonical trace gives 
\begin{equation*}
 \zeta_\uparrow(P;z)-  \zeta_{\downarrow}(P;z)= \left(1-e^{-2i\pi z}\right) \TR\big[ \Pi_{-}(P)P^{-z}_{\uparrow}\big], \qquad z\in \C\setminus Z_w.
\end{equation*}
Let $k\in \Z$. As $\Pi_-(P)\Pi_0(P)=0$, we have $\Pi_-(P)P_\uparrow^{-k}=\Pi_-(P)P^{-k}$, and so $\Pi_-(P)P_\uparrow^{-k+z/w}$, $z\in \C$, is a holomorphic gauging for $\Pi_-(P)P^{-k}$. Thus, in the same way as in the proof of Proposition~\ref{prop:NCRes.holomorphy-and-singularity-of-zeta-function}, it follows from Corollary~\ref{cor:NCRes.NCRes-residual-functional-of-TR} that $\TR[ \Pi_{-}(P)P^{-z}_{\uparrow}]$ has at worst a simple pole singularity at $z=k$ with residue $w^{-1}\Res[\Pi_-(P)P^{-k}]$. As $1-e^{-2i\pi z}= 2i\pi(z-k)+\op{O}(|z-k|^2)$ near $z=k$, we then arrive at the following result. 

\begin{proposition}\label{prop:NCRes.spectral-asymmetry-zeta-function-selfadjoint-case}
Suppose that $P$ is selfadjoint with $\check{\Theta}(P) = \C\setminus\R$. 
\begin{enumerate}
\item We have
\begin{equation*}
  \zeta_\uparrow(P;z)-  \zeta_{\downarrow}(P;z)= \left(1-e^{-2i\pi z}\right) \TR\big[ \Pi_{-}(P)P^{-z}_{\uparrow}\big], \qquad z\in \C\setminus Z_w.
\end{equation*}
\item For every $k\in\Z$, we have
\begin{equation} \label{eq:NCRes.spectral-asymmetry-zeta-function-selfadjoint-at-integer-points}
w \lim_{z\rightarrow k}\big(\zeta_\uparrow(P;z) - \zeta_\downarrow(P;z)\big) = 2i\pi\Res\big[\Pi_{-}(P)P^{-k}\big] .
\end{equation}
In particular, for $k=0$ we get
\begin{equation*} 
  \zeta_\uparrow(P;0)-  \zeta_{\downarrow}(P;0)=2i\pi w^{-1} \Res\big[ \Pi_{-}(P)\big]. 
\end{equation*}
\end{enumerate}
\end{proposition}

\begin{remark}
 It follows from~(\ref{eq:NCRes.spectral-asymmetry-zeta-function-selfadjoint-at-integer-points}) that 
 \begin{equation*} 
  \zeta_\uparrow(P;0)=  \zeta_{\downarrow}(P;0)\  \Longleftrightarrow \ \Res\big[ \Pi_{-}(P)\big]=0. 
\end{equation*}

\end{remark}

The relation between the difference $\zeta_\uparrow(P;z)-\zeta_\downarrow(P;z)$ and the eta function $\eta(P;z)$ is given by the following result.

\begin{proposition}\label{prop:NCRes.spectral-asymmetry-in-terms-of-eta-function}
Suppose that $P$ is selfadjoint with $\check{\Theta}(P) = \C\setminus\R$. For all $z\in\C\setminus Z_w$, we have
\begin{equation}\label{eq:NCRes.spectral-asymmetry-in-terms-of-eta-function}
\zeta_\uparrow(P;z) - \zeta_{\downarrow}(P;z) = \left(1-e^{-i\pi z}\right)\zeta_\uparrow(P;z) - \left(1-e^{-i\pi z}\right)\eta(P;z) .
\end{equation}
\end{proposition}
\begin{proof}
As $F=\Pi_+(P)-\Pi_-(P)$, we have
\begin{equation*}
F|P|^{-z} = \Pi_+(P)|P|^{-z} - \Pi_-(P)|P|^{-z} .
\end{equation*}
As by~(\ref{eq:NCRes.up-down-zeta-functions-spectral-representations}) we have $\Pi_+(P)|P|^{-z} = P_\uparrow^{-z} - e^{i\pi z}\Pi_-(P)|P|^{-z}$, we get
\begin{equation*}
F|P|^{-z} = P_\uparrow^{-z} - \big(1+e^{i\pi z}\big)\Pi_-(P)|P|^{-z} .
\end{equation*}
By~(\ref{eq:NCRes.spectral-asymmetry-in-terms-of-absolute-value}) we have
\begin{equation*}
P_\uparrow^{-z} - P_\downarrow^{-z} = \big(e^{i\pi z} - e^{-i\pi z}\big)\Pi_-(P)|P|^{-z} = \big(1-e^{-i\pi z}\big)\big(e^{i\pi z}+1\big)\Pi_-(P)|P|^{-z} .
\end{equation*}
It then follows that
\begin{equation*}
P_\uparrow^{-z} - P_\downarrow^{-z} = \big(1-e^{-i\pi z}\big)\big(P_\uparrow^{-z} - F|P|^{-z}\big) .
\end{equation*}
Applying the canonical trace to both sides for $z\in\C\setminus Z_w$ and using the definitions of $\eta(P;z)$ and $\zeta_{\uparrow\downarrow}(P;z)$ gives~(\ref{eq:NCRes.spectral-asymmetry-in-terms-of-eta-function}). The proof is complete.
\end{proof}

\begin{corollary}\label{cor:NCRes.spectral-asymmetry-in-terms-of-eta-function-at-even-integer}
Suppose that $P$ is selfadjoint with $\check{\Theta}(P) = \C\setminus\R$. For any even integer $k\in 2\Z$, we have
\begin{equation}\label{eq:NCRes.spectral-asymmetry-in-terms-of-eta-function-at-even-integer}
w \Res_{z=k}\eta(P;z) = \Res\bigl[P^{-k}\big] + \frac{iw}{\pi} \lim_{z\rightarrow k}\big[\zeta_\uparrow(P;z) - \zeta_{\downarrow}(P;z)\big] .
\end{equation}
In particular, if $\Res[P^{-k}]=0$, then 
\begin{equation*}
 \Res_{z=k}\eta(P;z) = \frac{i}{\pi}\big(\zeta_\uparrow(P;k) - \zeta_{\downarrow}(P;k)\big). 
\end{equation*}
\end{corollary}
\begin{proof}
Let $k\in 2\Z$. Near $z=k$ we have $1-e^{-i\pi z} = 1-e^{-i\pi (z-k)} \sim i\pi(z-k)$. Moreover, by Proposition~\ref{prop:NCRes.holomorphy-and-singularity-of-zeta-function} and Proposition~\ref{prop:NCRes.holomorphy-and-singularity-of-eta-function} the functions $\zeta_\uparrow(P;z)$ and $\eta(P;z)$ have at worst simple pole singularities at $z=k$, where the residue of $\zeta_\uparrow(P;z)$ is $w^{-1}\Res[P^{-k}]$. Thus, by letting $z\rightarrow k$ in~(\ref{eq:NCRes.spectral-asymmetry-in-terms-of-eta-function}) we get
\begin{equation*}
\lim_{z\rightarrow k}\big(\zeta_\uparrow(P;z) - \zeta_{\downarrow}(P;z)\big) = i\pi w^{-1}\Res\bigl[P^{-k}\big] - i\pi \Res_{z=k}\eta(P;z) .
\end{equation*}
This gives~(\ref{eq:NCRes.spectral-asymmetry-in-terms-of-eta-function-at-even-integer}). The result is proved.
\end{proof}

\begin{remark}\label{rem:NCRes.zeta-equality-at-even-integers}
Let $k$ be an even integer such that $\Res[P^{-k}] = 0$. Then by Proposition~\ref{prop:NCRes.holomorphy-and-singularity-of-zeta-function} both $\zeta_\uparrow(P;z)$ and $\zeta_{\downarrow}(P;z)$ are regular at $z=k$, and so~(\ref{eq:NCRes.spectral-asymmetry-in-terms-of-eta-function-at-even-integer}) shows that 
\begin{equation*}
 \zeta_\uparrow(P;k) = \zeta_{\downarrow}(P;k) \ \Longleftrightarrow \ \text{$\eta(P;z)$ is regular at $z=k$}. 
\end{equation*}
In particular, for $k=0$ by using~(\ref{eq:NCRes.spectral-asymmetry-zeta-function-selfadjoint-at-integer-points}) we get
\begin{equation*}
 \text{$\eta(P;z)$ is regular at $z=0$}  \ \Longleftrightarrow \  \zeta_\uparrow(P;0) = \zeta_{\downarrow}(P;0) \  \Longleftrightarrow \  \Res\big[ \Pi_{-}(P)\big]=0. 
\end{equation*}

\end{remark}

\subsection{General case} \label{subsec:zeta-asymmetry.general}
We now extend the above results to the non-selfadjoint case. We no longer assume $P$ to be selfadjoint, and we let $L_{\phi'}=\{\arg \lambda=\phi'\}$ be another ray contained in $\check{\Theta}(P)$ with $\phi<\phi'<\phi+2\pi$. In this setting, the role of the projection $\Pi_-(P)$ is played by the sectorial projection $\Pi_{\phi,\phi'}(P)$ defined by~(\ref{eq:sectorial.sectorial-projection-def}). Namely, by Theorem~\ref{thm:powers.asymmetry} we have
\begin{equation*}
 P_\phi^{-z}-P_{\phi'}^{-z} = \left(1-e^{-2i\pi z}\right) \Pi_{\phi,\phi'}(P)P^{-z}_{\phi}, \qquad z\in \C. 
\end{equation*}
If $P$ is selfadjoint and we take $\phi\in (0,\pi)$ and $\phi'\in (\pi,2\pi)$, then $\Pi_{\phi,\phi'}(P)=\Pi_-(P)$ (see~\cite[Rem.~9.9]{LP:FC2}), and we recover~(\ref{eq:NCRes.spectral-asymmetry-in-terms-of-absolute-value}). 

Recall that $\Pi_{\phi,\phi'}(P)$ is an operator in $\Psi^0(\T^n_\theta)$ such that $\Pi_{\phi,\phi'}(P)\Pi_0(P)=0$ (see~\cite[Cor.~9.3]{LP:FC2}). Thus, $\Pi_{\phi,\phi'}(P)P^{-z}_{\phi}$, $z\in \C$, is a holomorphic family in $\Psi^\bt(\T^n_\theta)$ of order~$-wz$, and we have $\Pi_{\phi,\phi'}(P)P^{-k}_{\phi}=\Pi_{\phi,\phi'}(P)P^{-k}$ for all $k\in \Z$. Therefore, by arguing exactly as in the selfadjoint case, we obtain the following asymmetry formulas. 

\begin{proposition} \label{prop:NCRes.spectral-asymmetry-zeta-function}
The following hold.
\begin{enumerate}
\item We have
\begin{equation} \label{eq:NCRes.spectral-asymmetry-zeta-function}
 \zeta_\phi(P;z)-  \zeta_{\phi'}(P;z)= \left(1-e^{-2i\pi z}\right) \TR\big[ \Pi_{\phi,\phi'}(P)P^{-z}_{\phi}\big], \qquad z\in \C\setminus Z_w. 
\end{equation}
\item For every $k\in\Z$, we have
\begin{equation} \label{eq:NCRes.spectral-asymmetry-zeta-function-at-integer-points}
w \lim_{z\rightarrow k}\big(\zeta_\phi(P;z) - \zeta_{\phi'}(P;z)\big) = 2i\pi\Res\big[\Pi_{\phi,\phi'}(P)P^{-k}\big] .
\end{equation}
In particular, for $k=0$ we get
\begin{equation} \label{eq:NCRes.spectral-asymmetry-zeta-function-at-the-origin}
  \zeta_\phi(P;0)-  \zeta_{\phi'}(P;0)=2i\pi w^{-1} \Res\big[ \Pi_{\phi,\phi'}(P)\big]. 
\end{equation}
\end{enumerate}
\end{proposition}

\begin{remark}
 For elliptic \psidos\ on closed manifolds the asymmetry formulas~(\ref{eq:NCRes.spectral-asymmetry-zeta-function})--(\ref{eq:NCRes.spectral-asymmetry-zeta-function-at-the-origin}) go back to Wodzicki~\cite{Wo:IM82} (see also~\cite{Po:IJM06}). In the selfadjoint case the formulas~(\ref{eq:NCRes.spectral-asymmetry-in-terms-of-eta-function})--(\ref{eq:NCRes.spectral-asymmetry-in-terms-of-eta-function-at-even-integer}) go back to Shubin~\cite{Sh:Springer01} and Wodzicki~\cite{Wo:IM82} (see also~\cite{Po:IJM06, LMP:IJM12}).
\end{remark}

\begin{remark}
Let $k\in \Z$ be such that $\Res[P^{-k}] = 0$. Then by Proposition~\ref{prop:NCRes.holomorphy-and-singularity-of-zeta-function} both $\zeta_\phi(P;z)$ and $\zeta_{\phi'}(P;z)$ are regular at $z=k$, and so~(\ref{eq:NCRes.spectral-asymmetry-zeta-function-at-integer-points}) shows that 
\begin{equation*}
 \zeta_\phi(P;k) = \zeta_{\phi'}(P;k) \ \Longleftrightarrow \ \Res\big[\Pi_{\phi,\phi'}(P)P^{-k}\big] = 0. 
\end{equation*}
In particular, for $k=0$ we get 
\begin{equation*}
 \zeta_\phi(P;0) = \zeta_{\phi'}(P;0) \ \Longleftrightarrow \ \Res\big[\Pi_{\phi,\phi'}(P)\big] = 0. 
\end{equation*}
\end{remark}

\subsection{Asymmetry formulas for $\zeta$-regularized determinants}
As in the previous subsection, we let $L_{\phi'}=\{\arg \lambda=\phi'\}$ be another ray contained in $\check{\Theta}(P)$ with $\phi<\phi'<\phi+2\pi$. We have the following asymmetry formulas for $\zeta$-regularized determinants. 

\begin{proposition}
 We have
\begin{equation} \label{eq:NCRes.det-proportion-formula}
 \frac{{\det}_{\phi'}(P)}{{\det}_\phi(P)}= \exp\left(2\pi^2w^{-1}\Res\big[\Pi_{\phi,\phi'}(P)\big]\right) \exp\left(2i\pi \FP_{z=0}\TR\big[\Pi_{\phi,\phi'}(P)P_\phi^{-z}\big] \right). 
\end{equation}
\end{proposition}
\begin{proof}
 We have 
 \begin{equation} \label{eq:NCRes.det-proportion-in-terms-of-derivatives-of-zeta}
 \frac{{\det}_{\phi'}(P)}{{\det}_\phi(P)}= \exp\left(\zeta_\phi'(P;0)-\zeta_{\phi'}'(P;0)\right). 
\end{equation}
By Proposition~\ref{prop:NCRes.spectral-asymmetry-zeta-function} we have
\begin{equation*}
  \zeta_\phi(P;z)-  \zeta_{\phi'}(P;z)= \left(1-e^{-2i\pi z}\right) \TR\big[ \Pi_{\phi,\phi'}(P)P^{-z}_{\phi}\big], \qquad z\in \C\setminus Z_w. 
\end{equation*}

As mentioned in Section~\ref{subsec:zeta-asymmetry.general}, the function $\TR[ \Pi_{\phi,\phi'}(P)P^{-z}_{\phi}]$ has at worst a simple pole at $z=0$ whose residue is equal to $w^{-1}\Res[ \Pi_{\phi,\phi'}(P)]$. Thus, near $z=0$ we have
\begin{equation*}
 \TR[ \Pi_{\phi,\phi'}(P)P^{-z}_{\phi}]=a_{-1}z^{-1}+a_0+ \op{O}\left(|z|\right), 
\end{equation*}
where we have set $a_{-1}=w^{-1}\Res[ \Pi_{\phi,\phi'}(P)]$ and $a_0=\FP_{z=0}\TR[\Pi_{\phi,\phi'}(P)P_\phi^{-z}]$. 
Therefore, near $z=0$ we may write  
\begin{align*}
 \zeta_\phi(P;z)-  \zeta_{\phi'}(P;z) &= \left(2i\pi z + 2\pi^2z^2 +\op{O}\left(|z|^3\right)\right) \left(a_{-1}z^{-1}+a_0+ \op{O}\left(|z|\right)\right) \\
 & = 2i\pi a_{-1} +\big( 2i\pi a_0 + 2\pi^2 a_{-1}\big)z +\op{O}\left(|z|^2\right). 
\end{align*}
It follows that 
\begin{equation*}
 \zeta_\phi'(P;0)-\zeta_{\phi'}'(P;0)=2i\pi a_0 + 2\pi^2 a_{-1}.
\end{equation*}
Combining this with~(\ref{eq:NCRes.det-proportion-in-terms-of-derivatives-of-zeta}) gives~(\ref{eq:NCRes.det-proportion-formula}). The proof is complete. 
\end{proof}

\subsection{Noncommutative residue of projections}\label{subsec:asymmetry.projections}
By~(\ref{eq:NCRes.spectral-asymmetry-zeta-function-selfadjoint-at-integer-points}) and~(\ref{eq:NCRes.spectral-asymmetry-zeta-function-at-the-origin}), the dependence of $\zeta_\phi(P;0)$ on the spectral cut is measured by the noncommutative residues of the projections $\Pi_-(P)$ and $\Pi_{\phi,\phi'}(P)$. Moreover, when $P$ is selfadjoint, Remark~\ref{rem:NCRes.zeta-equality-at-even-integers} shows that the vanishing of $\Res[\Pi_-(P)]$ is equivalent to the regularity at $z=0$ of the eta function $\eta(P;z)$. 

For elliptic \psidos\ on closed manifolds we have the following results: 
\begin{itemize}
 \item[(a)] The noncommutative residue of a zeroth order \psido\ projection is always zero (Wodzicki~\cite{Wo:IM84}). 
 
 \item[(b)] The eta function of a selfadjoint elliptic \psido\ is always regular at $z=0$ (Atiyah--Patodi--Singer~\cite{APS:MPCPS76}, Gilkey~\cite{Gi:AIM81}). 
 
 \item[(c)] The regular value $\zeta_\phi(P;0)$ does not depend on the spectral cut (Wodzicki~\cite{Wo:IM84}). 
\end{itemize}
These three results are equivalent. Namely, (a) implies (b) and (c) by the analogues of~(\ref{eq:NCRes.spectral-asymmetry-zeta-function-selfadjoint-at-integer-points}) and~(\ref{eq:NCRes.spectral-asymmetry-zeta-function-at-the-origin}), and it follows from an observation of Br\"uning--Lesch~\cite[Lem.~2.7]{BL:DMJ99} that (b) implies (a) (see~\cite[Rem.~4.5]{Po:IJM06}). 

On NC tori we do not know whether the analogue of (a) holds. This leads us to the following question. 

\begin{question}\label{que:asymmetry.projections}
 Do we have $\Res[\Pi]=0$ for every $\Pi \in  \Psi^0(\T^n_\theta)$ such that $\Pi^2=\Pi$? 
\end{question}

An affirmative answer would give the analogues of (b) and (c) for NC tori. We shall see in Section~\ref{sec:odd-class} that in odd dimension the answer is affirmative for the sectorial projections of even order odd-class elliptic \psidos\ (see Proposition~\ref{lem:odd-class.sectorial-projection-of-odd-class-psidos}). 

\section{Zeta and Eta Functions for Odd-Class Operators}\label{sec:odd-class}
In this section, we introduce odd-class \psidos\ on NC tori. For \psidos\ on closed manifolds this notion was first introduced in~\cite{KV:GDEO} (see also~\cite{Po:IJM06, LMP:IJM12}). We first show that, in odd dimension, the zeta functions of elliptic odd-class \psidos\ are regular at integer points. We then show that, in odd dimension, the functional $\widehat{\TR}$ of Definition~\ref{def:NCRes.finite-part-trace} is a trace on the algebra of odd-class \psidos. This is the analogue for NC tori of the canonical trace of odd-class \psidos\ of~\cite{KV:GDEO}. For operators of even order we use it to determine the values at integer points of the zeta and eta functions. In particular, the eta functions are regular at integer points and the values of the zeta functions at these points do not depend on the spectral cut.

\subsection{Odd-class \psidos}

\begin{definition}\label{def:odd-class.R-star-homogeneous}
A symbol $\rho(\xi)\in S_m(\T^n_\theta\times\Rn)$, $m\in\Z$, is called \emph{$\R^*$-homogeneous} if
\begin{equation*}
\rho(\lambda\xi) = \lambda^m\rho(\xi) \qquad \text{for all $\lambda\in\R^*$}.
\end{equation*}
\end{definition}

\begin{example}
If $m\in\N_0$ and $\rho(\xi)$ is a homogeneous polynomial of degree~$m$, then $\rho(\xi)$ is $\R^*$-homogeneous.
\end{example}

\begin{remark}\label{rem:odd-class.R-star-parity}
A symbol $\rho(\xi)\in S_m(\T^n_\theta\times\Rn)$ is $\R^*$-homogeneous if and only if
\begin{equation*}
\rho(-\xi) = (-1)^{m}\rho(\xi) \qquad \text{for all $\xi\in\Rn\setminus 0$}.
\end{equation*}
\end{remark}

\begin{remark}\label{rem:odd-class.differentiation-of-symbols}
Suppose that $\rho(\xi)\in S_m(\T^n_\theta\times\Rn)$ and $\sigma(\xi)\in S_{m'}(\T^n_\theta\times\Rn)$ are $\R^*$-homogeneous. Then the following hold.
\begin{enumerate}
\item[(i)] $\partial_\xi^\alpha\delta^\beta\rho(\xi)$ is $\R^*$-homogeneous for all multi-orders $\alpha$ and $\beta$.
\item[(ii)] $\rho(\xi)\sigma(\xi)$ and $\rho(\xi)^*$ are $\R^*$-homogeneous.
\item[(iii)] If $\rho(\xi)$ is invertible for all $\xi\neq 0$, then $\rho(\xi)^{-1}$ is $\R^*$-homogeneous.
\end{enumerate}
\end{remark}

\begin{definition}
Let $P\in\Psi^m(\T^n_\theta)$, $m\in\Z$, have symbol $\rho(\xi)\sim\sum_{j\geq 0}\rho_{m-j}(\xi)$. We say that $P$ is \emph{odd-class} if all the homogeneous symbols $\rho_{m-j}(\xi)$ are $\R^*$-homogeneous.
\end{definition}

\begin{example}
Every differential operator on $\T^n_\theta$ is odd-class.
\end{example}

In what follows we denote by $\Psi^m_{\op{odd}}(\T^n_\theta)$, $m\in\Z$, the subspace of $\Psi^m(\T^n_\theta)$ consisting of odd-class operators. We also set
\begin{equation*}
\Psi^\Z_{\op{odd}}(\T^n_\theta) := \bigcup_{m\in\Z}\Psi^m_{\op{odd}}(\T^n_\theta) .
\end{equation*}

\begin{proposition}\label{prop:odd-class.composition-and-adjoint}
$\Psi^\Z_{\op{odd}}(\T^n_\theta)$ is a subalgebra of $\Psi^\Z(\T^n_\theta)$ which is closed under taking (formal) adjoints. 
\end{proposition}
\begin{proof}
As $\Psi^\Z_{\op{odd}}(\T^n_\theta)$ is a subspace of $\Psi^\Z(\T^n_\theta)$, we only need to show that $\Psi^\Z_{\op{odd}}(\T^n_\theta)$ is closed under composition and taking adjoints. 

For $i=1,2$ let $P_i\in\Psi^{m_i}_{\op{odd}}(\T^n_\theta)$, $m_i\in\Z$, have symbol $\rho_i(\xi)\sim\sum_{j\geq 0}\rho_{i,m_i-j}(\xi)$. Thanks to Proposition~\ref{prop:PsiDOs.composition} the composition $P_1P_2$ is an operator in $\Psi^{m_1+m_2}(\T^n_\theta)$ with symbol $\rho_1\sharp \rho_2(\xi)\sim\sum_{j\geq 0}(\rho_1\sharp \rho_2)_{m_1+m_2-j}(\xi)$, where
\begin{equation*}
(\rho_1\sharp \rho_2)_{m_1+m_2-j}(\xi) = \sum_{k+l+|\alpha|=j} \frac{1}{\alpha !} \partial_\xi^\alpha\rho_{1,m_1-k}(\xi) \delta^\alpha \rho_{2,m_2-l}(\xi), \qquad \xi \neq 0.
\end{equation*}
As $\rho_{1,m_1-k}(\xi)$ and $\rho_{2,m_2-l}(\xi)$ are $\R^*$-homogeneous, it follows from Remark~\ref{rem:odd-class.differentiation-of-symbols} that each summand $\partial_\xi^\alpha\rho_{1,m_1-k}(\xi) \delta^\alpha \rho_{2,m_2-l}(\xi)$ is $\R^*$-homogeneous, and so each of the homogeneous symbols $(\rho_1\sharp \rho_2)_{m_1+m_2-j}(\xi)$, $j\geq 0$, is $\R^*$-homogeneous. It then follows that $P_1P_2$ is odd-class, and so $\Psi^\Z_{\op{odd}}(\T^n_\theta)$ is closed under composition. 

It remains to show that $\Psi^\Z_{\op{odd}}(\T^n_\theta)$ is closed under taking adjoints. Let $P\in\Psi^{m}_{\op{odd}}(\T^n_\theta)$, $m\in\Z$, have symbol $\rho(\xi)\sim\sum_{j\geq 0}\rho_{m-j}(\xi)$. By Proposition~\ref{prop:PsiDOs.adjoint}, its formal adjoint $P^*$ is in $\Psi^{m}(\T^n_\theta)$ and has symbol $\rho^\star(\xi)\sim\sum_{j\geq 0}\rho^\star_{m-j}(\xi)$, where
\begin{equation*}
\rho^\star_{m-j}(\xi) = \sum_{k+|\alpha|=j} \frac{1}{\alpha !} \delta^\alpha\partial_\xi^\alpha \left[\rho_{m-k}(\xi)^*\right], \qquad \xi \neq 0.
\end{equation*}
As the symbols $\rho_{m-j}(\xi)$ are $\R^*$-homogeneous, by Remark~\ref{rem:odd-class.differentiation-of-symbols} each summand $\delta^\alpha\partial_\xi^\alpha[\rho_{m-k}(\xi)^*]$ is $\R^*$-homogeneous, and so all the homogeneous symbols $\rho^\star_{m-j}(\xi)$ are $\R^*$-homogeneous. This means that $P^*$ is odd-class. The proof is complete.
\end{proof}

\begin{proposition}\label{prop:odd-class.parametrix}
If $P\in\Psi^m_{\op{odd}}(\T^n_\theta)$, $m\in\Z$, is elliptic, then any parametrix for $P$ is in $\Psi^{-m}_{\op{odd}}(\T^n_\theta)$. 
\end{proposition}
\begin{proof}
Let $\rho(\xi)\sim\sum \rho_{m-j}(\xi)$ be the symbol of $P$, and let $Q\in \Psi^{-m}(\T^n_\theta)$ be a parametrix for $P$. By Proposition~\ref{prop:PsiDOs.parametrix}, the operator $Q$ has symbol $\sigma(\xi)\sim\sum_{j\geq 0}\sigma_{-m-j}(\xi)$, where
\begin{gather*}
 \sigma_{-m}(\xi)=\rho_m(\xi)^{-1},\\
\sigma_{-m-j}(\xi)=-\!\!\!\sum_{\substack{k+l+|\alpha|=j \\ l<j}}\!\! \frac{1}{\alpha !}\rho_m(\xi)^{-1}\partial_\xi^\alpha\rho_{m-k}(\xi)\delta^\alpha\sigma_{-m-l}(\xi), \qquad j\geq 1 .
\end{gather*}

By assumption the symbols $\rho_{m-j}(\xi)$, $j\geq 0$, are $\R^*$-homogeneous, since $P$ is odd-class. Remark~\ref{rem:odd-class.differentiation-of-symbols} then ensures that $ \sigma_{-m}(\xi)$ is  $\R^*$-homogeneous. Moreover, if we assume that the symbols $\sigma_{-m-l}(\xi)$ are $\R^*$-homogeneous for $l<j$, then it follows from the above formula for $\sigma_{-m-j}(\xi)$ that $\sigma_{-m-j}(\xi)$ is a linear combination of symbols of the form, 
\begin{equation*}
 \rho_m(\xi)^{-1}\partial_\xi^\alpha\rho_{m-k}(\xi)\delta^\alpha\sigma_{-m-l}(\xi), \qquad k+l+|\alpha|=j, \ l<j. 
\end{equation*}
By Remark~\ref{rem:odd-class.differentiation-of-symbols} these symbols are  $\R^*$-homogeneous, and so $\sigma_{-m-j}(\xi)$ is  $\R^*$-homogeneous as well. An induction then shows that all the homogeneous symbols of $Q$ are  $\R^*$-homogeneous, and so $Q$ is odd-class. The result is thus proved. 
\end{proof}

\subsection{Zeta functions of odd-class \psidos}
In this subsection we let $P\in\Psi^m_{\op{odd}}(\T^n_\theta)$, $m\in\N$, be an elliptic odd-class \psido\ with principal symbol $\rho_m(\xi)$.

\begin{proposition}\label{lem:odd-class.integer-powers-of-odd-class-psidos}
For any $k\in\Z\setminus\{0\}$, the operator $P^k$ is odd-class.
\end{proposition}
\begin{proof}
For $k\geq 1$ the result follows from Proposition~\ref{prop:odd-class.composition-and-adjoint}. For $k\leq -1$, note that $P^k=P^{-|k|}=(P^{|k|})^{-1}$. As $P^{|k|}$ is odd-class and $(P^{|k|})^{-1}$ is a parametrix of $P^{|k|}$, it follows from Proposition~\ref{prop:odd-class.parametrix} that $P^k$ is odd-class. The proof is complete.
\end{proof}

\begin{proposition}\label{rem:odd-class.NC-residue-of-odd-class-psidos}
Assume $n$ is odd. For any $Q\in\Psi^q_{\op{odd}}(\T^n_\theta)$, $q\geq -n$, the density $c_Q$ vanishes, and hence $\Res[Q]=0$.
\end{proposition}
\begin{proof}
Let $\rho_{-n}(\xi)$ be the symbol of degree~$-n$ of $Q$. As it is $\R^*$-homogeneous, we have
\begin{equation*}
c_Q = \int_{\bS^{n-1}} \rho_{-n}(\xi) d\xi = \int_{\bS^{n-1}} \rho_{-n}(-\xi) d\xi = (-1)^n \int_{\bS^{n-1}} \rho_{-n}(\xi) d\xi = (-1)^n c_Q .
\end{equation*}
As $n$ is odd we get $c_Q=-c_Q$, and hence $c_Q=0$, proving the result.
\end{proof}

Assume further that $P$ is elliptic with parameter, i.e., $\Theta(P)\neq\emptyset$, where $\Theta(P)$ is the elliptic parameter set of $P$ defined in Section~\ref{subsec:bg.Resolvent}. By Theorem~\ref{thm:bg.resolvent} the resolvent $(P-\lambda)^{-1}$ is contained in $\Psi^{-m,-1}(\T^n_\theta;\Lambda(P))$, where $\Lambda(P)$ is the pseudo-cone defined in Section~\ref{subsec:bg.Resolvent}. Thus, $(P-\lambda)^{-1}$ has symbol $\sigma(\xi;\lambda)\sim\sum_{j\geq 0}\sigma_{-m-j}(\xi;\lambda)$, where the $\sigma_{-m-j}(\xi;\lambda)$ are given by~(\ref{eq:Resolvent.symbol-resolvent1})--(\ref{eq:Resolvent.symbol-resolvent2}).

By definition of $\Psi^{-m,-1}(\T^n_\theta;\Lambda(P))$, there are $c>0$ and an open set $\Omega_c(P)\subseteq(\Rn\setminus 0)\times\C$ such that $\sigma_{-m-j}(\xi;\lambda)\in C^{\infty,\omega}(\T^n_\theta\times\Omega_c(P))$ and, for all $t>0$, we have
\begin{equation*}
\sigma_{-m-j}(t\xi;t^m\lambda) = t^{-m-j}\sigma_{-m-j}(\xi;\lambda) \qquad \forall(\xi,\lambda)\in\Omega_c(P) .
\end{equation*}
In the notation of Section~\ref{subsec:bg.Resolvent} we have
\begin{equation*}
\Omega_c(P) := \Omega_c(\Theta(P)) = \bigl\{(\xi,\lambda)\in(\R^n\setminus 0)\times\C;\ \lambda\in\Theta(P) \ \text{or}\ |\lambda|<c|\xi|^m\bigr\} .
\end{equation*}
In particular, $\Omega_c(P)$ is invariant under the dilations $(\xi,\lambda)\rightarrow(t\xi,t^m\lambda)$, $t>0$.

By definition $\Theta(P)$ consists of all $\lambda\in\C^*$ such that $\rho_m(\xi)-\lambda$ is invertible for all $\xi\in\Rn\setminus 0$. As $\rho_m(\xi)-(-1)^m\lambda = (-1)^m[\rho_m(-\xi)-\lambda]$ we see that $\Theta(P)$ is invariant under the transformation $\lambda\rightarrow(-1)^m\lambda$. This further implies that $\Omega_c(P)$ is invariant under the transformation $(\xi,\lambda)\rightarrow(-\xi,(-1)^m\lambda)$. Combining this with invariance under the dilations $(\xi,\lambda)\rightarrow(t\xi,t^m\lambda)$, $t>0$, gives invariance under dilations $(\xi,\lambda)\rightarrow(t\xi,t^m\lambda)$ for all $t\in \R^*$. 

This leads us to the following definition. 

\begin{definition}\label{def:odd-class.R-star-homogeneous-parametric}
A parametric homogeneous symbol $\eta(\xi;\lambda)\in S^d_l(\T^n_\theta\times\Omega_c(P))$, $l\in \Z$, $d\in \R$, is called \emph{$\R^*$-homogeneous} if 
\begin{equation*}
 \eta(t\xi; t^m\lambda)=t^l \eta(\xi;\lambda) \qquad \text{for all $(\xi,\lambda)\in \Omega_c(P)$ and $t\in \R^*$}. 
\end{equation*}
\end{definition}

As the above homogeneity property always holds for $t>0$, in the same way as in Remark~\ref{rem:odd-class.R-star-parity}, a symbol $\eta(\xi;\lambda)\in S^d_l(\T^n_\theta\times\Omega_c(P))$ is $\R^*$-homogeneous if and only if 
\begin{equation*}
 \eta(-\xi; (-1)^m\lambda)=(-1)^l \eta(\xi;\lambda) \qquad \text{for all $(\xi,\lambda)\in \Omega_c(P)$}. 
\end{equation*}
Moreover, Remark~\ref{rem:odd-class.differentiation-of-symbols} extends \emph{verbatim} to $\R^*$-homogeneous parametric symbols. In particular, by using~(\ref{eq:Resolvent.symbol-resolvent1})--(\ref{eq:Resolvent.symbol-resolvent2}) and arguing along the same lines as in the proof of Proposition~\ref{prop:odd-class.parametrix} we get the following result.

\begin{lemma}\label{lem:odd-class.resolvent}
Let $\sigma(\xi;\lambda)\sim\sum_{j\geq 0}\sigma_{-m-j}(\xi;\lambda)$ be the symbol of the resolvent $(P-\lambda)^{-1}$. Then all the homogeneous symbols $\sigma_{-m-j}(\xi;\lambda)$, $j\geq 0$, are $\R^*$-homogeneous. 
\end{lemma}

In addition, we mention the following consequence of Proposition~\ref{lem:odd-class.integer-powers-of-odd-class-psidos}. 

\begin{theorem}\label{thm:odd-class.zeta-function-regularity-odd-dimension-even-order}
Assume $n$ is odd. For any ray $L_\phi=\{\arg\lambda=\phi\}\subseteq\check{\Theta}(P)$, the zeta function $\zeta_\phi(P;z)$ is regular at all integer points $k\in\Z$.
\end{theorem}
\begin{proof}
We know the result for $k=0$. If $k\in\Z\setminus\{0\}$, then by Proposition~\ref{prop:NCRes.holomorphy-and-singularity-of-zeta-function} we have
\begin{equation*}
m\Res_{z=k} \zeta_\phi(P;z)= \Res\big[P^{-k}\big] .
\end{equation*}
By Proposition~\ref{lem:odd-class.integer-powers-of-odd-class-psidos} the operator $P^{-k}$ is odd-class, and so $\Res[P^{-k}]=0$ by Proposition~\ref{rem:odd-class.NC-residue-of-odd-class-psidos} (this is immediate if $P^{-k}$ has order~$<-n$). It follows that $\zeta_\phi(P;z)$ is regular at $z=k$. This completes the proof.
\end{proof}

In the rest of this subsection we let $L_\phi=\{\arg\lambda=\phi\}$ and $L_{\phi'}=\{\arg\lambda=\phi'\}$ be rays contained in $\check{\Theta}(P)$ with $\phi<\phi'<\phi+2\pi$.

\begin{proposition}\label{lem:odd-class.sectorial-projection-of-odd-class-psidos}
If $m$ is even, then the sectorial projection $\Pi_{\phi,\phi'}(P)$ is an odd-class zeroth order \psido.
\end{proposition}
\begin{proof}
We know by~\cite[Prop.~9.1]{LP:FC2} that $\Pi_{\phi,\phi'}(P)$ is a zeroth order \psido\ whose homogeneous symbols $\pi_{-j}(\xi)$, $j\geq 0$, are given by~(\ref{eq:Powers.homogeneous-symbols-sectorial}). As $m$ is even and $P$ is odd-class we have $\rho_m(-\xi)=\rho_m(\xi)$, and hence $\Sp(\rho_m(-\xi)) = \Sp(\rho_m(\xi))$. Thus, in~(\ref{eq:Powers.homogeneous-symbols-sectorial}) we may take $\gamma_{-\xi,\phi,\phi'} = \gamma_{\xi,\phi,\phi'}$. By Lemma~\ref{lem:odd-class.resolvent} the symbols $\sigma_{-m-j}(\xi;\lambda)$ are $\R^*$-homogeneous. As $m$ is even, this means that $\sigma_{-m-j}(-\xi;\lambda)=(-1)^{-j}\sigma_{-m-j}(\xi;\lambda)$. Thus,
\begin{align*}
\pi_{-j}(-\xi) &= \frac{i}{2\pi}\int_{\gamma_{\xi,\phi,\phi'}}\sigma_{-m-j}(-\xi;\lambda)\,d\lambda\\
&= (-1)^{-j} \frac{i}{2\pi}\int_{\gamma_{\xi,\phi,\phi'}}\sigma_{-m-j}(\xi;\lambda)\,d\lambda\\
&= (-1)^{-j} \pi_{-j}(\xi), \qquad \xi\neq 0 .
\end{align*}
That is, each symbol $\pi_{-j}(\xi)$ is $\R^*$-homogeneous. This proves the result.
\end{proof}

\subsection{The canonical trace of odd-class \psidos}\label{subsec:odd-class.canonical-trace}
In this subsection we show that, in odd dimension, the functional $\widehat{\TR}$ of Definition~\ref{def:NCRes.finite-part-trace} provides us with a canonical trace on odd-class \psidos. For \psidos\ on closed manifolds of odd dimension the canonical trace of odd-class \psidos\ was introduced by Kontsevich--Vishik~\cite{KV:GDEO} (see also~\cite{Gr:CM05, Le:AGAG99, Pa:AMS12}). Its uniqueness was established by Maniccia--Schrohe--Seiler~\cite{MSS:PAMS08} (see also~\cite{NO:SIGMA12, Po:JAM10}). 

Throughout this subsection we let $Q\in\Psi^w_{\op{odd}}(\T^n_\theta)$ be an elliptic odd-class \psido\ of \emph{even} order $w\in 2\N$ such that $\Theta(Q)\neq\emptyset$, and we let $L_\phi=\{\arg\lambda=\phi\}$ be a ray contained in $\check{\Theta}(Q)$. For instance, we may take $Q=1+\Delta$ and $\phi=\pi$, where $\Delta=\delta_1^2+\cdots+\delta_n^2$ is the flat Laplacian. 

\begin{lemma}\label{lem:odd-class.parity-complex-powers}
Let $A\in\Psi^a_{\op{odd}}(\T^n_\theta)$ and $B\in\Psi^b_{\op{odd}}(\T^n_\theta)$, $a,b\in\Z$. For $z\in\C$ let $c_j(z)(\xi)$, $j\geq 0$, be the homogeneous symbol of degree $a+b+wz-j$ of $AQ_\phi^zB$. Then 
\begin{equation*}
 c_j(z)(-\xi)=(-1)^{a+b-j}c_j(z)(\xi) \qquad \text{for all $\xi\in\R^n\setminus 0$}. 
\end{equation*}
\end{lemma}
\begin{proof}
Let $q_j(z)(\xi)$, $j\geq 0$, be the homogeneous symbol of degree $wz-j$ of $Q_\phi^z$. By~(\ref{eq:Powers.homogeneous-symbols}) we have
\begin{equation*}
 q_j(z)(\xi)=\frac{i}{2\pi}\int_{\gamma_\xi}\lambda_\phi^z\,\sigma_{-w-j}(\xi;\lambda)\,d\lambda, \qquad \xi\neq 0, 
\end{equation*}
where $\sigma_{-w-j}(\xi;\lambda)$ is the homogeneous symbol of degree~$-w-j$ of the resolvent $(Q-\lambda)^{-1}$. In the same way as in the proof of Proposition~\ref{lem:odd-class.sectorial-projection-of-odd-class-psidos}, as $w$ is even we may take $\gamma_{-\xi}=\gamma_\xi$, and Lemma~\ref{lem:odd-class.resolvent} ensures that $\sigma_{-w-j}(-\xi;\lambda)=(-1)^{j}\sigma_{-w-j}(\xi;\lambda)$. Thus, 
\begin{equation*}
 q_j(z)(-\xi)=(-1)^jq_j(z)(\xi) \qquad \text{for all $\xi\in\R^n\setminus 0$}. 
\end{equation*}

Let $\beta(\xi)\sim\sum_{j\geq 0}\beta_{b-j}(\xi)$ be the symbol of $B$. By Proposition~\ref{prop:PsiDOs.composition} the homogeneous symbol of degree $wz+b-j$ of $Q_\phi^zB$ is equal to
\begin{equation*}
 \sum_{k+l+|\alpha|=j}\frac{1}{\alpha!}\,\partial_\xi^\alpha q_k(z)(\xi)\,\delta^\alpha\beta_{b-l}(\xi). 
\end{equation*}
Under the substitution $\xi\rightarrow-\xi$ each summand is multiplied by $(-1)^{k+|\alpha|}(-1)^{b-l}=(-1)^{b-j}$, since $k+|\alpha|-l$ and $j=k+|\alpha|+l$ have the same parity. Therefore, the homogeneous symbol of degree $wz+b-j$ of $Q_\phi^zB$ is multiplied by $(-1)^{b-j}$ under the substitution $\xi\rightarrow-\xi$. Repeating this argument with the composition of $A$ and $Q_\phi^zB$ gives the result. 
\end{proof}

\begin{proposition}\label{prop:odd-class.canonical-trace}
Assume $n$ is odd. 
\begin{enumerate}
\item[(1)] Let $P\in\Psi^m_{\op{odd}}(\T^n_\theta)$, $m\in\Z$. Then $\tilde{t}_{PQ_\phi^{-z}}$ and $\TR[PQ_\phi^{-z}]$ are regular at $z=0$, and we have 
\begin{equation*}
 \lim_{z\rightarrow 0}\tilde{t}_{PQ_\phi^{-z}}=\hat{t}_P-t_{P\Pi_0(Q)}, \qquad \lim_{z\rightarrow 0}\TR\big[PQ_\phi^{-z}\big]=\widehat{\TR}[P]-\Tr\big[P\Pi_0(Q)\big]. 
\end{equation*}

\item[(2)] The functional $\widehat{\TR}$ is a trace on the algebra $\Psi^\Z_{\op{odd}}(\T^n_\theta)$, i.e., 
\begin{equation*}
 \widehat{\TR}[AB]=\widehat{\TR}[BA] \qquad \text{for all $A,B\in\Psi^\Z_{\op{odd}}(\T^n_\theta)$}. 
\end{equation*}
\end{enumerate}
\end{proposition}
\begin{proof}
Let $P\in\Psi^m_{\op{odd}}(\T^n_\theta)$, $m\in\Z$. If $m<-n$, then the first part is immediate, since in this case $\hat{t}_P=t_P$ and $Q_\phi^0=1-\Pi_0(Q)$. Suppose that $m\geq-n$, and set $P(z)=PQ_\phi^{z/w}+P\Pi_0(Q)$, $z\in\C$. As $Q_\phi^0=1-\Pi_0(Q)$ and $\Pi_0(Q)$ is a smoothing operator, it follows from Theorem~\ref{thm:powers.complex-powers} and Proposition~\ref{prop:Hol.composition-of-psidos} that this is a holomorphic gauging for $P$, and $P(z)$ and $PQ_\phi^{z/w}$ have the same homogeneous symbols. Therefore, by Lemma~\ref{lem:odd-class.parity-complex-powers} (with $A=P$ and $B=1$) the homogeneous symbol $\rho_{m+n}(z)(\xi)$ of degree $z-n$ of $P(z)$ is such that $\rho_{m+n}(z)(-\xi)=(-1)^{-n}\rho_{m+n}(z)(\xi)=-\rho_{m+n}(z)(\xi)$, since $n$ is odd. Thus, 
\begin{equation*}
 \gamma_{m+n}(\rho_{\!{}_{P(z)}})=\int_{\bS^{n-1}}\rho_{m+n}(z)(\xi)d\xi=0 \qquad \text{for all $z\in\C$}. 
\end{equation*}
Combining this with Proposition~\ref{prop:NCRes.trace-density-extension} shows that $\tilde{t}_{P(z)}$ is regular at $z=0$ and $\lim_{z\rightarrow 0}\tilde{t}_{P(z)}=\hat{L}(\rho_{\!{}_{P}})=\hat{t}_P$. As $\tilde{t}_{P(z)}=\tilde{t}_{PQ_\phi^{z/w}}+t_{P\Pi_0(Q)}$ for $z\not\in\Z$, this gives the first part. 

Let $A\in\Psi^a_{\op{odd}}(\T^n_\theta)$ and $B\in\Psi^b_{\op{odd}}(\T^n_\theta)$, $a,b\in\Z$. If $a+b<-n$, then $\widehat{\TR}[AB]=\Tr[AB]=\Tr[BA]=\widehat{\TR}[BA]$. Suppose that $a+b\geq-n$. In the rest of the proof we take $Q=1+\Delta$ and $\phi=\pi$, so that $w=2$ and $\Pi_0(Q)=0$. Set 
\begin{equation*}
 C(z)=ABQ^{\frac{z}2}-AQ^{\frac{z}2}B, \qquad z\in\C. 
\end{equation*}
By Theorem~\ref{thm:powers.complex-powers} and Proposition~\ref{prop:Hol.composition-of-psidos} this is a holomorphic family in $\Psi^\bt(\T^n_\theta)$ of order $z+a+b$ such that $C(0)=0$. That is, $C(z)$ is a holomorphic gauging for the zero operator regarded as an element of $\Psi^{a+b}(\T^n_\theta)$. Moreover, by Lemma~\ref{lem:odd-class.parity-complex-powers} the homogeneous symbol of degree $z-n$ of $C(z)$ is an odd function of $\xi$, and so in the same way as above $\gamma_{a+b+n}(\rho_{\!{}_{C(z)}})=0$ for all $z\in\C$. Therefore, by Proposition~\ref{prop:NCRes.trace-density-extension} we have 
\begin{equation*}
 \lim_{z\rightarrow 0}\TR\big[C(z)\big]=\tau\big[\hat{L}(0)\big]=0. 
\end{equation*}
In addition, if $z\not\in\Z$, then by Corollary~\ref{cor:NCRes.TR-and-Res-are-traces} we have $\TR[BAQ^{\frac{z}2}]=\TR[AQ^{\frac{z}2}B]$, and hence 
\begin{equation*}
 \TR\big[[A,B]Q^{\frac{z}2}\big]=\TR\big[ABQ^{\frac{z}2}\big]-\TR\big[AQ^{\frac{z}2}B\big]=\TR\big[C(z)\big]. 
\end{equation*}
As $[A,B]$ is odd-class by Proposition~\ref{prop:odd-class.composition-and-adjoint}, the first part shows that the left-hand side converges to $\widehat{\TR}[[A,B]]$ as $z\rightarrow 0$. It then follows that $\widehat{\TR}[[A,B]]=0$. The proof is complete. 
\end{proof}

\begin{remark}
The first part of Proposition~\ref{prop:odd-class.canonical-trace} shows that, for odd-class \psidos\ in odd dimension, the regularized trace $\lim_{z\rightarrow 0}\TR[PQ_\phi^{-z}]$ does not depend on the choice of the odd-class elliptic operator $Q$ of even order and of the spectral cut $L_\phi$, as long as $Q$ is invertible. Note also that, by Remark~\ref{rmk:NCRes.finite-part-not-trace}, the functional $\widehat{\TR}$ is not a trace on the whole algebra $\Psi^\Z(\T^n_\theta)$. 
\end{remark}

\subsection{Zeta and eta functions at integer points}\label{subsec:odd-class.integer-points}
In this subsection we use the canonical trace of odd-class \psidos\ to determine the values of zeta and eta functions at integer points. We let $P\in\Psi^m_{\op{odd}}(\T^n_\theta)$, $m\in\N$, be an elliptic odd-class \psido\ with $\Theta(P)\neq\emptyset$, and let $L_\phi=\{\arg\lambda=\phi\}$ be a ray contained in $\check{\Theta}(P)$. We denote by $E_0(P)$ the generalized nullspace of $P$. In what follows we use the convention $P^0=1$. 

\begin{proposition}\label{prop:odd-class.generalized-zeta-values}
Assume $n$ is odd and $m$ is even. Let $A\in\Psi^\Z_{\op{odd}}(\T^n_\theta)$. Then the generalized zeta function $\zeta_\phi(P,A;z)$ is regular at every integer point $k\in\Z$, and we have 
\begin{equation*}
 \zeta_\phi(P,A;k)=\widehat{\TR}\big[AP^{-k}\big]-\Tr\big[AP^{-k}\Pi_0(P)\big]. 
\end{equation*}
\end{proposition}
\begin{proof}
Let $k\in\Z$. By Proposition~\ref{prop:odd-class.composition-and-adjoint} and Proposition~\ref{lem:odd-class.integer-powers-of-odd-class-psidos} the operator $AP^{-k}$ is odd-class. Moreover, we have $AP^{-k}P_\phi^{-z}=AP_\phi^{-k-z}$, and hence $\zeta_\phi(P,A;k+z)=\TR[AP^{-k}P_\phi^{-z}]$. The result then follows from the first part of Proposition~\ref{prop:odd-class.canonical-trace} (with $Q=P$). 
\end{proof}

\begin{theorem}\label{thm:odd-class.zeta-function-spectral-asymmetry}
Assume $n$ is odd and $m$ is even. Then 
\begin{equation*}
 \zeta_\phi(P;k)=\widehat{\TR}\big[P^{-k}\big] \quad \text{for all $k\in\Z\setminus\{0\}$}, \qquad \zeta_\phi(P;0)=-\dim E_0(P). 
\end{equation*}
In particular, if $L_{\phi'}=\{\arg\lambda=\phi'\}$ is another ray contained in $\check{\Theta}(P)$, then 
\begin{equation*}
\zeta_\phi(P;k) = \zeta_{\phi'}(P;k) \qquad \text{for all $k\in\Z$}.
\end{equation*}
\end{theorem}
\begin{proof}
Let $k\in\Z$. By Proposition~\ref{prop:odd-class.generalized-zeta-values} (with $A=1$) we have $\zeta_\phi(P;k)=\widehat{\TR}[P^{-k}]-\Tr[P^{-k}\Pi_0(P)]$. If $k\geq 1$, then $P^{-k}\Pi_0(P)=0$, since $P^{-k}$ is the partial inverse of $P^k$. If $k\leq-1$, then $P^{-k}\Pi_0(P)$ is a finite rank operator whose range is contained in $E_0(P)$ and which is nilpotent, and so its trace is zero. This gives the result for $k\neq 0$. 

For $k=0$ we get $\zeta_\phi(P;0)=\widehat{\TR}[1]-\Tr[\Pi_0(P)]=\widehat{\TR}[1]-\dim E_0(P)$. The constant function $1$ is a symbol of the identity operator, and so $\rho_{{}_{1}}(\xi)-1\in\stS^{-\infty}(\T^n_\theta\times\R^n)$. As $\rho_{{}_{1}}(\xi)=\sum_{k\in\Z^n}\chi_0(\xi-k)$ is $\Z^n$-periodic, it follows that $\rho_{{}_{1}}(\xi)-1$ is a periodic function that converges to $0$ at infinity, and hence $\rho_{{}_{1}}(\xi)=1$ for all $\xi\in\R^n$. Therefore, by~(\ref{eq:heat.Lhat-def}) we have $\hat{L}(\rho_{{}_{1}})=0$, i.e., $\widehat{\TR}[1]=0$. Thus, $\zeta_\phi(P;0)=-\dim E_0(P)$. Finally, as the above values of $\zeta_\phi(P;k)$, $k\in\Z$, do not depend on the ray $L_\phi$, we get the last part. The proof is complete. 
\end{proof}

\begin{remark}
For elliptic \psidos\ on closed manifolds Theorem~\ref{thm:odd-class.zeta-function-regularity-odd-dimension-even-order} and the last part of Theorem~\ref{thm:odd-class.zeta-function-spectral-asymmetry} are proved in~\cite{Po:IJM06}. The regularity at integer points of the generalized zeta functions in Proposition~\ref{prop:odd-class.generalized-zeta-values} is due to Grubb~\cite{Gr:CM05}.
\end{remark}

Suppose now that $P$ is selfadjoint with $\check{\Theta}(P)=\C\setminus\R$. As in Section~\ref{subsec:eta} we let $F=P|P|^{-1}$ be the sign operator of $P$, and we let $\Pi_-(P)$ be the orthogonal projection onto the negative eigenspace of $P$. 

\begin{theorem}\label{thm:odd-class.eta-function-regularity}
Assume $n$ is odd and $m$ is even. Then the eta function $\eta(P;z)$ is regular at every integer point $k\in\Z$, and we have
\begin{gather*}
 \eta(P;k)=\widehat{\TR}\big[P^{-k}\big]=\zeta_\uparrow(P;k)=\zeta_\downarrow(P;k) \qquad \text{if $k$ is odd}, \\
 \eta(P;k)=\widehat{\TR}\big[FP^{-k}\big] \qquad \text{if $k$ is even and $k\neq 0$}, \\
 \eta(P;0)=\widehat{\TR}[F]=-2\,\widehat{\TR}\big[\Pi_-(P)\big]-\dim\ker P. 
\end{gather*}
\end{theorem}
\begin{proof}
The projection $\Pi_-(P)$ agrees with the sectorial projection $\Pi_{\phi,\phi'}(P)$ with $\phi\in(0,\pi)$ and $\phi'\in(\pi,2\pi)$, and so it is odd-class by Proposition~\ref{lem:odd-class.sectorial-projection-of-odd-class-psidos}. As $F=1-\Pi_0(P)-2\Pi_-(P)$ and $\Pi_0(P)$ is a smoothing operator, it follows that $F$ is odd-class. Therefore, by Proposition~\ref{prop:odd-class.composition-and-adjoint} the absolute value $|P|=FP$ is an elliptic odd-class \psido\ of order $m$. Moreover, $\check{\Theta}(|P|)=\C\setminus[0,\infty)$ and $\Pi_0(|P|)=\Pi_0(P)$. 

Recall that $\eta(P;z)=\zeta(|P|,F;z)$. As $F\Pi_0(P)=0$, by applying Proposition~\ref{prop:odd-class.generalized-zeta-values} to the pair $(|P|,F)$ we see that $\eta(P;z)$ is regular at every integer point $k\in\Z$ in such a way that
\begin{equation*}
 \eta(P;k)=\widehat{\TR}\big[F|P|^{-k}\big]. 
\end{equation*}
If $k$ is even, then $|P|^{-k}=P^{-k}$, and so $\eta(P;k)=\widehat{\TR}[FP^{-k}]$. If $k$ is odd, then 
\begin{equation*}
 F|P|^{-k}=F|P|^{-1}|P|^{-(k-1)}=P^{-1}P^{-(k-1)}=P^{-k}, 
\end{equation*}
and so by using Theorem~\ref{thm:odd-class.zeta-function-spectral-asymmetry} we get $\eta(P;k)=\widehat{\TR}[P^{-k}]=\zeta_\uparrow(P;k)=\zeta_\downarrow(P;k)$. 

Finally, for $k=0$ we get $\eta(P;0)=\widehat{\TR}[F]=\widehat{\TR}[1]-\widehat{\TR}[\Pi_0(P)]-2\widehat{\TR}[\Pi_-(P)]$. We have $\widehat{\TR}[1]=0$ by the proof of Theorem~\ref{thm:odd-class.zeta-function-spectral-asymmetry}. Moreover, as $\Pi_0(P)$ is a smoothing operator, we have $\widehat{\TR}[\Pi_0(P)]=\Tr[\Pi_0(P)]=\dim\ker P$. This gives the formula for $\eta(P;0)$. The proof is complete. 
\end{proof}

\begin{remark}
For elliptic \psidos\ on closed manifolds the regularity of the eta function at integer points was established in~\cite{LMP:IJM12}.
\end{remark}


\begin{thebibliography}{BMRS}

\bibitem{APS:MPCPS75} Atiyah, M.F.; Patodi, V.K.; Singer, I.M.: \emph{Spectral asymmetry and Riemannian geometry. I}. 
Math.\ Proc.\ Cambridge Philos.\ Soc.\ \textbf{77} (1975), 43--69.

\bibitem{APS:MPCPS76} Atiyah, M.F.; Patodi, V.K.; Singer, I.M.: \emph{Spectral asymmetry and Riemannian geometry. III}. 
Math.\ Proc.\ Cambridge Philos.\ Soc.\ \textbf{79} (1976), 71--99.

\bibitem{Ba:CRAS88} Baaj, S.: \emph{Calcul pseudo-diff\'erentiel et produits crois\'es de $C^*$-alg\`ebres. I, II}. 
C.\ R.\ Acad.\ Sc.\ Paris, s\'er.~I, \textbf{307} (1988), 581--586, 663--666.

\bibitem{BF:CMP86} Bismut, J.-M.; Freed, D.S.: \emph{The analysis of elliptic families. II. Dirac operators, eta invariants, and the holonomy theorem}. Comm.\ Math.\ Phys.\ \textbf{107} (1986), 103--163.

\bibitem{BL:DMJ99} Br\"uning, J.; Lesch, M.: \emph{On the eta-invariant of certain nonlocal boundary value problems}. Duke Math.\ J.\ \textbf{96} (1999), no.\ 2, 425--468.

\bibitem{Co:CRAS80} Connes, A.: \emph{$C^*$-alg\`ebres et g\'eom\'etrie diff\'erentielle}.  C.\ R.\ Acad.\ Sc.\ Paris, s\'er.~A, \textbf{290} (1980), 599--604.

\bibitem{Co:AdvM81} Connes, A.: \emph{An analogue of the Thom isomorphism for crossed products of a $C^*$-algebra by an
action of $\R$}. Adv.\ Math.\ \textbf{39} (1981), 31--55.

\bibitem{Co:NCG} Connes, A.: \emph{Noncommutative geometry}. Academic Press,\ Inc.,\ San Diego, CA, 1994.

\bibitem{CF:MJM19} Connes, A.; Fathizadeh, F.: \emph{The term $a_4$ in the heat kernel expansion of noncommutative tori}. 
M\"unster J.\ Math.\ \textbf{12} (2019), 239--410. 

\bibitem{CM:GAFA95} Connes, A.; Moscovici, H.: \emph{The local index formula in noncommutative geometry}. 
  Geom.\ Funct.\ Anal.\ \textbf{5} (1995), no.\ 2, 174--243.

\bibitem{CM:JAMS14} Connes, A.; Moscovici, H.: \emph{Modular curvature for noncommutative two-tori}. J.\ Amer.\ Math.\ Soc.\ \textbf{27} (2014), no.\ 3, 639--684.

\bibitem{CT:Baltimore11} Connes, A.; Tretkoff, P.: \emph{The Gauss--Bonnet theorem for the noncommutative two torus}. Noncommutative geometry, arithmetic, and related topics, pp.\ 141--158, Johns Hopkins Univ.\ Press, Baltimore, MD, 2011.

\bibitem{DS:SIGMA15} Dabrowski, L.;  Sitarz, A.: \emph{An asymmetric noncommutative torus}. SIGMA
Symmetry Integrability Geom.\ Methods Appl.\ \textbf{11} (2015), Paper 075, 11 pp.

\bibitem{DG:IM75} Duistermaat, J.J.; Guillemin, V.W.: \emph{The spectrum of positive elliptic operators and periodic bicharacteristics}. Invent.\ Math.\ \textbf{29} (1975), 39--79.

\bibitem{FGK:MPAG17} Fathi, A.; Ghorbanpour, A.; Khalkhali, M.:
\emph{Curvature of the determinant line bundle for the noncommutative two torus}. Math.\ Phys.\ Anal.\ Geom.\ \textbf{20} (2017), no.\ 2, Paper No.\ 4, 20 pp.

\bibitem{FK:JNCG12} Fathizadeh, F.; Khalkhali, M.: \emph{The Gauss--Bonnet theorem for noncommutative two tori with a general conformal structure}. J.\ Noncommut.\ Geom.\ \textbf{6} (2012), no.\ 3, 457--480.

\bibitem{FK:JNCG15} Fathizadeh, F.; Khalkhali, M.: \emph{Scalar curvature for noncommutative four-tori}. 
J.\ Noncommut.\ Geom.\ \textbf{9} (2015), no.\ 2, 473--503. 

\bibitem{FW:JPDOA11} Fathizadeh, F.; Wong, M.W.:  \emph{Noncommutative residues for pseudo-differential operators on the noncommutative two-torus}. J.\ Pseudo-Differ.\ Oper.\ Appl.\ \textbf{2} (2011), no.\ 3, 289--302.

\bibitem{FGK:JNCG19} Floricel, R.; Ghorbanpour, A.; Khalkhali, M.: \emph{The Ricci curvature in noncommutative geometry}. 
J.\ Noncommut.\ Geom.\ \textbf{13} (2019), 269--296. 

\bibitem{Gi:AIM81} Gilkey, P.B.: \emph{The residue of the global $\eta$ function at the origin}. Adv.\ Math.\ \textbf{40} (1981), no.\ 3, 290--307.

\bibitem{Gr:CM05} Grubb, G.: \emph{A resolvent approach to traces and zeta Laurent expansions}. Spectral geometry of manifolds with boundary and decomposition of manifolds, pp.\ 67--93, Contemp.\ Math., 366, Amer.\ Math.\ Soc., Providence, RI, 2005.

\bibitem{GS:IM95} Grubb, G.; Seeley, R.T.: \emph{Weakly parametric pseudodifferential operators and Atiyah--Patodi--Singer boundary problems}. Invent.\ Math.\ \textbf{121} (1995), 481--529.

\bibitem{Gu:AM85} Guillemin, V.: \emph{A new proof of Weyl's formula on the asymptotic distribution of eigenvalues}. Adv.\ Math.\ \textbf{55} (1985), no.\ 2, 131--160.

\bibitem{Gu:AIM93} Guillemin, V.: \emph{Gauged Lagrangian distributions}. Adv.\ Math.\ \textbf{102} (1993), no.\ 2, 184--201.

\bibitem{HLP:FC1} Ha, H.; Lee, G.; Ponge, R.:
\emph{Pseudodifferential calculus on noncommutative tori, I. Oscillating integrals}. 
Int.\ J.\ Math.\ \textbf{30} (2019), 1950033 (74 pages). 

\bibitem{HLP:FC2} Ha, H.; Lee, G.; Ponge, R.:
\emph{Pseudodifferential calculus on noncommutative tori, II. Main properties}.
Int.\ J.\ Math.\ \textbf{30} (2019), 1950034 (73 pages). 

\bibitem{KV:GDEO} Kontsevich, M.; Vishik, S.:  \emph{Geometry of determinants of elliptic operators}. Functional analysis on the eve of the 21st century, Vol.~1 (New Brunswick, NJ, 1993), pp.\ 173--197, Progr.\ Math., 131, Birkh\"auser Boston, Boston, MA, 1995.

\bibitem{LP:FC1} Lee, G.; Ponge, R.: \emph{Functional calculus for elliptic operators on noncommutative tori, I}.  
J.\ Pseudo-Differ.\ Oper.\ Appl.\ \textbf{11} (2020), 935--1004. 

\bibitem{LP:FC2} Lee, G.; Ponge, R.: \emph{Functional calculus on noncommutative tori, II. Complex powers, logarithms, and sectorial projections}. J.\ Pseudo-Differ.\ Oper.\ Appl.\ \textbf{17} (2026), 97, 89 pp.

\bibitem{LP:SG2} Lee, G.; Ponge, R.: \emph{Spectral geometry on noncommutative tori, II. Weyl laws}. In preparation.

\bibitem{LP:SG3} Lee, G.; Ponge, R.: \emph{Spectral geometry on noncommutative tori, III. The heat equation}. In preparation.

\bibitem{LP:SG4} Lee, G.; Ponge, R.: \emph{Spectral geometry on noncommutative tori, IV. Smooth families, variation formulas, and Gauss--Bonnet theorem}. In preparation.

\bibitem{Le:AGAG99} Lesch, M.: \emph{On the noncommutative residue for pseudodifferential operators with log-polyhomogeneous symbols}. 
  Ann.\ Global Anal.\ Geom.\ \textbf{17} (1999), no. 2, 151--187.

\bibitem{Le:Teubner97} Lesch, M.: \emph{Operators of Fuchs type, conical singularities, and asymptotic methods}. Teubner-Texte zur Mathematik, 136. B.G.\ Teubner, Stuttgart, 1997.

\bibitem{LM:GAFA16} Lesch, M.; Moscovici, H.: \emph{Modular curvature and Morita equivalence}. 
Geom.\ Funct.\ Anal.\ \textbf{26} (2016), no.\ 3, 818--873. 

\bibitem{LNP:TAMS16} L\'evy, C.; Neira Jim\'enez, C.; Paycha, S.:
\emph{The canonical trace and the noncommutative residue on the noncommutative torus}. Trans.\ Amer.\ Math.\ Soc.\ \textbf{368} (2016), no.\ 2, 1051--1095.

\bibitem{LMP:IJM12} Loya, P.; Moroianu, S.; Ponge, R.: \emph{On the singularities of the zeta and eta functions of an elliptic operator}. Int.\ J.\ Math.\ \textbf{23} (2012), 1250020 (26 pages). 

\bibitem{MSS:PAMS08} Maniccia, L.; Schrohe, E.; Seiler, J.: \emph{Uniqueness of the Kontsevich--Vishik trace}. Proc.\ Amer.\ Math.\ Soc.\ \textbf{136} (2008), 747--752.

\bibitem{MP:JMP22} McDonald, E.; Ponge, R.: \emph{Cwikel estimates and negative eigenvalues of Schr\"odinger operators on noncommutative tori}. 
J.\ Math.\ Phys.\ \textbf{63} (2022), 043503, 37 pp. 

\bibitem{MP:AIM23}  McDonald, E.; Ponge, R.: \emph{Dixmier trace formulas and negative eigenvalues of Schr\"odinger operators on curved noncommutative tori}. 
Adv.\ Math.\ \textbf{412} (2023), 108815 (57 pages).

\bibitem{MS:JDG67} McKean, H.; Singer, I.M.: \emph{Curvature and eigenvalues of the Laplacian}. J.\ Diff.\ Geom.\ \textbf{1} (1967), 43--69. 

\bibitem{NO:SIGMA12} Neira Jim\'enez, C.; Ouedraogo, M.F.: \emph{Classification of traces and associated determinants on odd-class operators in odd dimensions}. SIGMA Symmetry Integrability Geom.\ Methods Appl.\ \textbf{8} (2012), 023, 25 pp.

\bibitem{Pa:AMS12} Paycha, S.: \emph{Regularised integrals, sums and traces. An analytic point of view}. University Lecture Series, 59. Amer.\ Math.\ Soc., Providence, RI, 2012.

\bibitem{PS:GAFA07} Paycha, S.; Scott, S.: \emph{A Laurent expansion for regularised integrals of holomorphic symbols}. 
 Geom.\ Funct.\ Anal.\ \textbf{17} (2007), 491--536.

\bibitem{Po:IJM06} Ponge, R.: \emph{Spectral asymmetry, zeta functions and the noncommutative residue}.  Int.\ J.\ Math.\ \textbf{17} (2006), 1065--1090. 

\bibitem{Po:JGP06} Ponge, R.: \emph{A new proof of the local regularity of the eta invariant of a Dirac operator}. J.\ Geom.\ Phys.\ \textbf{56} (2006), 1654--1665.

\bibitem{Po:JAM10} Ponge, R.: \emph{Traces on pseudodifferential operators and sums of commutators}. J.\ Anal.\ Math.\ \textbf{110} (2010), 1--30.

\bibitem{Po:SIGMA20} Ponge, R.: \emph{Noncommutative residue and canonical trace on noncommutative tori. Uniqueness results}. 
SIGMA Symmetry Integrability Geom.\ Methods Appl.\ \textbf{16} (2020), 061, 31 pp.

\bibitem{RT:Birkhauser10} Ruzhansky, M.; Turunen, V.: \emph{Pseudodifferential operators and symmetries. Background analysis and advanced topics}. Pseudo-differential operators. Theory and applications, 2, Birkh\"auser, Basel, 2010.

\bibitem{Se:PSPM67} Seeley, R.T.: \emph{Complex powers of an elliptic operator}. Proc.\ Sympos.\ Pure Math.,\ Vol.\ X, pp.~288--307. American Mathematical Society, Providence, RI, 1967.

\bibitem{Sh:Springer01} Shubin, M.A.: \emph{Pseudodifferential operators and spectral theory}, 2nd edition. Springer, Berlin, 2001.

\bibitem{Wo:IM82} Wodzicki, M.: \emph{Spectral asymmetry and zeta functions}.  
Invent.\ Math.\ \textbf{66} (1982), 115--135. 

\bibitem{Wo:IM84} Wodzicki, M.: \emph{Local invariants of spectral asymmetry}. Invent.\ Math.\ \textbf{75} (1984), 143--177.

\bibitem{Wo:LNM87} Wodzicki, M.: \emph{Noncommutative residue. I. Fundamentals}. 
Lecture Notes in Math., 1289, 320--399, Springer, 1987.

\end{thebibliography}
\end{document}